\documentclass[reqno]{amsart}

\usepackage{amssymb}
\usepackage{hyperref}
\usepackage{ifthen}
\usepackage{xargs}
\usepackage[all]{xy}
\usepackage{mathtools}

\hypersetup{colorlinks=true,linkcolor=blue}

\newcommand{\axitem}[1]{\phantomsection \label{ax:#1}}
\newcommand{\axref}[1]{(\hyperref[ax:#1]{#1})}

\newcommand{\newref}[4][]{
\ifthenelse{\equal{#1}{}}{\newtheorem{h#2}[hthm]{#4}}{\newtheorem{h#2}{#4}[#1]}
\expandafter\newcommand\csname r#2\endcsname[1]{#3~\ref{#2:##1}}
\expandafter\newcommand\csname R#2\endcsname[1]{#4~\ref{#2:##1}}
\expandafter\newcommand\csname n#2\endcsname[1]{\ref{#2:##1}}
\newenvironmentx{#2}[2][1=,2=]{
\ifthenelse{\equal{##2}{}}{\begin{h#2}}{\begin{h#2}[##2]}
\ifthenelse{\equal{##1}{}}{}{\label{#2:##1}}
}{\end{h#2}}
}

\newref[section]{thm}{Theorem}{Theorem}
\newref{lem}{Lemma}{Lemma}
\newref{prop}{Proposition}{Proposition}
\newref{cor}{Corollary}{Corollary}
\newref{cond}{Condition}{Condition}

\theoremstyle{definition}
\newref{defn}{Definition}{Definition}
\newref{example}{Example}{Example}
\newref{notation}{Notation}{Notation}

\theoremstyle{remark}
\newref{remark}{Remark}{Remark}

\numberwithin{figure}{section}
\numberwithin{equation}{section}

\newcommand{\Lp}{\mathrm{L}}
\newcommand{\Lone}{\Lp^1}
\newcommand{\norm}[1]{\lVert #1\rVert}
\newcommand{\Simp}{\mathrm{S}}
\newcommand{\Char}{\mathcal{B}}
\newcommand{\Cc}{\mathrm{C}_c}
\newcommand{\Ideal}[1]{\langle #1\rangle}
\newcommand{\Cz}{C_0^{\mathrm{lin}}}

\DeclarePairedDelimiter\abs{\lvert}{\rvert}

\makeatletter
\let\oldabs\abs
\def\abs{\@ifstar{\oldabs}{\oldabs*}}
\makeatother

\begin{document}

\title{Lebesgue Spaces without Choice}

\author{Valery Isaev}

\begin{abstract}
We develop Lebesgue integration constructively, without countable or dependent choice.
Following Daniell, we take the integral as primary.
An \emph{integration space} is a Riesz space with a truncation satisfying Ball's axiom, together with a positive linear functional.
Its completion is the space $\Lone$, and the associated measure is the metric Boolean ring of Boolean elements of $\Lone$.
Conversely, every measure ring yields an integration space of simple functions.
Passing from a measure to an integral and back is the identity.
In the other direction we obtain an isometric embedding of $\Lone$-spaces.

Our main tool is a functional calculus: certain continuous functions ${\mathbb{R}^n \to \mathbb{R}}$ act on the elements of an abstract integration space, and inequalities between such functions transfer to inequalities between elements.
This gives products and powers $|f|^p$ without assuming a multiplication, and it reduces H\"older's and Minkowski's inequalities to inequalities between real numbers.
For $1 \le p \le \infty$ we construct the Lebesgue spaces $\Lp^p$, together with the space $\Lp^0$ of measurable functions, which contains all of them.
We show that $\Lp^q$ is the dual of $\Lp^p$ for $1 < p < \infty$ and $1/p + 1/q = 1$, and that $\Lp^\infty$ is the dual of $\Lone$, where the duals consist of normable and locally normable functionals, respectively.
\end{abstract}

\maketitle

\section{Introduction}

Constructive measure theory goes back to Bishop~\cite{bishop} and Bishop and Cheng~\cite{bishop-cheng}.
Their theory uses countable choice throughout: integrable functions are given by sequences, measurable sets are complemented sets, and many existence proofs select a sequence of witnesses from a $\forall\exists$ statement.
Richman~\cite{richman-choice} argued that constructive mathematics should be developed without countable choice, and named measure theory as one of the main challenges for such a development.
Avoiding choice is not only a matter of taste: countable choice fails in many sheaf models, and it is not validated by some type theories used for formalization.
In this paper we develop Lebesgue integration, the measure ring of an integral, and the Lebesgue spaces $\Lp^p$ for $p = 0$ and $1 \le p \le \infty$, including their duality, without countable or dependent choice.
Our main tool is a functional calculus, which makes it possible to compute with the elements of an abstract space of integrable functions as if they were real-valued functions.

The first question to address is what should serve as the basic objects of study in integration theory.
Classically, one starts with a measure and then uses it to construct the integral and the associated Lebesgue spaces $\Lp^p$.
However, in the absence of countable choice, the usual theory of measure spaces becomes problematic.
Measures of countable unions are in general only lower reals, so we cannot start from a $\sigma$-algebra, and the approach of Bishop and Cheng relies on complemented sets and sequences of witnesses.
A more constructive approach is to adopt an algebraic perspective, as in \cite{coquand-palmgren}: instead of considering a ring of subsets of a given set, one equips an arbitrary Boolean ring with a measure.
We call a Boolean ring equipped with a measure a \emph{measure ring}.
The space $\Lone$ of integrable functions can then be defined as the completion of the space of simple functions on a measure ring.

Although this approach to measure theory behaves better constructively than the classical one based on $\sigma$-algebras, it still has a limitation.
We therefore take a different approach, using \emph{integration spaces} as our basic objects, an idea that goes back to Daniell~\cite{daniell}.
Every measure ring gives rise to an integration space, and every integration space has an associated measure ring.
Classically, nothing is lost by working with measure rings, at least under a mild regularity condition, but without choice we do not know whether every complete regular integration space comes from its measure ring.
This is the reason we choose integration spaces, rather than measure rings, as our basic objects.

The next question is what structure an integral should be defined on.
Integrals are quite often defined on spaces of real-valued functions of some kind.
For example, the Haar integral is defined on the space of compactly supported continuous functions on a locally compact group $G$.
This space inherits from the real numbers the structure of a Riesz space, that is, an ordered vector space equipped with binary meets and joins.
Note that it does not contain the constant function $1$ unless $G$ is compact.
Stone~\cite{stone-integration} observed that the Daniell integral does not need this function: it is enough to assume that the function lattice is closed under the truncation $f \mapsto f \wedge 1$.
We use an abstract version of this operation: a map $\tau \colon L \to L$ such that $\tau 0 = 0$ and
\[ a \wedge \tau b \le \tau a \le a \]
for all $a,b \in L$.
On the positive cone, this is the first of the three axioms by which Ball~\cite{ball-truncated} defines truncated $\ell$-groups.
We call a Riesz space with such a map a \emph{$\tau$-Riesz space}.
An \emph{integration space} $(L,I)$ is a $\tau$-Riesz space $L$ together with a positive linear functional $I \colon L \to \mathbb{R}$.
Its completion with respect to the seminorm $I|f|$ is the space $\Lone(I)$ of integrable functions, which is again an integration space.
An integration space is \emph{regular} if, for every $f \ge 0$, the integral of $q \tau(f/q)$ tends to $0$ as $q \to 0$ and to $I(f)$ as $q \to \infty$.
This mild continuity condition is satisfied by our examples and is preserved by completion.

\subsection{Integrals and measures}

An element $e$ of an integration space $(L,I)$ is \emph{Boolean} if $\tau(2e) = e$; classically, the Boolean elements of $\Lone(I)$ are exactly the characteristic functions of integrable sets.
The Boolean elements form a measure ring $\Char(L)$, the \emph{measure ring of $(L,I)$}, with the measure given by $I$; it is complete if $(L,I)$ is.
Conversely, every measure ring $B$ yields an integration space $\Simp(B)$ of simple functions, with an integral given by the measure.
We write $\Lone(\Simp(B))$ for its completion.
We show that these constructions are almost inverse to each other.

Passing from a complete measure ring to its integral and back gives an isomorphism $B \cong \Char(\Lone(\Simp(B)))$.
In the other direction, for every complete integration space $L$, we obtain an isometric embedding of $\Lone(\Simp(\Char(L)))$ into $L$, which is the identity on Boolean elements.
These constructions are functorial, and they exhibit the category of complete measure rings as a coreflective full subcategory of the category of complete integration spaces, and also of its full subcategory of regular ones.
Classically, every complete regular integration space comes from a measure ring: the embedding above is an isomorphism.
Constructively and without choice, we do not know whether this is true.

The main example where this question arises is the Haar integral on a locally compact and completely regular topological group~\cite{isaev-haar}, which is a regular integration space.
For specific groups, such as $\mathbb{R}^n$, tori, discrete groups, and the $p$-adic integers, one can show that the Haar integral comes from its measure ring, though this is beyond the scope of this paper.
For a general group, this is known only under dependent choice or excluded middle.
This is why, as explained above, we treat integrals rather than measures as the primitive notion.

\subsection{Functional calculus}

Classically, the elements of $\Lp^p(\mu)$ are real-valued measurable functions, identified when they agree almost everywhere.
Functions on $\mathbb{R}$ therefore act on them pointwise: $|f|^p$, $fg$ and, more generally, $\varphi(f_1,\dots,f_n)$ are defined by composition, and every inequality between such functions on $\mathbb{R}^n$ yields an inequality between the corresponding elements of $\Lp^p$.
This is how the $\Lp^p$-norm is defined, and how H\"older's and Minkowski's inequalities are proved, for instance from Young's inequality $|xy| \le |x|^p/p + |y|^q/q$.
In our setting, $\Lone(I)$ is an abstract completion.
Its elements are not functions, and the only operations available on them are those of a Riesz space and the truncation.
Even $|f|^p$ has no a priori meaning.

We therefore introduce a \emph{functional calculus}, on which the rest of the paper is based.
It assigns to every tuple $f = (f_1,\dots,f_n)$ of elements and every function $\varphi \colon \mathbb{R}^n \to \mathbb{R}$ from a suitable class an element $\varphi(f)$, which plays the role of the composite $\varphi \circ f$.
This assignment is compatible with the structure: for fixed $f$, the map $\varphi \mapsto \varphi(f)$ is a Riesz homomorphism, the coordinate projections give back the $f_i$, the function $x \mapsto x \wedge 1$ gives the truncation, and composition of functions corresponds to substitution.
It follows that $\varphi \le \psi$ on $\mathbb{R}^n$ implies $\varphi(f) \le \psi(f)$, so inequalities between real functions transfer to inequalities between elements, as in the classical case.

We construct the functional calculus for $\tau$-Riesz spaces, without reference to an integral.
We need two assumptions on such a space: every element $f$ is \emph{bounded}, that is, $\tau_M|f| = |f|$ for some $M$, where $\tau_M f = M\tau(f/M)$, and the space is \emph{boundedly complete}, that is, the uniform norm $\|f\|_\infty$, the infimum of all such $M$, vanishes only at $f = 0$, and the sets $\{ f \mid |f| \le s \}$ are complete with respect to it for all $s$.
To construct the functional calculus, we adjoin a unit to the space and apply the constructive Stone--Yosida representation~\cite{coquand-spitters-sy,coquand-stone}; bounded completeness ensures that the resulting elements lie in the space itself rather than in an extension of it.

The functional calculus is defined for functions that are uniformly continuous on bounded sets and linearly bounded at $0$.
This class includes products and the powers $|x|^p$ for $p \ge 1$.
In particular, the multiplication is not an additional structure: it is constructed from the order, the addition, and the truncation.

The functional calculus is used throughout the theory of Lebesgue spaces described below.
It is needed to define the $\Lp^p$-norms, and it reduces the inequalities used in the proofs, including those behind uniform convexity and duality, to inequalities between real numbers.
It also extends from bounded elements to larger spaces: all functions that are uniformly continuous on bounded sets act on the space $\Lp^0$ of measurable elements, and those satisfying a suitable growth and continuity condition induce continuous maps $\Lp^{p_1} \times \dots \times \Lp^{p_n} \to \Lp^q$.

\subsection{Lebesgue spaces}

The whole of $\Lone(I)$ is not the natural domain of the functional calculus, since, for example, the product of two integrable functions need not be integrable.
The natural domain is the subspace of bounded elements of $\Lone(I)$ for a regular $I$.
We call integration spaces of this form \emph{full}.
They can also be characterized intrinsically: these are the regular integration spaces in which every element is bounded, $I|f| = 0$ implies $f = 0$, and the set of elements bounded by $1$ is complete in the $\Lone$-norm.

The full subspace is dense in $\Lone(I)$, so nothing is lost by passing to it: the categories of full integration spaces and of complete regular integration spaces are equivalent.
Every full space is boundedly complete, so it has a functional calculus.
The transfer of inequalities gives H\"older's and Minkowski's inequalities, so $\|f\|_p = I(|f|^p)^{1/p}$ is a norm on a full space for $1 \le p < \infty$.
The space $\Lp^p(I)$ is defined as the completion of the full space with respect to this norm; for $p = 1$ it is $\Lone(I)$ again.

All the spaces $\Lp^p(I)$ embed into a common space $\Lp^0(I)$ of measurable elements, the completion of the full space with respect to convergence in measure.
Following Spitters~\cite{spitters-choice}, we define convergence in measure by a family of pseudometrics, which allows infinite integrals, such as Haar integrals on non-compact groups.
The functional calculus extends to $\Lp^0(I)$, where every function that is uniformly continuous on bounded sets acts.
In particular, $\Lp^0(I)$ is a commutative algebra with a unit, and $|u|^p$ is defined for all $u \in \Lp^0(I)$ and $p > 0$.
This allows us to characterize $\Lp^p(I)$ as in the classical definition: it consists of those $u \in \Lp^0(I)$ for which $|u|^p$ belongs to $\Lone(I)$.
We use this characterization to compare different exponents and to describe a class of functions that induce continuous maps between the spaces $\Lp^p(I)$, which gives the general form of H\"older's inequality.
The space $\Lp^\infty(I)$ is the space of bounded elements of $\Lp^0(I)$.
It is a commutative Banach algebra, and its intersection with $\Lone(I)$ is the full space that we started with.
The norm of $\Lp^\infty(I)$ is in general not located: it is only an upper real.
So $\Lp^\infty(I)$ is a normed space only in a weaker sense than Bishop's.

Duality also needs some care.
Constructively, the norm of a bounded linear functional is in general only an upper real, so we consider \emph{normable} functionals, those whose norm exists as a real number.
We show that $\Lp^q(I)$ is isometrically isomorphic to the space of normable functionals on $\Lp^p(I)$ for $1 < p < \infty$ and $1/p + 1/q = 1$.
The proof follows the classical argument via uniform convexity.
For $p = 1$, the norm of $\Lp^\infty(I)$ is itself only an upper real, so the functionals defined by its elements need not be normable.
Instead, we show that $\Lp^\infty(I)$ is isometrically isomorphic to the space of \emph{locally normable} functionals on $\Lone(I)$: those functionals $\Lambda$ for which $u \mapsto \Lambda(hu)$ is a normable functional on $\Lp^2(I)$ for every $h \ge 0$ in the full space.
As an application of the case $p = 1$, we obtain a Radon--Nikodym theorem for integrals dominated by a multiple of $I$: such an integral has a density in $\Lp^\infty(I)$ if and only if it is locally normable as a functional on $\Lone(I)$.

\subsection{Related work}

Bishop and Cheng~\cite{bishop-cheng,bishop-bridges} define integration spaces in terms of sequences of functions and use countable choice throughout.
In particular, their proof of the Daniell--Stone theorem, which represents an integral by a measure, uses choice, and this is exactly the step that we cannot carry out in general.
Coquand and Palmgren~\cite{coquand-palmgren} introduced measure rings, Boolean rings with a metric given by a measure, as a choice-free notion of measure.
We add the passage from an integral to its measure ring and the comparison of the two round trips.
Spitters~\cite{spitters-choice} develops integration on $f$-algebras without choice, including $\Lp^0$, $\Lp^2$ and a Radon--Nikodym theorem.
We borrow from him the idea of comparing Lebesgue spaces inside $\Lp^0$, and the pseudometrics defining convergence in measure.
Our setting differs in that we assume no multiplication and no unit, our functional calculus produces elements of a full integration space itself rather than of an extension, and we treat all exponents $1 \le p \le \infty$ and their duality.

Functional calculi on Riesz spaces are well known classically.
Buskes, de Pagter, and van Rooij~\cite{buskes-calculus} define the action of continuous positively homogeneous functions on uniformly complete Archimedean Riesz spaces, and Laustsen and Troitsky~\cite{laustsen-troitsky} characterize the Archimedean Riesz spaces that admit such a calculus.
This calculus requires neither a unit nor a truncation, but it does not include products or the powers $|x|^p$ for $p \neq 1$, which are not positively homogeneous.
For uniformly complete $f$-algebras, the calculus of~\cite{buskes-calculus} extends to continuous functions of polynomial growth satisfying a differentiability condition at $0$, which include products and the powers $|x|^p$ for $p \ge 1$, but there the multiplication is part of the structure.

For truncated Riesz spaces, Abbadini~\cite{abbadini} shows that the Dedekind $\sigma$-complete ones form an infinitary variety generated by $\mathbb{R}$, whose operations of finite arity are the Borel functions $\varphi : \mathbb{R}^n \to \mathbb{R}$ such that $|\varphi(x)| \le \sum_i \lambda_i |x_i|$ for some $\lambda_i \ge 0$.
Our assumptions are different.
Bounded completeness does not require the existence of any infinite suprema: classically, the space of compactly supported continuous functions on $\mathbb{R}$ is boundedly complete, but not Dedekind $\sigma$-complete.
In return, we consider only continuous functions.
Since we assume that every element is bounded, we require the linear bound only on bounded sets, and this is what allows products and powers.

The adjunction of a unit to a truncated Riesz space is also known classically~\cite{boulabiar-unitization}.
Boulabiar and Hajji~\cite{boulabiar-hajji} represent bounded separated truncated Riesz spaces as uniformly dense subspaces of $C_0(X)$ for a locally compact Hausdorff space $X$, and show that the representation is an isomorphism if the space is complete in the uniform norm.
Classically, our functional calculus can also be derived from this representation, but we have not found it stated in the literature.
Our construction is constructive, uses no points of $X$, and requires only bounded completeness.

Coquand and Spitters~\cite{coquand-spitters-val} and Vickers~\cite{vickers-integrals} relate integrals to valuations on locales; we do not pursue this connection here.

\subsection{Conventions}

We work constructively without countable or dependent choice.
All results hold in the internal logic of an elementary topos with natural numbers object.
Real numbers are Dedekind reals.
Completions are formed with Cauchy filters rather than Cauchy sequences, since without countable choice the two may differ.
So, a (pseudo)metric space is complete if every Cauchy filter converges to a unique point.

A set of reals that is bounded above has a supremum only as a lower real; we say that it \emph{has a supremum} if this lower real is located, and similarly for infima.

For real numbers $x,y$, the statement $x \le y$ is equivalent to $\neg(y < x)$, so it is $\neg\neg$-stable.
Hence, when the goal is an inequality or an equality between reals, we may argue by case distinctions such as $x \le 0 \vee x \ge 0$.

\subsection{Outline}

In Section~\ref{sec:integrals}, we define integration spaces and measure rings, construct each of them from the other, and compare the resulting categories.
In Section~\ref{sec:calculus}, we construct the functional calculus on boundedly complete $\tau$-Riesz spaces using the Stone--Yosida representation.
In Section~\ref{sec:lebesgue}, we introduce full integration spaces, define the spaces $\Lp^p$ for $1 \le p < \infty$, $\Lp^0$, and $\Lp^\infty$, extend the functional calculus to them, and compare them with each other.
In Section~\ref{sec:duality}, we describe the duals of the spaces $\Lp^p$ for $1 \le p < \infty$ and prove the Radon--Nikodym theorem.

\subsection{Use of AI}

This paper was written in collaboration with the AI coding assistant Claude Code.
This includes editorial assistance as well as substantive mathematical contributions.
The author has checked all the results and takes full responsibility for the content of the paper.

\section{Integrals and measures}
\label{sec:integrals}

In this section, we define integration spaces and compare them to measure rings as defined in Coquand and Palmgren~\cite{coquand-palmgren}.
In particular, we show that (complete) measure rings form a coreflective subcategory of (complete) integration spaces.

\subsection{Integration spaces}

In this subsection, we define integration spaces and their completion.

\begin{defn}
An \emph{$\ell$-group} (lattice-ordered group) is an abelian group $A$ with a partial order that makes $A$ a lattice and is translation invariant: $a\le b$ implies $a+c\le b+c$.
A \emph{Riesz space} is a divisible $\ell$-group.
A \emph{Riesz homomorphism} is a group homomorphism that preserves lattice operations.
\end{defn}

\begin{remark}
An $\ell$-group is always torsion-free.
It follows that a Riesz space is a rational vector space.
Riesz spaces are usually defined as real vector spaces, but for our purposes the rational structure is enough.
\end{remark}

\begin{notation}
In an $\ell$-group $A$, the \emph{positive cone} is $A^+=\{a\in A \mid a\ge0\}$.
For $a\in A$ we write $a^+=a\vee0$, $a^-=(-a)\vee0$, and $|a|=a\vee(-a)$.
Elements $a,b$ are \emph{disjoint} if $|a|\wedge|b|=0$.
\end{notation}

We freely use the standard properties of $\ell$-groups:
\begin{lem}[lgroup]
The following hold in every $\ell$-group:
\begin{enumerate}
\item $a=a^+-a^-$.
\item $a^+ \wedge a^- = 0$.
\item $(a \wedge b) + c = (a + c) \wedge (b + c)$.
\item \label{it:meet-sum-le} If $a,b,c \geq 0$, then $a \wedge (b + c) \leq a \wedge b + a \wedge c$.
\item \label{it:join} $| a \vee b - c \vee d | \leq | a - c | + | b - d |$.
\item $|a| - |b| \leq |a - b|$.
\item $(a \vee b) \wedge c = (a \wedge c) \vee (b \wedge c)$.
\item \label{it:join-comm} $2(a \vee b) = (2a) \vee (2b)$.
\item \label{it:modular} $a + b = a \vee b + a \wedge b$.
\item $|a| \ge 0$.
\item \label{it:symm-diff} If $a \wedge b = 0$, then $|a - b| = a \vee b = a + b$.
\item \label{it:sum-abs} If $|a| \wedge |b| = 0$, then $|a + b| = |a| \vee |b| = |a| + |b|$.
\item \label{it:int-abs} For any integer $n$, $|na| = |n||a|$.
\item \label{it:int-disjoint} For all integers $n,m \ge 0$, if $a \wedge b = 0$, then $na \wedge mb = 0$.
\end{enumerate}
\end{lem}

We also need the following standard properties of Riesz spaces:

\begin{lem}[riesz]
For all Riesz spaces $L,L'$, the following hold:
\begin{enumerate}
\item $a \vee b = \tfrac12 \bigl( a + b + |a - b| \bigr)$ for all $a,b \in L$.
\item If $f : L \to L'$ is an additive map that commutes with $| \cdot |$, then $f$ is a Riesz homomorphism.
\item $|qa| = |q||a|$ for all $q \in \mathbb{Q}$ and $a \in L$.
\item For all $q,r \in \mathbb{Q}_{\ge 0}$ and $a,b \in L$, if $a \wedge b = 0$, then $qa \wedge rb = 0$.
\end{enumerate}
\end{lem}
\begin{proof}
The first property follows from \rlem{lgroup}.\eqref{it:join-comm}:
\[ a + b + |a - b| = (2a) \vee (2b) = 2(a \vee b). \]
The second property follows from the first one and the identity $a \wedge b = -(-a \vee -b)$.
The last two follow from \rlem{lgroup}.\eqref{it:int-abs} and \eqref{it:int-disjoint}.
\end{proof}

To develop integration theory on a Riesz space, we need to introduce an additional operation on it, called \emph{truncation}:

\begin{defn}
A \emph{truncation} on a Riesz space $L$ is a function $\tau : L \to L$ such that $\tau 0 = 0$ and
\[
\text{(T)}\qquad a\wedge\tau b\;\le\;\tau a\;\le\;a\qquad\text{for all }a,b\in L.
\]
A Riesz space with a truncation is called a \emph{$\tau$-Riesz space}.
A \emph{$\tau$-Riesz homomorphism} is a Riesz homomorphism that commutes with $\tau$.
\end{defn}

Riesz spaces with a truncation were introduced by Ball~\cite{ball-truncated}, in a slightly different form.
Ball defines the truncation only on the positive cone, as a map $L^+ \to L^+$, and imposes three axioms on it.
The first, (T1), is our axiom (T) restricted to $a,b \in L^+$.
We do not need the other two axioms yet.
The following lemma shows that, apart from these additional axioms, the two approaches are equivalent:
a truncation is determined by its restriction to $L^+$, and every map $L^+ \to L^+$ satisfying (T1) extends to a truncation.

\begin{lem}[riesz-pos]
Let $L$ be a $\tau$-Riesz space.
\begin{enumerate}
\item \label{it:tau-sign} $\tau a \ge 0$ for $a \ge 0$, and $\tau a = a$ for $a \le 0$.
\item \label{it:tau-pos-part} $\tau a = \tau(a^+) - a^-$ for all $a \in L$.
\item \label{it:riesz-hom} A Riesz homomorphism $\varphi \colon L \to L'$ into a $\tau$-Riesz space $L'$ commutes with $\tau$ if and only if $\varphi(\tau a) = \tau(\varphi a)$ for all $a \ge 0$.
\item \label{it:tau-ext} If $L$ is only a Riesz space and $\tau' : L^+ \to L^+$ satisfies (T) for all $a,b \in L^+$, then $\tau a = \tau'(a^+) - a^-$ also satisfies (T) and $\tau 0 = 0$, making $L$ into a $\tau$-Riesz space.
\end{enumerate}
\end{lem}
\begin{proof}
\eqref{it:tau-sign} If $a \ge 0$, then $\tau a \ge a \wedge \tau 0 \ge 0$.
If $a \le 0$, then $a = a \wedge \tau 0 \le \tau a \le a$.

\eqref{it:tau-pos-part} By \eqref{it:tau-sign}, $0 \le \tau(a^+) \le a^+$.
Applying (T) to the pair $(a,a^+)$, we get
\[ \tau a \ge a \wedge \tau(a^+) = a^+ \wedge (\tau(a^+) + a^-) - a^- \ge \tau(a^+) - a^-. \]
For the converse inequality, let $y = \tau a + a^-$.
By what we just proved and $\tau a \le a$, we have $\tau(a^+) \le y \le a^+$.
Hence $0 \le y \le a^+$, and so $y \wedge a^- = 0$.
Applying (T) to the pair $(y,a)$ and using $\tau a = y - a^- \le y$, we get $y - a^- = y \wedge \tau a \le \tau y$, that is, $y \le \tau y + a^-$.
Since $0 \le \tau y \le y$ and $y \wedge a^- = 0$, we have $y = y \wedge (\tau y + a^-) \leq y \wedge \tau y + y \wedge a^- = \tau y$.
Applying (T) to the pair $(a^+,y)$, we get $y = a^+ \wedge y = a^+ \wedge \tau y \le \tau(a^+)$.
Hence $\tau a = y - a^- \le \tau(a^+) - a^-$.

\eqref{it:riesz-hom} One direction is trivial.
Conversely, a Riesz homomorphism preserves $(-)^+$ and $(-)^-$, so by \eqref{it:tau-pos-part},
\[ \varphi(\tau a) = \varphi(\tau(a^+)) - \varphi(a^-) = \tau((\varphi a)^+) - (\varphi a)^- = \tau(\varphi a). \]

\eqref{it:tau-ext} Since $\tau' 0 \geq 0$ and $\tau' 0 \leq 0$, we get $\tau 0 = \tau' 0 = 0$.
From $\tau' a^+ \leq a^+$, we get $\tau a = \tau' a^+ - a^- \leq a^+ - a^- = a$.
Finally, notice that
\[ a^+ \wedge (\tau' b^+ + a^-) \leq a^+ \wedge \tau' b^+ + a^+ \wedge a^- = a^+ \wedge \tau' b^+ \leq \tau' a^+. \]
Subtracting $a^-$ from both sides, we get $a \wedge \tau b \leq a \wedge \tau' b^+ \leq \tau' a^+ - a^- = \tau a$.
\end{proof}

We record some basic properties of $\tau$ for later:

\begin{lem}[tau]
Let $L$ be a $\tau$-Riesz space.
\begin{enumerate}
\item \label{it:tau-mono} $\tau$ is monotone: $a \leq b$ implies $\tau a \leq \tau b$.
\item \label{it:tau-idemp} $\tau$ is idempotent: $\tau \tau a = \tau a$.
\item \label{it:tau-vee} $\tau$ commutes with joins: $\tau(a \vee b) = \tau a \vee \tau b$.
\end{enumerate}
\end{lem}
\begin{proof}
\eqref{it:tau-mono} If $a \leq b$, then $\tau a \leq b \wedge \tau a \leq \tau b$.

\eqref{it:tau-idemp} Applying (T) to the pair $(\tau a, a)$, we get $\tau a = \tau a \wedge \tau a \leq \tau \tau a \leq \tau a$.

\eqref{it:tau-vee} By distributivity and (T),
\[ \tau(a \vee b) = \tau(a \vee b) \wedge (a \vee b) = (\tau(a \vee b) \wedge a) \vee (\tau(a \vee b) \wedge b) \leq \tau a \vee \tau b. \]
The other inequality follows from \eqref{it:tau-mono}.
\end{proof}

\begin{notation}
For $q \in \mathbb{Q}_{>0}$, define the \emph{truncation at level $q$} by $\tau_q a = q\,\tau(a/q)$.
\end{notation}

The following lemma proves a Lipschitz property of $\tau$ and $\tau_q$:

\begin{lem}[tau-lipschitz]
Let $L$ be a $\tau$-Riesz space.
Then $|\tau a - \tau b| \leq |a-b|$ for $a,b\in L$.
More generally, $|\tau_q a - \tau_q b| \leq |a-b|$ for every $q > 0$.
\end{lem}
\begin{proof}
From (T), we get $a-\tau a\le a-a\wedge\tau b=(a-\tau b)^+$.
Now, let $c\le a$. Then $c-\tau c\le(c-\tau a)^+\le(a-\tau a)^+=a-\tau a$.
Hence, $\tau a-\tau c\le a-c$.

Take $c=a\wedge b$ and use $\tau c\le\tau b$:
\[\tau a-\tau b\le\tau a-\tau(a\wedge b)\le a-a\wedge b=(a-b)^+.\]
By symmetry, $|\tau a-\tau b|\le|a-b|$.

For $q > 0$, we have $| \tau_q a - \tau_q b | = q | \tau(a/q) - \tau(b/q) | \leq q | a/q - b/q | = | a - b|$.
\end{proof}

We are now ready to define the central notion of this paper:

\begin{defn}
An \emph{integration space} is a pair $(L,I)$ where $L$ is a $\tau$-Riesz space and $I\colon L \to \mathbb{R}$ is additive and positive, that is, $I(f+g) = I(f) + I(g)$, and $f \ge 0$ implies $I(f) \ge 0$.
The integration space is \emph{regular} if, for every $f\ge0$,
\begin{itemize}
\item[(R1)] \axitem{R1} For every $\varepsilon > 0$, there exists $\delta > 0$ such that $I(\tau_\delta f) < \varepsilon$.
\item[(R2)] \axitem{R2} For every $\varepsilon > 0$, there exists $M > 0$ such that $I(f) < I(\tau_M f) + \varepsilon$.
\end{itemize}
\end{defn}

For an integration space $(L,I)$, we define its \emph{$\Lone$-seminorm} as $\norm f = I|f|$.
We say that $(L,I)$ is \emph{complete} if $L$ is complete in this seminorm.
Recall that completeness means that every Cauchy filter has a unique limit, which implies separatedness: $\norm a = 0$ implies $a = 0$.
We denote the completion of $L$ by $\Lone(I)$.

\begin{prop}
Let $(L,I)$ be an integration space and let $\Lone(I)$ be the completion of $L$ with respect to $\norm{\cdot}$.
Then the operations of $L$ and the functional $I$ extend uniquely to operations on $\Lone(I)$, which make $\Lone(I)$ into a complete integration space.
If $(L,I)$ is regular, then so is $\Lone(I)$.
\end{prop}
\begin{proof}
The $\tau$-Riesz space operations are $1$-Lipschitz for $\norm{\cdot}$.
For joins, this follows from \rlem{lgroup}.\eqref{it:join} and positivity of $I$.
For meets, this follows from the fact that they are expressible in terms of joins: $f \wedge g = - (-f \vee -g)$.
Similarly, $\tau$ is $1$-Lipschitz by \rlem{tau-lipschitz}.
Finally, the integral is also $1$-Lipschitz: $|If-Ig| \leq \norm{f-g}$.
Thus, all operations are uniformly continuous and extend to the completion.
The Riesz-space axioms, $\tau0=0$ and (T) are equations or inequalities between continuous operations.
Since they hold on the dense image of $L$, they also hold on the whole space $\Lone(I)$.

Let us prove regularity.
Any $f \in \Lone(I)$, $f \geq 0$ can be approximated by an element $g \in L$ such that $\norm{f - g} \leq \varepsilon/4$.
Then we have $\norm{f - |g|} = \norm{|f| - |g|} \leq \norm{f - g} \leq \varepsilon/4$.
By \axref{R1}, there exists $\delta > 0$ such that $I(\tau_\delta |g|) < \varepsilon/2$.
Now, $I(\tau_\delta f) - I(\tau_\delta |g|) \leq \norm{\tau_\delta f - \tau_\delta |g|} \leq \norm{f - |g|} \leq \varepsilon/4$.
It follows that $I(\tau_\delta f) < \varepsilon$.

By \axref{R2}, there exists $M > 0$ such that $I(|g|) < I(\tau_M |g|) + \varepsilon/2$.
It follows that $I(f) \leq I(|g|) + \varepsilon/4 < I(\tau_M |g|) + \varepsilon/2 + \varepsilon/4 \leq I(\tau_M f) + \varepsilon$.
\end{proof}

\begin{example}[haar]
Let $G$ be a locally compact and completely regular topological group, and let $\Cc(G)$ be the space of uniformly continuous functions $G \to \mathbb{R}$ with totally bounded support, as defined in~\cite{isaev-haar}.
It is a $\tau$-Riesz space with pointwise Riesz operations and $\tau f = f \wedge 1$: if $f$ is supported in $K$, then so is $\tau f$, and the axioms hold pointwise.
In~\cite{isaev-haar}, we construct a left Haar integral $I$ on $\Cc(G)$ without choice, and prove that it is unique up to a positive factor.
For every additive and positive $I$ on $\Cc(G)$, in particular for the Haar integral, $(\Cc(G),I)$ is a regular integration space.

Indeed, let $f \ge 0$ be supported in a totally bounded $K$.
Every function in $\Cc(G)$ is bounded, so $f$ is bounded by some rational $M > 0$.
Then $\tau_M f = f$, which gives \axref{R2}.
To prove \axref{R1}, let $\varepsilon > 0$.
By~\cite[Corollary~2.14]{isaev-haar}, there is $h \in \Cc(G)$ with $0 \le h \le 1$ and $h = 1$ on $K$.
Take a rational $\delta$ such that $0 < \delta < \frac{\varepsilon}{I(h) + 1}$.
Then $\tau_\delta f = f \wedge \delta \le \delta h$, so $I(\tau_\delta f) \leq \delta I(h) < \varepsilon$.
\end{example}

\subsection{Measure rings}

A measure ring is a constructive replacement for a measure space.
Measure rings were introduced by Coquand and Palmgren~\cite{coquand-palmgren}.
Here, we recall their definition and construct the space of simple functions, which gives us our first example of an integration space.

\begin{defn}
A \emph{Boolean ring} is a ring $B$, possibly without a unit, such that $a^2 = a$ for every $a \in B$.
A \emph{measure ring} $(B,\mu)$ is a Boolean ring $B$ together with a map $\mu : B \to \mathbb{R}_{\geq 0}$ such that $\mu(a + b)=\mu(a)+\mu(b)$ whenever $ab=0$.
\end{defn}

A Boolean ring $B$ is a lattice with $a \vee b = a + b + ab$, $a \wedge b = a b$, and the least element $0$.
Moreover, for every $a,b \in B$, we have a \emph{relative complement} of $b$ in $a$:
it is an element $a \setminus b$ such that $(a \setminus b) \wedge b = 0$ and $(a \setminus b) \vee (a \wedge b) = a$.
In a Boolean ring, $a \setminus b$ can be defined as $a + ab$.
Conversely, every distributive lattice with a least element and relative complements is a Boolean ring.
Ring operations are defined as follows: $ab = a \wedge b$ and $a + b = (a \setminus b) \vee (b \setminus a)$.

A measure ring is a pseudometric space with $d(a,b) = \mu(a+b)$.
We say that $(B,\mu)$ is \emph{complete} if it is complete under this metric.
Ring operations and $\mu$ are uniformly continuous, which means that they extend to the completion, making it a complete measure ring.

\begin{remark}
We do not require that $\mu(a)=0$ implies $a=0$ in a measure ring, so we get only a pseudometric space.
\end{remark}

Now, we define the set of simple functions, which we later make into a $\tau$-Riesz space.

\begin{defn}
A \emph{simple function} on $B$ is a finite formal sum $\sum_i r_i[a_i]$ with $r_i \in \mathbb{Q}$ and $a_i \in B$.
The family $(a_i)$ is arbitrary; it need not be disjoint.
Formal sums are identified along the equivalence relation generated by permutations of the terms and by the following moves:
\begin{itemize}
\item $0[a]\sim\text{(no term)}$.
\item $r[0]\sim\text{(no term)}$.
\item $q[a]+r[a]\sim(q+r)[a]$.
\item $r[a\vee b]+r[a\wedge b]\sim r[a]+r[b]$.
\end{itemize}
We write $\Simp(B)$ for the set of simple functions.
Addition is concatenation of formal sums, so $\Simp(B)$ is an abelian group.
\end{defn}

To compare different representations of a simple function, we need the following notion.
Let $f = \sum_i r_i[a_i]$ and $g = \sum_j s_j[d_j]$ be sums over disjoint families with nonzero coefficients.
We say that $g$ \emph{refines} $f$ if every $d_j$ lies below some $a_i$ with $s_j = r_i$, and every $a_i$ lies below $\bigvee_j d_j$.

\begin{lem}[reduced]
Let $B$ be a Boolean ring.
\begin{enumerate}
\item \label{it:red} Every element of $\Simp(B)$ is represented by a sum $\sum_i r_i[a_i]$ over a pairwise disjoint family.
Finitely many elements can be represented over one common disjoint family.
\item \label{it:cmp} Two sums over disjoint families with nonzero coefficients represent the same element if and only if they have a common refinement.
\item \label{it:ext} Let $M$ be an abelian group, and let $h : \mathbb{Q} \times B \to M$ satisfy $h(0,a)=0$, $h(r,0)=0$, $h(q,a)+h(r,a)=h(q+r,a)$, and $h(r,a\vee b)+h(r,a\wedge b)=h(r,a)+h(r,b)$.
Then $\sum_i r_i[a_i] \mapsto \sum_i h(r_i,a_i)$ is a well-defined group homomorphism $\Simp(B)\to M$.
It is the unique homomorphism with $r[a]\mapsto h(r,a)$.
\end{enumerate}
\end{lem}
\begin{proof}
\eqref{it:red} Add the terms one at a time.
If $(c_j)$ is disjoint, the moves give
\[ r[a] + \sum_j s_j[c_j] \sim r \Bigl[a + a \sum_j c_j\Bigr] + \sum_j (r + s_j)[ac_j] + \sum_j s_j[c_j + c_j a], \]
and the family on the right is again disjoint.
For several elements, reduce their concatenation and keep track of the coefficients of each element separately.

\eqref{it:cmp} Suppose that $g = \sum_j s_j[d_j]$ refines $f = \sum_i r_i[a_i]$.
Choose $\sigma(j)$ with $d_j \le a_{\sigma(j)}$ and $s_j = r_{\sigma(j)}$.
Since the family $(a_i)$ is disjoint and $a_i \le \bigvee_j d_j$, each $a_i$ is the join of the disjoint family $(d_j)_{\sigma(j) = i}$.
Since $r[c] + r[d] \sim r[c \vee d]$ for disjoint $c$ and $d$, we get $g \sim f$.
Hence, sums with a common refinement represent the same element.

Conversely, let $\rho(f)$ be the sum over a disjoint family obtained from $f$ as in \eqref{it:red}, with terms with zero coefficients removed.
Refinement is transitive, and two refinements $g$, $g'$ of the same sum have a common refinement, consisting of the meets $d_j d'_{j'}$ of pieces lying below the same piece.
By induction on the derivation of $f \sim f'$, we show that $\rho(f)$ and $\rho(f')$ have a common refinement.
The case of transitivity follows from the two properties above.
For a permutation or a move, a direct computation shows that $\rho$ of one side refines $\rho$ of the other.
Finally, a sum $f$ over a disjoint family with nonzero coefficients refines $\rho(f)$, so the claim follows from the two properties again.

\eqref{it:ext} The map respects every move by the assumptions on $h$.
It respects permutations because $M$ is abelian.
Uniqueness holds because every element is a sum of one-term elements.
\end{proof}

On a common disjoint representative, the lattice operations of $\Simp(B)$ are computed coefficientwise.
Truncation is defined coefficientwise by $r \mapsto r \wedge 1$.
By \rlem{reduced}.\eqref{it:cmp}, these operations are well defined and satisfy the axioms of a $\tau$-Riesz space.

If $(B,\mu)$ is a measure ring, define $I(\sum_i r_i[a_i]) = \sum_i r_i \mu(a_i)$.
This is well defined by \rlem{reduced}.\eqref{it:ext}, since $\mu(a\vee b)+\mu(a\wedge b)=\mu(a)+\mu(b)$.
Clearly, the integral is linear and positive.
Thus, we get an integration space $(\Simp(B),I)$.
This integration space is always regular because $I(\tau_\delta s) \leq \delta \sum_i \mu(a_i)$, and because $\tau_M s = s$ once $M \ge \max_i r_i$ (for $s = \sum_i r_i [a_i]$).

\begin{example}[lebesgue]
Let $B$ be the set of finite unions of half-open intervals $[p,q)$ with rational endpoints.
It is a measure ring with $\mu$ given by length.
Then $\Lone(\Simp(B))$ is the space of Lebesgue integrable functions.
\end{example}

\subsection{From integrals to measures}

In the previous subsection, we saw how to construct an integration space from a measure ring.
Here, we give the opposite construction.

\begin{defn}
An element $e$ of a $\tau$-Riesz space $L$ is called \emph{Boolean} if $\tau(2e) = e$.
We write $\Char(L)$ for the set of Boolean elements.
\end{defn}

To study properties of Boolean elements, it is convenient to define the unit part and prove its basic properties first.

\begin{notation}
The \emph{unit part} $U$ of a $\tau$-Riesz space $L$ is the set of $a \geq 0$ such that $\tau a = a$.
\end{notation}

\begin{lem}[unit]
Let $L$ be a $\tau$-Riesz space.
\begin{enumerate}
\item \label{it:unit-down} The unit part $U$ is downward closed in $L^+$.
\item \label{it:unit-join} The unit part $U$ is closed under joins.
\item \label{it:unit-im} The unit part is the image of $L^+$ under $\tau$: $U = \tau(L^+)$.
\item \label{it:unit-max} For $a \ge 0$, $\tau a$ is the greatest element of $U$ below $a$.
\item \label{it:unit-bool} Boolean elements belong to $U$.
\item \label{it:unit-full} If $b$ is Boolean and $a \in U$, then $b \wedge (a - b)^+ = 0$.
\end{enumerate}
\end{lem}
\begin{proof}
\eqref{it:unit-down} If $0 \le a \le b \in U$, then (T) applied to $(a,b)$ gives $a = a \wedge \tau b \le \tau a \le a$.

\eqref{it:unit-join} This follows from \rlem{tau}.\eqref{it:tau-vee}.

\eqref{it:unit-im} This follows from the facts that $\tau$ is idempotent and $\tau a \geq 0$ for $a \geq 0$.

\eqref{it:unit-max} Let $x \in U$ with $x \le a$. Then $x = a \wedge \tau x \le \tau a$ by (T).

\eqref{it:unit-bool} By \eqref{it:unit-im}, it is enough to show that Boolean elements are nonnegative.
If $e$ is Boolean, then $e = \tau(2e) \leq 2e$, which implies $0 \leq e$.

\eqref{it:unit-full}
Let $z = b \wedge (a - b)^+$.
Then $z \ge 0$ and $b + z \le b + (a - b)^+ = a \vee b$.
By \eqref{it:unit-join}, we have $a \vee b \in U$.
By \eqref{it:unit-down}, we also have $b + z \in U$.
Since $b + z \le 2b$, \eqref{it:unit-max} implies that $b + z \leq \tau (2b) = b$, so $z = 0$.
\end{proof}

\begin{prop}
$\Char(L)$ is a sublattice of $L^+$ that contains $0$ and has relative complements.
Hence, it is a Boolean ring with $a b = a \wedge b$ and $a + b = |a - b|$.
\end{prop}
\begin{proof}
Let $a,b$ be Boolean elements.
We need to show that $a \wedge b$ and $a \vee b$ are also Boolean.
For meets, note that $a \wedge b \in U$, so $a \wedge b = \tau(a \wedge b) \le \tau(2(a \wedge b)) \le \tau(2a) \wedge \tau(2b) = a \wedge b$.
For joins, by \rlem{lgroup}.\eqref{it:join-comm} and \rlem{tau}.\eqref{it:tau-vee}, we have $\tau(2(a \vee b)) = \tau ((2a) \vee (2b)) = \tau(2a) \vee \tau(2b) = a \vee b$.

Now, we show that $c = a - a \wedge b = (a - b)^+$ is the relative complement of $b$ in $a$.
By \rlem{unit}.\eqref{it:unit-full}, we know that $b \wedge c = 0$.
By \rlem{lgroup}.\eqref{it:modular}, we get $c \vee (a \wedge b) = c + a \wedge b = a$.
Thus, $c$ is indeed a relative complement of $b$ in $a$.
So, it is enough to show that $c$ is Boolean.
Since $c \le a$ and $a \in U$, we have $\tau(2c) \ge \tau c = c$.
In the other direction,
\[\tau(2c) \le 2c \wedge \tau(2a) = 2c \wedge a = (2c \wedge c) \vee (2c \wedge a \wedge b) \leq c. \]

A distributive lattice with $0$ and relative complements is a Boolean ring with $a + b = (a \setminus b) \vee (b \setminus a)$, which gives us the required formula for addition:
\[ a + b = (a - b)^+ \vee (b - a)^+ = |a - b|. \]
\end{proof}

If $(L,I)$ is an integration space, then we can define $\mu : \Char(L) \to \mathbb{R}$ as the restriction of $I$ to $\Char(L)$.
This gives us a measure ring:

\begin{prop}[int-char]
For $(L,I)$ an integration space, $(\Char(L),\mu)$ is a measure ring.
As a pseudometric space, $(\Char(L),\mu)$ embeds isometrically into $(L,I)$.
If $(L,I)$ is complete, then so is $(\Char(L),\mu)$.
\end{prop}
\begin{proof}
The only non-trivial property of measure rings is $\mu(a + b) = \mu(a) + \mu(b)$ for disjoint $a,b$.
This follows from linearity of $I$ and \rlem{lgroup}.\eqref{it:symm-diff}.

In $(\Char(L),\mu)$, we have $d(a,b) = \mu(a+b) = I(|a-b|) = \norm{a - b}$, so the inclusion of $\Char(L)$ into $L$ is indeed an isometry.
Finally, $\Char(L)$ is a closed subspace of $L$ since $\Char(L) = \{ a \in L^+ \mid \tau(2a) = a \}$.
Thus, if $(L,I)$ is complete, then so is $(\Char(L),\mu)$ as a closed subspace.
\end{proof}

Let $(L,I)$ be an integration space.
We can construct the corresponding measure ring $\Char(L)$ and then get back an integration space $\Simp(\Char(L))$.
\Rprop{counit} shows that this space embeds isometrically into the original space $L$.
For a complete $L$, we also get an embedding of $\Lone(\Simp(\Char(L)))$ into $L$.
Classically, these complete spaces are isomorphic if $(L,I)$ is regular, but constructively we know this only in special cases.

\begin{lem}[tau-simple]
Let $L$ be a $\tau$-Riesz space, let $e_1, \ldots, e_k$ be pairwise disjoint Boolean elements of $L$, and let $r_1, \ldots, r_k \ge 0$.
Then
\[ \tau \Bigl(\sum_i r_i e_i \Bigr) = \sum_i (r_i \wedge 1) e_i. \]
\end{lem}
\begin{proof}
The elements $r_ie_i$ are pairwise disjoint by \rlem{riesz}, so their sum is their join.
Since $\tau$ preserves binary joins by \rlem{tau}.\eqref{it:tau-vee}, it is enough to show that $\tau(re) = (r \wedge 1) e$.

If $r \leq 1$, then $re \leq e \in U$, so $re \in U$ and $\tau(re) = re = (r \wedge 1) e$.
Suppose $r \geq 1$. Monotonicity gives $e = \tau e \le \tau(re)$.
By \rlem{unit}.\eqref{it:unit-full}, $e \wedge (y - e)^+ = 0$ for every $y \in U$.
Taking $y = \tau(re)$, we get $e \wedge (\tau(re) - e) = 0$.
On the other hand, $\tau(re) - e\le re - e = (r - 1) e$.
By \rlem{riesz}, $\tau(re)-e = ((r - 1) e) \wedge (\tau(re) - e) = 0$.
Thus, $\tau(re) = e = (r \wedge 1) e$.
\end{proof}

\begin{prop}[counit]
Let $(L,I)$ be an integration space.
The map
\begin{align*}
& \Phi : \Simp(\Char(L)) \to L \\
& \Phi\bigl(\sum_i r_i[e_i] \bigr) = \sum_ir_ie_i
\end{align*}
is a well-defined injective isometric $\tau$-Riesz homomorphism that preserves the integral.

If $(L,I)$ is complete, then $\Phi$ extends to an injective isometric $\tau$-Riesz homomorphism $\overline{\Phi} : \Lone(\Simp(\Char(L))) \to L$ that preserves the integral.
\end{prop}
\begin{proof}
This map is well defined by \rlem{reduced}.\eqref{it:ext} and \rlem{lgroup}.\eqref{it:modular}.
To prove that it is a Riesz homomorphism, it is enough to show $\Phi(|s|) = |\Phi(s)|$ by \rlem{riesz}.
We can choose a representation $s = \sum_i r_i[e_i]$ so that $e_i$ are pairwise disjoint.
Then $|s| = \sum_i |r_i|[e_i]$ and $\Phi(|s|) = |\Phi(s)|$ by \rlem{lgroup}.\eqref{it:sum-abs} and \rlem{riesz}.

To prove that $\Phi(\tau s) = \tau(\Phi(s))$, we can assume that $s \geq 0$ by \rlem{riesz-pos}.\eqref{it:riesz-hom}.
Thus, we can choose a representation $s = \sum_i r_i[e_i]$ such that $e_i$ are pairwise disjoint and $r_i \geq 0$.
Now, the claim follows from \rlem{tau-simple}.

Clearly, $\Phi$ preserves the integral.
For the isometry,
\[ \norm{\Phi(s)} = I\Bigl|\sum_ir_ie_i\Bigr| = I\Bigl(\sum_i|r_i|e_i\Bigr) = \sum_i|r_i| \mu(e_i) = \norm s. \]

To prove that a Riesz homomorphism $\Phi$ is injective, it is enough to show that $\Phi(s) = 0$ implies $s = 0$ for $s \geq 0$.
So, choose a representation $s = \sum_i r_i[e_i]$ such that $e_i$ are pairwise disjoint and $r_i \geq 0$.
Then $\Phi(s) = 0$ implies that $r_i e_i = 0$ for all $i$.
For each $i$, either $r_i = 0$ or $e_i = 0$.
In both cases, $r_i[e_i] = 0$.
Thus, $s = 0$.

Finally, suppose that $(L,I)$ is complete.
Then $\Phi$ extends to an isometric $\tau$-Riesz homomorphism $\overline{\Phi}$ by the universal property of the completion.
It is injective since it is an isometry with a complete domain.
\end{proof}

Now, we compare a measure ring $B$ with $\Char(\Simp(B))$ and $\Char(\Lone(\Simp(B)))$.
To do this, we need a few lemmas.

\begin{lem}[rounding]
Let $B$ be a Boolean ring and $s \in \Simp(B)$.
Then there is $a \in B$ with $\bigl|[a]-s\bigr|=\bigl|\tau(2s)-s\bigr|$.
\end{lem}
\begin{proof}
Write $s=\sum_ir_i[a_i]$ over a disjoint family.
Let $\chi(r)=1$ if $r>\tfrac12$ and $\chi(r)=0$ if $r\le\tfrac12$.
Put $a=\bigvee_{r_i>1/2}a_i$, so that $[a]=\sum_i\chi(r_i)[a_i]$.
All operations are coefficientwise, so it suffices that $|\chi(r)-r|=|(2r\wedge1)-r|$ for every rational $r$.
If $r\le\tfrac12$, both sides are $|r|$.
If $r>\tfrac12$, both sides are $|1-r|$.
\end{proof}

\begin{lem}[defect]
Let $L$ be a $\tau$-Riesz space, $e\in\Char(L)$ and $x\in L$.
Then $|\tau(2x)-x| \leq 3|x-e|$.
\end{lem}
\begin{proof}
Since $\tau(2e)=e$, \rlem{tau-lipschitz} gives $|\tau(2x)-x| \le |\tau(2x)-\tau(2e)| + |e-x| \le |2x-2e|+|x-e| = 3|x-e|$.
\end{proof}

Now, we can show that $B$ is isomorphic to $\Char(\Simp(B))$:

\begin{prop}[meas-int]
Let $(B,\mu)$ be a measure ring, not necessarily complete.
Then $\eta : B \to \Char(\Simp(B))$, $\eta(a) = [a]$ is an isomorphism of measure rings.
\end{prop}
\begin{proof}
It is clear that $[a]$ is Boolean and that $\eta$ preserves the measure.
We prove that $\eta$ is a ring homomorphism.
For every $a,b \in B$, we have $[a] + [b] = |[a] - [b]| = |[a \setminus b] - [b \setminus a]| = [a \setminus b] + [b \setminus a] = [(a \setminus b) \vee (b \setminus a)] = [a + b]$
and $[a] [b] = [a] \wedge [b] = ([ab] + [a \setminus b]) \wedge ([ab] + [b \setminus a]) = [ab]$.

Injectivity of $\eta$ follows from \rlem{reduced}.\eqref{it:cmp}: if $[a] = 0$, then $a = 0$.
Surjectivity follows from \rlem{rounding}: for $s \in \Char(\Simp(B))$, we have $a$ with $|[a]-s| = 0$, so $[a] = s$.
\end{proof}

Let $f : L \to L'$ be a $\tau$-Riesz homomorphism.
Then it restricts to a map $\Char(f) : \Char(L) \to \Char(L')$.
This map is a ring homomorphism since the ring operations are expressed in terms of Riesz operations.
If $L$ and $L'$ are integration spaces and $f$ preserves the integral, then $\Char(f)$ preserves the measure since it is simply a restriction of the integral.

Now, given a complete measure ring $(B,\mu)$, we can define $\overline{\eta} : B \to \Char(\Lone(\Simp(B)))$
as the composite of $\eta : B \to \Char(\Simp(B))$ and the map $\Char(\Simp(B)) \to \Char(\Lone(\Simp(B)))$ induced by the completion.
The following proposition is a version of \rprop{meas-int} for complete measure rings that shows that $\overline{\eta}$ is an isomorphism:

\begin{prop}[comp-meas-int]
Let $(B,\mu)$ be a complete measure ring.
Then $\overline{\eta}$ is an isomorphism between $B$ and $\Char(\Lone(\Simp(B)))$.
\end{prop}
\begin{proof}
This map is a measure-preserving ring homomorphism, so it is enough to show that it is injective and surjective.
We verify injectivity first.
If $\overline{\eta}(a) = 0$, then $\mu(a) = I(\overline{\eta}(a)) = 0$.
Since $B$ is complete, this implies that $a = 0$.

To prove surjectivity, it is enough to show that the image of $\overline{\eta}$ is dense since $B$ is complete.
Let $e \in \Char(\Lone(\Simp(B)))$ and $\varepsilon > 0$.
Since $\Simp(B)$ is dense in $\Lone(\Simp(B))$, there exists $s \in \Simp(B)$ with $\norm{s-e} < \varepsilon/4$.
By \rlem{rounding}, there exists $a \in B$ such that $\norm{\overline{\eta}(a) - s} = \norm{[a] - s} = \norm{\tau(2s) - s}$.
By \rlem{defect}, $\norm{\tau(2s) - s} \leq 3 \norm{s - e}$.
Adding $\norm{s - e}$, we get $\norm{\overline{\eta}(a) - e} \leq \norm{\overline{\eta}(a) - s} + \norm{s - e} \leq 4 \norm{s - e} < \varepsilon$.
\end{proof}

\subsection{Comparison of categories}

In this subsection, we discuss the relationship between categories of measure rings and integration spaces.

\begin{defn}
We use the following categories.
\begin{itemize}
\item $\mathbf{MR}$: the category of measure rings and measure-preserving ring homomorphisms.
\item $\mathbf{CMR}$: the full subcategory of $\mathbf{MR}$ of complete measure rings.
\item $\mathbf{IS}$: the category of integration spaces and integral-preserving $\tau$-Riesz homomorphisms.
\item $\mathbf{CIS}$: the full subcategory of $\mathbf{IS}$ of complete integration spaces.
\item $\mathbf{IS}_\mathrm{reg}$: the full subcategory of $\mathbf{IS}$ of regular integration spaces.
\item $\mathbf{CIS}_\mathrm{reg}$: the intersection of $\mathbf{CIS}$ and $\mathbf{IS}_\mathrm{reg}$.
\end{itemize}
\end{defn}

We already saw before \rprop{comp-meas-int} that $\Char$ is a functor $\mathbf{IS} \to \mathbf{MR}$.
Similarly, $\Simp$ is a functor $\mathbf{MR} \to \mathbf{IS}$ given by $\Simp(f)(\sum_i r_i[a_i]) = \sum_i r_i[f(a_i)]$.
The following proposition shows that these functors are adjoint and that $\Simp$ is fully faithful:

\begin{prop}
The functor $\Simp : \mathbf{MR} \to \mathbf{IS}$ is fully faithful and left adjoint to $\Char : \mathbf{IS} \to \mathbf{MR}$.
The unit of the adjunction is $\eta$ from \rprop{meas-int}.
The counit of the adjunction is $\Phi$ from \rprop{counit}.
\end{prop}
\begin{proof}
It is straightforward to check that $\eta$ and $\Phi$ are natural and that the triangle identities hold.
Since the unit $\eta$ is an isomorphism by \rprop{meas-int}, the left adjoint $\Simp$ is fully faithful.
\end{proof}

By \rprop{int-char}, $\Char$ restricts to a functor $\Char : \mathbf{CIS} \to \mathbf{CMR}$.
The following proposition shows that it is still a right adjoint and its left adjoint is still fully faithful:

\begin{prop}
The functor $\Lone \circ \Simp : \mathbf{CMR} \to \mathbf{CIS}$ is fully faithful and left adjoint to $\Char : \mathbf{CIS} \to \mathbf{CMR}$.
The unit of the adjunction is $\overline{\eta}$ from \rprop{comp-meas-int}.
The counit of the adjunction is $\overline{\Phi}$ from \rprop{counit}.
\end{prop}
\begin{proof}
The naturality of $\overline{\eta}$ and $\overline{\Phi}$ as well as triangle identities for them follow from the corresponding properties of $\eta$ and $\Phi$.
Since the unit $\overline{\eta}$ is an isomorphism by \rprop{comp-meas-int}, the left adjoint $\Lone \circ \Simp$ is fully faithful.
\end{proof}

Since $\Simp(B)$ is always regular, the adjunction $\Simp \dashv \Char$ restricts to an adjunction between $\mathbf{MR}$ and $\mathbf{IS}_\mathrm{reg}$.
Since the completion preserves regularity, the adjunction $\Lone \circ \Simp \dashv \Char$ restricts to an adjunction between $\mathbf{CMR}$ and $\mathbf{CIS}_\mathrm{reg}$.
We record this fact as a corollary:

\begin{cor}[meas-int-reg]
The category $\mathbf{CMR}$ is equivalent to a full coreflective subcategory of $\mathbf{CIS}_\mathrm{reg}$.
\end{cor}

We will later see that the regularity condition is necessary to further develop the integration theory, so we restrict our attention to $\mathbf{CIS}_\mathrm{reg}$.
Classically, this category is equivalent to $\mathbf{CMR}$, so nothing is lost by working with measures instead of integrals.
Constructively, we can prove only the weaker \rcor{meas-int-reg}.
In particular, the Haar integrals of \rexample{haar}, our fundamental example, are regular, but we do not know whether they belong in general to the full subcategory corresponding to $\mathbf{CMR}$.
This suggests that, from the constructive standpoint, integrals are more fundamental than measures.

\section{Functional calculus}
\label{sec:calculus}

In this section, we define a functional calculus on a $\tau$-Riesz space, which allows us to treat its elements as if they were real-valued functions.
To construct the functional calculus, we use the Stone--Yosida theorem, which applies to a Riesz space with a strong unit.
For this reason, we show how to embed any bounded $\tau$-Riesz space (\rdefn{bounded-riesz}) into one with a strong unit (\rprop{unitization}).

The Stone--Yosida theorem embeds a $\tau$-Riesz space with a strong unit into the space of real-valued functions on a certain locale.
The image of this embedding is dense, but it is hard to characterize it in general.
We introduce a certain completeness condition, which allows us to give a simple description of the image.
We then use this description to show that the image is closed under certain functions on real numbers, which gives us the functional calculus on the original $\tau$-Riesz space.

\subsection{Bounded $\tau$-Riesz spaces}

We introduce bounded $\tau$-Riesz spaces and show that every such space embeds into a Riesz space with a strong unit.

\begin{defn}[bounded-riesz]
A $\tau$-Riesz space is \emph{bounded} if every element $a$ is bounded: $\tau_M|a|=|a|$ for some $M>0$.
We say that $a$ is \emph{bounded by $M$} if $\tau_M|a|=|a|$.
\end{defn}

To work with bounded elements, it is convenient to introduce the following relation.
Let $L$ be a $\tau$-Riesz space.
For $x \in L$ and $r \in \mathbb{Q}$ we write $x \preceq r$ if $r \ge 0$ and $x \le ru$ for some $u \in U = \{ u \in L^+ \mid \tau u = u \}$.
If $r>0$, then $x \le ru$ implies that $x^+/r \leq u \in U$, so $x^+/r$ belongs to $U$ by \rlem{unit}.\eqref{it:unit-down}. 
Thus, $x \preceq r$ if and only if $\tau_r(x^+) = x^+$ for $r>0$.
In particular, $a$ is bounded by $M$ if and only if $|a| \preceq M$.

The following lemma records several elementary properties of the relation $\preceq$:

\begin{lem}[levels]
Let $L$ be a $\tau$-Riesz space, $x,y,z \in L$, and $q,r,s,t\in\mathbb{Q}$.
\begin{enumerate}
\item \label{it:lev-basic} If $x \leq y \preceq r \leq s$, then $x \preceq s$; if $x\preceq r$ and $y\preceq s$, then $x+y\preceq r+s$;
if $x,y\preceq r$, then $x\vee y\preceq r$ and $x^+\preceq r$; if $x\preceq r$ and $q\ge0$, then $qx\preceq qr$; if $x \preceq 0$, then $x\le0$.
\item \label{it:lev-max} Let $r>0$. Then $\tau_rx\le x$ and $\tau_rx\preceq r$, and $y\le\tau_rx$ whenever $y\preceq r$ and $y\le x$.
\item \label{it:lev-disj} If $r>0$ and $y\preceq r$, then $(x-\tau_rx)\wedge(y-\tau_rx)^+=0$.
\item \label{it:lev-diff} If $r>0$, $t\ge0$, and $0\le x\preceq r+t$, then $x - \tau_r x \preceq t$.
\item \label{it:lev-trunc} If $r>0$, then $z - \tau_r x \le (z-x)^+ \vee (z^+ - \tau_r z^+)$.
\end{enumerate}
\end{lem}
\begin{proof}
\eqref{it:lev-basic} Most of the properties follow easily from \rlem{unit}; for the sum use $ru+sv\le(r+s)(u\vee v)$.

\eqref{it:lev-max} The first two claims follow from (T) and $\tau(x/r)\le\tau((x/r)^+)\in U$.
If $y\le ru$ with $u\in U$ and $y\le x$, then (T) for the pair $(x/r,u)$ gives $y/r \le (x/r)\wedge\tau u \le \tau(x/r) \le \tau((x/r)^+) \in U$.

\eqref{it:lev-disj} Let $c=\tau_rx$ and $z = (x-c) \wedge (y-c)^+$.
Then $c+z\le x$ and $c+z\le c+(y-c)^+=c\vee y\preceq r$, so $c+z\le c$ by \eqref{it:lev-max}, and $z=0$.

\eqref{it:lev-diff} Let $\lambda=r/(r+t)$ and $\mu=t/(r+t)$.
Then $\lambda x \preceq r$ and $\lambda x \le x$, so $\lambda x \le \tau_r x$ by \eqref{it:lev-max}.
Hence $x - \tau_r x \le \mu x \preceq t$.

\eqref{it:lev-trunc} Let $D = z - \tau_r x$, $P=(z-x)^+$ and $Q = z^+ - \tau_r z^+$.
Then $D - P \le x - \tau_r x$ and $D - Q = (z-z^+) + (\tau_r z^+ - \tau_r x) \le (\tau_r z^+ - \tau_r x)^+$.
So $D - P \vee Q = (D-P) \wedge (D-Q) \le (x - \tau_r x) \wedge (\tau_r z^+ - \tau_r x)^+ = 0$ by \eqref{it:lev-disj} with $y=\tau_r z^+$.
\end{proof}

We say that a $\tau$-Riesz space is \emph{separated} if the following condition holds:
\begin{enumerate}
\item[(T3)] \axitem{T3} if $\tau(na)=na$ for all $n\in\mathbb N$, then $a\le0$;
\end{enumerate}
The axiom \axref{T3} is Ball's third axiom~\cite{ball-truncated}.
We do not need his second axiom.
For a bounded $\tau$-Riesz space $L$, axiom \axref{T3} implies that $L$ is Archimedean:
\begin{enumerate}
\item[(Ar)] \axitem{Ar} if $na\le b$ for all $n\in\mathbb N$, then $a\le0$.
\end{enumerate}
Indeed, if $b$ is bounded by $M$, then $Mna^+ \le b^+ \preceq M$ for every $n$.
It follows that $na^+ \preceq 1$, so $\tau(na^+)=na^+$ for all $n$, and $a^+=0$ by \axref{T3}.

\begin{lem}[closed]
Let $L$ be a separated $\tau$-Riesz space, $x\in L$ and $q \in \mathbb{Q}_{\ge 0}$.
If $nx \preceq 1+nq$ for all $n \in \mathbb{N}$, then $x \preceq q$.
\end{lem}
\begin{proof}
If $q=0$, then $n x^+\preceq1$, that is, $\tau(nx^+)=nx^+$, for all $n$, and $x^+=0$ by \axref{T3}.
If $q>0$, put $y=x^+-\tau_qx^+$.
By \rlem{levels}.\eqref{it:lev-basic}, $x^+\preceq q+1/n$, so $y\preceq1/n$ by \rlem{levels}.\eqref{it:lev-diff}, and $ny\preceq1$.
By \axref{T3}, $y\le0$, so $x\le x^+\le\tau_qx^+\preceq q$.
\end{proof}

An element $1 \in L$ of a Riesz space $L$ is a \emph{strong unit} if $1 \ge 0$ and, for every $a \in L$, we have $a \leq n 1$ for some $n \in \mathbb{N}$.
Given any element $1 \in L^+$, we can make $L$ into a $\tau$-Riesz space by defining $\tau(a) = a \wedge 1$.
If $1$ is a strong unit, then this $\tau$-Riesz space is bounded since $\tau_n a = a \wedge n 1$.
For this $\tau$-Riesz space, \axref{T3} is equivalent to \axref{Ar}.

Let $L$ be a $\tau$-Riesz space.
We put an order on $\overline{L} = L \oplus \mathbb{Q}$: define $(a,r) \le (b,s)$ by $a-b \preceq s-r$.
Equivalently, $(a,r) \ge 0$ means the following:
\begin{itemize}
\item if $r>0$: $\tau_r(a^-)=a^-$;
\item if $r=0$: $a\ge0$;
\item $r<0$ is excluded.
\end{itemize}
The following proposition shows that $\overline{L}$ with this order is a Riesz space.

\begin{prop}[unitization]
Let $L$ be a $\tau$-Riesz space.
Then $\overline{L}$ is also a $\tau$-Riesz space with $\tau(x) = x \wedge (0,1)$, the map $a \mapsto (a,0)$ is a $\tau$-Riesz homomorphism $L \to \overline{L}$,
and the map $(a,r) \mapsto r$ is a Riesz homomorphism $\overline{L} \to \mathbb{Q}$.
The lattice operations are given by
\[(a,r)^+=\begin{cases}(a^+-\tau_r(a^-),\,r)&r>0,\\(a^+,\,0)&r=0,\\(a^+-\tau_{|r|}(a^+),\,0)&r<0.\end{cases}\]
If $L$ is bounded, then so is $\overline{L}$ with a strong unit $(0,1)$.
If $L$ is separated, then so is $\overline{L}$.
\end{prop}
\begin{proof}
By \rlem{levels}.\eqref{it:lev-basic}, $\le$ is a translation-invariant partial order, compatible with division by positive integers.
For antisymmetry, $a-b\preceq s-r$ and $b-a\preceq r-s$ force $r=s$, and then $a\le b\le a$.

Let $p$ be the right-hand side of the formula for $(a,r)^+$.
We show that $p$ is the least upper bound of $(a,r)$ and $(0,0)$.
Suppose $r>0$.
Then $(a,r)\le p$ because $a-(a^+-\tau_ra^-)=\tau_ra^--a^-\le0$, and $0\le p$ because $\tau_ra^--a^+\le\tau_ra^-\preceq r$.
Suppose that $(a,r)\le(c,s)$ and $0\le(c,s)$, that is, $a-c\preceq s-r$ and $-c\preceq s$.
Put $z=a^+-c=(a-c)\vee(-c)$; then $z^+\preceq s=r+(s-r)$.
By \rlem{levels}.\eqref{it:lev-trunc} with $x=a^-$,
\[a^+-\tau_ra^--c=z-\tau_ra^-\le(a-c)^+\vee(z^+-\tau_rz^+),\]
and both terms are $\preceq s-r$, the second by \rlem{levels}.\eqref{it:lev-diff}.
So $p\le(c,s)$.
The case $r<0$ is the same with $x=a^+$ and $k=|r|$ in place of $r$: here $z-a^+=-c$, and $z^+\preceq k+s$.
The case $r=0$ is immediate from $a^+-c=(a-c)\vee(-c)$.

The lattice operations are defined as follows: $x \vee y = (x - y)^+ + y$ and $x \wedge y = -(-x \vee -y)$.
Their universal properties follow from that of $(x-y)^+$.
The embedding $a\mapsto(a,0)$ preserves $(-)^+$ by the definition.
It follows that it also preserves the lattice operations.
We prove it preserves $\tau$:
\begin{align*}
(a,0) \wedge (0,1) & = -((-a,0) \vee (0,-1)) = -((-a,1)^+ - (0,1)) \\
& = (0,1) - (a^- - \tau(a^+),1) = (\tau(a^+) - a^-, 0) = (\tau a,0).
\end{align*}

The second coordinate of the formula for $(-)^+$ is $r\vee0$, so $(a,r) \mapsto r$ preserves $(-)^+$.
It follows that it preserves all lattice operations, so it is a Riesz homomorphism $\overline{L} \to \mathbb{Q}$.

Let $L$ be bounded.
If $a$ is bounded by $M$ and $n\ge M+r$, then $(a,r)\le n(0,1)$, so $(0,1)$ is a strong unit.

Let $L$ be separated.
If $n(a,r) \le (0,1)$ for all $n$, then $nr\le1$ for all $n$, so $r\le0$.
Moreover $na \preceq 1 - nr$ for all $n$, so $a \preceq -r$ by \rlem{closed}, that is, $(a,r)\le0$.
Thus, $\overline{L}$ satisfies \axref{T3}.
\end{proof}

\subsection{Uniform norm}

We introduce a norm on bounded $\tau$-Riesz spaces and show that, under suitable completeness conditions, dense subspaces admit a simple order-theoretic description.

\begin{defn}
The \emph{uniform norm} of an element $x$ of a bounded $\tau$-Riesz space is the upper real
\[ \norm{x}_\infty = \inf\{ q \in \mathbb{Q} \mid q>0,\ |x| \preceq q \}, \]
that is, $\norm{x}_\infty<r$ if and only if $|x| \preceq q$ for some $q<r$.
\end{defn}

The uniform norm makes a bounded $\tau$-Riesz space into a pseudometric space (with values in upper reals).
The following proposition shows that it is a metric space exactly when \axref{T3} holds:

\begin{prop}[uni-sep]
Let $L$ be a bounded $\tau$-Riesz space.
Then \axref{T3} holds for $L$ if and only if $\norm{a}_\infty = 0$ implies $a = 0$ for all $a \in L$.
\end{prop}
\begin{proof}
By the definition, $\norm{a}_\infty = 0$ if and only if $|a| \preceq \varepsilon$ for all $\varepsilon>0$.
This is equivalent to $\tau_\varepsilon |a| = |a|$, which is equivalent to $|a|/\varepsilon \in U$.
By \rlem{unit}.\eqref{it:unit-down}, we have that $|a|/\varepsilon \in U$ for all $\varepsilon>0$ if and only if $\tau(n|a|)=n|a|$ for all $n\in\mathbb N$.

Now, assume \axref{T3}.
Suppose $\norm{a}_\infty = 0$.
Then $\tau(n|a|)=n|a|$ for all $n \in \mathbb{N}$.
By \axref{T3}, this implies that $|a| \le 0$.
Therefore $a=0$.

Next, assume $\norm{a}_\infty = 0$ implies $a = 0$ for all $a \in L$.
Suppose $\tau(na)=na$ for all $n \in \mathbb{N}$.
Therefore $\tau(na^+)=na^+$, $\norm{a^+}_\infty = 0$, $a^+ = 0$, and $a \leq 0$.
\end{proof}

It would be too much to require the completeness for the whole space $L$ because it usually does not hold for spaces without a strong unit.
Instead, we consider the following property that requires completeness only on closed bounded subsets:

\begin{defn}
Let $L$ be a bounded $\tau$-Riesz space.
For $s \in L$, we write
\[ L_s = \{ a \in L \mid |a| \leq s \}. \]
We say that $L$ is \emph{boundedly complete} if it is separated and $L_s$ is complete in the norm $\norm{\cdot}_\infty$ for every $s \in L$.
\end{defn}

Since the uniform norm is defined by the lattice operations and $\tau$ alone, a $\tau$-Riesz homomorphism $\varphi$ satisfies $\norm{\varphi x}_\infty \le \norm{x}_\infty$,
and if $\varphi$ is injective, then $\norm{\varphi x}_\infty=\norm{x}_\infty$.
In particular, the uniform norm on a $\tau$-Riesz subspace agrees with the uniform norm on the ambient space.
For a Riesz subspace $L$ of a Riesz space $B$, we write $\Ideal{L}$ for the set $\{ b \in B \mid |b| \le s \text{ for some } s \in L \}$.

\begin{lem}
Let $B$ be a separated $\tau$-Riesz space, and let $L \subseteq B$ be a bounded $\tau$-Riesz subspace.
\begin{enumerate}
\item \label{it:ideal-dense} If $L$ is dense in $\Ideal L$, then $L_s$ is dense in $B_s$ for every $s \in L$.
\item \label{it:ideal-eq} If $L$ is dense in $\Ideal L$ and boundedly complete, then $L=\Ideal L$.
\end{enumerate}
\end{lem}
\begin{proof}
\eqref{it:ideal-dense}
Let $b \in B_s$ and $\varepsilon>0$.
We need to find $a' \in L_s$ such that $\norm{b-a'}_\infty < \varepsilon$.
Density of $L$ gives $a \in L$ with $\norm{b-a}_\infty < \varepsilon$, that is, $|b-a|\preceq\varepsilon'$ for some $\varepsilon'<\varepsilon$.
Put $a' = (a\wedge s)\vee(-s)$; it lies in $L_s$.
Since $|b| \le s$, clipping to $B_s$ does not increase the distance to $b$, so $|b-a'| \le |b-a| \preceq \varepsilon' < \varepsilon$, and $\norm{b-a'}_\infty < \varepsilon$.

\eqref{it:ideal-eq}
This follows from \eqref{it:ideal-dense} and the fact that a complete dense subset of a separated space is the whole space.
\end{proof}

\begin{cor}[bound-comp]
Let $L$ be a boundedly complete $\tau$-Riesz space, $B$ a separated $\tau$-Riesz space, and $\varphi : L \to B$ an injective $\tau$-Riesz homomorphism.
If the image of $\varphi$ is dense in $\Ideal{\varphi(L)}$, then $\varphi$ restricts to an isomorphism $L \simeq \Ideal{\varphi(L)}$.
\end{cor}

\subsection{The Stone--Yosida representation}

For a locale $X$, we write $C(X)$ for the set of localic maps $X \to \mathbb{R}$.
It is a $\tau$-Riesz space under the operations induced by the localic maps $+,\vee : \mathbb{R} \times \mathbb{R} \to \mathbb{R}$,
ordered by $f \le g$ if and only if $f \vee g = g$, with $\tau(f) = f \wedge 1$, and a rational $r$ gives the constant function $r\in C(X)$.

\begin{thm}[sy][Stone--Yosida]
Let $A$ be a Riesz space with a strong unit $1$.
Then there are a locale $\mathrm{Spec}(A)$ and a Riesz homomorphism $\eta : A \to C(\mathrm{Spec}(A))$ such that:
\begin{enumerate}
\item \label{it:sy-unit} $\eta(1)=1$, hence $\eta(r\cdot1)=r$ for every $r \in \mathbb{Q}$;
\item \label{it:sy-order} $\eta(a)\le0$ if and only if $a\le r\cdot1$ for every rational $r>0$;
\item \label{it:sy-dense} the image is uniformly dense: for every $h\in C(\mathrm{Spec}(A))$ and every rational $\varepsilon>0$ there is $a\in A$ with $|h-\eta(a)|\le\varepsilon$.
\end{enumerate}
In particular, if $A$ is Archimedean, then $\eta(a) \le \eta(b)$ implies $a \le b$, and $\eta$ is injective.
\end{thm}
\begin{proof}
A constructive proof of this theorem is given by Coquand~\cite{coquand-stone}.
We give here a sketch of the proof.
The frame of the locale $\mathrm{Spec}(A)$ is generated by symbols $D(a)$ for $a \in A$, subject to certain relations, including the continuity axiom
\[ D(a)=\bigvee_{r>0}D(a-r\cdot1). \]
The map $\eta(a)$ is the localic map with $\eta(a)^*(p,q) = D\bigl((a-p\cdot1)\wedge(q\cdot1-a)\bigr)$.

For~\eqref{it:sy-order}, $\eta(a) \le 0$ means that $\eta(a)^*(0,\infty)=D(a)$ is $0$ in $\mathrm{Spec}(A)$.
By~\cite[Theorem~2.7]{coquand-stone} and the continuity axiom, this holds if and only if $(a-r\cdot1)^+=0$ for every rational $r>0$, which is equivalent to $a \leq r \cdot 1$.
The density~\eqref{it:sy-dense} is~\cite[Theorem~3.3]{coquand-stone}.
For the last claim, if $a\le r\cdot1$ for every rational $r>0$, then $na\le1$ for every $n\ge1$, so $a\le0$; apply this to $a-b$.
\end{proof}

\begin{remark}
In~\cite{coquand-stone}, ``Archimedean'' means that $1$ is a strong unit; this is not the Archimedean property \axref{Ar} that we refer to in \rthm{sy}.
The property \axref{Ar} is not assumed in~\cite{coquand-stone}.
\end{remark}

\begin{lem}[sy-iso]
Let $L$ be a boundedly complete $\tau$-Riesz space and $\overline{L}$ its unitization (\rprop{unitization}).
Let $\widehat{L}$ be the image of $L$ in $C(\mathrm{Spec}(\overline{L}))$.
Then the map $a \mapsto \eta(a,0)$ induces an isomorphism $L \simeq \Ideal{\widehat{L}}$.
\end{lem}
\begin{proof}
By \rcor{bound-comp}, it is enough to show that $\widehat{L}$ is dense in $\Ideal{\widehat{L}}$.
Let $h\in\Ideal{\widehat L}$ and let $\varepsilon>0$ be rational.
Then $|h| \le \eta(s,0)$ for some $s\in L$.
We need to find $a \in L$ such that $\norm{h-\eta(a,0)}_\infty < \varepsilon$.

By \rthm{sy}.\eqref{it:sy-dense}, choose $(a,r)\in \overline{L}$ with $|h-\eta(a,r)|\le\varepsilon/4$.
Then $|\eta(a,r)| \le |h|+\varepsilon/4 \le \eta(s,0)+\varepsilon/4 = \eta(s,\varepsilon/4)$.
Since $\eta$ reflects the order of $\overline{L}$, we have $|(a,r)|\le(s,\varepsilon/4)$ in $\overline{L}$.
The map $(a,r)\mapsto r$ is a Riesz homomorphism $\overline{L}\to\mathbb{Q}$ by \rprop{unitization}, so comparing second coordinates gives $|r|\le\varepsilon/4$.
Hence, $|h-\eta(a,0)|\le|h-\eta(a,r)|+|r|\le\varepsilon/2$.
It follows that $\norm{h-\eta(a,0)}_\infty < \varepsilon$.
\end{proof}

\subsection{Functional calculus and inequalities}

The functional calculus turns certain functions on real numbers $\mathbb{R}^n \to \mathbb{R}$ into functions $L^n \to L$ on a boundedly complete $\tau$-Riesz space $L$.
To describe the class of applicable functions, we first recall that localic maps $\mathbb{R}^n \to \mathbb{R}$ on the locale of real numbers
correspond bijectively to functions $\mathbb{R}^n \to \mathbb{R}$ on Dedekind real numbers which are uniformly continuous on bounded sets \cite{palmgren-metric-locales, palmgren-cont, cover-spaces}.
Moreover, this bijection preserves composition.
We call such functions \emph{cover maps} following \cite{cover-spaces}.
We will freely identify cover maps with the corresponding localic maps.

We write $\Cz(\mathbb{R}^n)$ for the set of cover maps $\varphi$ that are \emph{linearly bounded at $0$}:
for every $M$ there is $C$ with $|\varphi(x_1, \ldots, x_n)|\le C \sum_i |x_i|$ whenever $|x_1|, \ldots, |x_n| \le M$.
It is a $\tau$-Riesz space, closed under composition, and it contains:
\begin{itemize}
\item the coordinates $x_1,\dots,x_n$;
\item $x_1x_2$;
\item $|x|^p$ for $p\ge1$;
\item $x\wedge r$ and the clipping functions $c_M(t)=(t\wedge M)\vee(-M)$, for reals $r,M>0$.
\end{itemize}

We are ready to construct the functional calculus for cover maps that are linearly bounded at $0$:

\begin{thm}[calc]
Let $L$ be a boundedly complete $\tau$-Riesz space.
For every $n$, every $f\in L^n$ and every $\varphi\in\Cz(\mathbb{R}^n)$, there is an element $\varphi(f)\in L$ such that:
\begin{enumerate}
\item \label{it:calc-hom} for fixed $f$, the map $\varphi\mapsto\varphi(f)$ is a $\tau$-Riesz homomorphism;
\item \label{it:calc-comp} $x_i(f)=f_i$ and $(\varphi\circ(\psi_1,\dots,\psi_m))(f)=\varphi(\psi_1(f),\dots,\psi_m(f))$;
\item \label{it:calc-box} if $f_i$ is bounded by $M_i$ and $\varphi,\psi\in\Cz(\mathbb{R}^n)$ satisfy $\varphi\le\psi$ on the box $\prod_i[-M_i,M_i]$, then $\varphi(f)\le\psi(f)$.
\end{enumerate}
\end{thm}
\begin{proof}
By \rlem{sy-iso}, $L$ is isomorphic to
\[ \Ideal{\widehat{L}} = \{ f \in C(\mathrm{Spec}(\overline{L})) \mid \exists a \in L, |f| \leq \eta(a,0) \}. \]

Postcomposition with a cover map $\varphi : \mathbb{R}^n \to \mathbb{R}$ gives us a function $f \mapsto \varphi(f) : C(\mathrm{Spec}(\overline{L}))^n \to C(\mathrm{Spec}(\overline{L}))$.
Thus, we just need to show that $\Ideal{\widehat{L}}$ is closed under $f \mapsto \varphi(f)$ whenever $\varphi$ is linearly bounded at $0$.

Let $f = (f_1, \ldots, f_n) \in C(\mathrm{Spec}(\overline{L}))^n$ be such that $|f_i| \leq \eta(a_i,0)$.
Since $L$ is bounded, $a_i$ are bounded by some $M$.
It follows that $f_i$ are also bounded by $M$.
Let $\varphi$ be a linearly bounded at $0$ cover map.
Then there exists $C$ such that $|\varphi(x)| \leq C \sum_i |x_i|$ for all $x \in [-M,M]^n$.
Define $\psi(x) = C \sum_i |x_i|$ and $c = (c_M, \ldots, c_M)$.
Since $|\varphi| \leq \psi$ on $[-M,M]^n$, we have $|\varphi| \circ c \leq \psi \circ c$ everywhere.
Now, $|\varphi(f)| = |(\varphi \circ c)(f)| \leq (\psi \circ c)(f) = \psi(f) = C \sum_i |f_i| \leq C \sum_i \eta(a_i,0) = \eta(C \sum_i a_i, 0)$.
This shows that $\varphi(f)$ belongs to $\Ideal{\widehat{L}}$.

Properties \eqref{it:calc-hom} and \eqref{it:calc-comp} follow from the corresponding identities in $C(\mathrm{Spec}(\overline{L}))$.
We prove \eqref{it:calc-box}.
Let $c=(c_{M_1},\dots,c_{M_n})$.
Then $\varphi \circ c \leq \psi \circ c$, and $\varphi(f) = (\varphi \circ c)(f) \leq (\psi \circ c)(f) = \psi(f)$.
\end{proof}

Since the product of real numbers is linearly bounded at $0$, it induces a product on $L$: $fg = (x_1 x_2)(f,g)$.
Similarly, for $p \ge 1$, the function $| \cdot |^p$ induces the power on $L$: $|f|^p = (|x|^p)(f)$.
For $\lambda \in \mathbb{R}$, the function $x \mapsto \lambda x$ is linearly bounded at $0$, so it induces multiplication by real scalars on $L$, making it into a real vector space.
Inequalities of real numbers induce inequalities between elements of $L$.
We give a few examples of this principle:

\begin{cor}[pw]
Let $L$ be a boundedly complete $\tau$-Riesz space.
Let $f,g \in L$, $\lambda \in \mathbb{R}$, and $p,q \ge 1$.
\begin{enumerate}
\item\label{it:pw-prod} The product makes $L$ into a non-unital commutative ring, $|fg|=|f||g|$, and $f^2 \ge 0$.
If $f$ is bounded by $M$, then $|fg|\le M|g|$.
\item\label{it:pw-pow} $|\lambda f|^p=|\lambda|^p|f|^p$, $|f|^1=|f|$, and $|f|^2=f^2$.
If $f$ is bounded by $M$, then $|f|^p\le M^{p-1}|f|$.
\item\label{it:pw-young} (Young) If $1/p+1/q=1$, then $|fg|\le|f|^p/p+|g|^q/q$.
\item\label{it:pw-convex} (Convexity) $|\lambda f+(1-\lambda)g|^p\le\lambda|f|^p+(1-\lambda)|g|^p$ for $0\le\lambda\le1$.
\end{enumerate}
\end{cor}
\begin{proof}
Each item is an inequality or identity between functions in $\Cz$ that holds on $\mathbb{R}^n$, or on the box given by the bounds.
The corresponding inequalities of real numbers are either elementary or standard.
\end{proof}

\section{Lebesgue spaces}
\label{sec:lebesgue}

In this section, we define the spaces $\Lp^p$ and extend the functional calculus to them.
The functional calculus of Section~\ref{sec:calculus} requires a bounded and boundedly complete $\tau$-Riesz space, but a complete integration space usually contains unbounded elements.
For this reason, we introduce \emph{full} integration spaces, which satisfy both conditions.
They can be characterized either as the subspaces of bounded elements of complete regular integration spaces, or intrinsically (\rdefn{full}).

Nothing is lost by passing to full spaces: a complete regular integration space is the completion of its full subspace.
Moreover, the categories of complete regular integration spaces $\mathbf{CIS}_\mathrm{reg}$ and full integration spaces $\mathbf{FIS}$ are equivalent (\rprop{cis-fis}).

The functional calculus allows us to define the $\Lp^p$-norm on a full integration space for every $1 \leq p < \infty$, and we define $\Lp^p$ as the completion under this norm.
Thus, a full integration space is a common dense subspace of the spaces $\Lp^p$ for all $1 \leq p < \infty$.

To compare these completions, we embed them into a common space $\Lp^0$ of measurable elements, which is the completion of the full integration space with respect to convergence in measure.
The functional calculus extends to $\Lp^0$, where it is defined for a larger class of functions (\rthm{calc0}).
In particular, $\Lp^0$ is a commutative algebra, and the powers $|u|^p$ are defined for all its elements.
This allows us to characterize $\Lp^p$ as in the classical definition: it consists of those $u \in \Lp^0$ for which $|u|^p$ belongs to $\Lp^1$ (\rprop{Lp-char}).
We then describe a class of functions which induce continuous maps between $\Lp^p$-spaces (\rthm{calc-Lp}).
For example, this gives the general form of H\"older's inequality (\rcor{Lp-prod}).

Finally, we define $\Lp^\infty$ as the space of bounded elements of $\Lp^0$.
Its norm takes values in upper reals, and it is a commutative Banach algebra with respect to this norm (\rthm{Linf-banach}).
The original full integration space can be recovered as the intersection of $\Lp^1$ and $\Lp^\infty$ (\rprop{Linf-Lp}).

\subsection{Full integration spaces}
\label{sec:full-spaces}

We first give the intrinsic definition of full spaces and then compare them with complete regular integration spaces.
We also show that the underlying $\tau$-Riesz space of a full integration space is boundedly complete, so it supports the functional calculus.

\begin{defn}[full]
A \emph{full integration space} is a regular integration space $(L,I)$ such that $L$ is a bounded $\tau$-Riesz space and
\begin{itemize}
\item[(S)] \axitem{S} it is separated: $I|a|=0$ implies $a=0$;
\item[(C)] its unit ball $B_1=\{a \in L \mid a\text{ is bounded by }1\}$ is complete for $\norm{\cdot}_1$.
\end{itemize}
\end{defn}

\begin{remark}
In a bounded $\tau$-Riesz space, the second regularity axiom \axref{R2} is automatic: $\tau_M f = f$ as soon as $f$ is bounded by $M$.
\end{remark}

\begin{lem}[full-bound]
Let $L$ be a full integration space and $M > 0$.
Then \[ B_M = \{ a \in L \mid a \text{ is bounded by } M \} \] is complete for $\norm{\cdot}_1$.
\end{lem}
\begin{proof}
The maps $a \mapsto a/M : B_M \to B_1$ and $a \mapsto Ma : B_1 \to B_M$ are mutually inverse Lipschitz maps.
It follows that $B_M$ is complete if and only if $B_1$ is.
\end{proof}

Let $L$ be a $\tau$-Riesz space.
We will write $B(L)$ for the set of bounded elements of $L$.
By \rlem{levels}.\eqref{it:lev-basic} and \rlem{tau-lipschitz}, it is a $\tau$-Riesz subspace of $L$.
If $(L,I)$ is an integration space, then the restriction of $I$ to $B(L)$ makes it into an integration space too.
We denote this integral by the same letter $I$.

To approximate arbitrary elements by bounded ones, we truncate them on both sides.
For $a \in L$ and a rational $M > 0$, define $c_M(a) = \tau_M(a^+) - \tau_M(a^-)$.
Since $0 \le \tau_M(a^\pm) \le a^\pm$ and $a^+ \wedge a^- = 0$, the elements $\tau_M(a^+)$ and $\tau_M(a^-)$ are disjoint.
By \rlem{lgroup}.\eqref{it:symm-diff} and \rlem{tau}.\eqref{it:tau-vee}, it follows that
\[ |c_M(a)| = \tau_M(a^+) + \tau_M(a^-) = \tau_M(a^+) \vee \tau_M(a^-) = \tau_M |a|. \]
In particular, $c_M(a)$ is bounded by $M$ by \rlem{tau}.\eqref{it:tau-idemp}.
Similarly, $a^+ - \tau_M(a^+)$ and $a^- - \tau_M(a^-)$ are disjoint, so
\[ |a - c_M(a)| = (a^+ - \tau_M(a^+)) + (a^- - \tau_M(a^-)) = |a| - \tau_M |a|. \]

\begin{lem}[full-dense]
Let $(L,I)$ be a complete regular integration space.
Then $B(L)$ is a full integration space and it is dense in $L$.
\end{lem}
\begin{proof}
Regularity and separatedness are inherited from $L$.
The unit ball in $B(L)$ coincides with the unit ball in $L$, which is complete as a closed subset of a complete space.
This shows that $B(L)$ is a full integration space.

Let $a \in L$ and $\varepsilon>0$.
By \axref{R2}, there exists $M>0$ such that $I(|a|) < I(\tau_M |a|) + \varepsilon$.
Then $\norm{a - c_M(a)}_1 = I(|a| - \tau_M |a|) = I(|a|) - I(\tau_M |a|) < \varepsilon$.
Since $c_M(a)$ is bounded, this shows that $B(L)$ is dense in $L$.
\end{proof}

We denote the full subcategory of $\mathbf{IS}$ consisting of full integration spaces by $\mathbf{FIS}$.
Morphisms of integration spaces preserve bounded elements.
It follows that a morphism $f : L \to K$ of complete regular integration spaces restricts to a morphism $B(f) : B(L) \to B(K)$.
This defines a functor $B : \mathbf{CIS}_\mathrm{reg} \to \mathbf{FIS}$.
Conversely, the completion functor restricts to $C : \mathbf{FIS} \to \mathbf{CIS}_\mathrm{reg}$.

\begin{lem}[full-compl-bound]
Let $K$ be a full integration space.
Then every bounded element of $C(K)$ lies in the image of the completion map $K \to C(K)$.
\end{lem}
\begin{proof}
Let $b \in C(K)$ be bounded by $M > 0$.
Since $|b - c_M(b)| = |b| - \tau_M |b| = 0$, we have $c_M(b) = b$.
By \rlem{tau-lipschitz} and \rlem{lgroup}.\eqref{it:join}, $|c_M(x) - c_M(y)| \le |x^+ - y^+| + |x^- - y^-| \le 2|x - y|$ for all $x,y \in C(K)$, so $c_M$ is $2$-Lipschitz for $\norm{\cdot}_1$.

Let $\varepsilon > 0$.
Since $K$ is dense in $C(K)$, there is $a \in K$ such that $\norm{a - b}_1 < \varepsilon/2$.
Then $c_M(a) \in B_M \subseteq K$ and $\norm{c_M(a) - b}_1 = \norm{c_M(a) - c_M(b)}_1 \le 2 \norm{a - b}_1 < \varepsilon$.
Thus, $b$ belongs to the closure of $B_M$ in $C(K)$.
By \rlem{full-bound}, $B_M$ is complete.
Since the map $K \to C(K)$ is an isometry, the image of $B_M$ is closed in $C(K)$, so $b$ belongs to this image.
\end{proof}

\begin{prop}[cis-fis]
The functors $B$ and $C$ establish an equivalence between the categories $\mathbf{CIS}_\mathrm{reg}$ and $\mathbf{FIS}$.
\end{prop}
\begin{proof}
Let $L$ be a complete regular integration space.
By \rlem{full-dense}, $B(L)$ is dense in $L$, so $L$ is naturally isomorphic to $C(B(L))$.

Conversely, let $K$ be a full integration space.
Since elements of $K$ are bounded, the completion map $K \to C(K)$ factors through the inclusion $B(C(K)) \to C(K)$.
Since $K$ is separated, the map $K \to B(C(K))$ is injective.
By \rlem{full-compl-bound}, it is also surjective.

Therefore, the map $K \to B(C(K))$ is a bijective $\tau$-Riesz homomorphism that preserves the integral, so it is an isomorphism in $\mathbf{FIS}$.
It is natural in $K$ by the naturality of the completion map.
\end{proof}

\begin{prop}
The underlying $\tau$-Riesz space of a full integration space is boundedly complete.
\end{prop}
\begin{proof}
Let $(L,I)$ be a full integration space.
First, we prove that $L$ is separated.
By \rprop{uni-sep}, it is enough to show that $\norm{a}_\infty = 0$ implies $a = 0$ for all $a \in L$.
The assumption means that $\tau_\delta |a| = |a|$ for all $\delta>0$.
By \axref{R1}, for every $\varepsilon>0$, there exists $\delta>0$ such that $I|a| = I(\tau_\delta |a|) < \varepsilon$.
Thus, $I(|a|) = 0$, which implies $a = 0$ by \axref{S}.

Now, let $s\in L$ and let $F$ be a Cauchy filter on $L_s$ for $\norm{\cdot}_\infty$.
We prove that $F$ is also Cauchy for $\norm{\cdot}_1$.
Let $\varepsilon>0$.
By \axref{R1}, there is a rational $\delta>0$ such that $I(\tau_\delta(2|s|))<\varepsilon$.
If $x,y\in L_s$ satisfy $\norm{x-y}_\infty<\delta$, then $|x-y|\preceq\delta$ and $|x-y|\le|x|+|y|\le2|s|$, so
\[ \norm{x-y}_1 = I(\tau_\delta|x-y|) \le I(\tau_\delta(2|s|)) < \varepsilon. \]
Since $F$ contains a set whose elements are pairwise at $\norm{\cdot}_\infty$-distance less than $\delta$, it is Cauchy for $\norm{\cdot}_1$.

Since $L$ is bounded, $|s|$ is bounded by some $M>0$, so $L_s\subseteq B_M$.
By \rlem{full-bound}, $F$ converges to some $a\in B_M$ for $\norm{\cdot}_1$.
We will use the following observation: if a map $g:L\to L$ is Lipschitz for $\norm{\cdot}_1$ and vanishes on some $A\in F$, then $g(a)=0$.
Indeed, let $C>0$ be a Lipschitz constant of $g$ and let $\eta>0$.
Since $F$ converges to $a$ for $\norm{\cdot}_1$, the set $U=\{x\in L_s \mid \norm{x-a}_1<\eta\}$ belongs to $F$.
Then $A\cap U$ also belongs to $F$, so it contains some element $x$.
Since $g(x)=0$, we have $\norm{g(a)}_1=\norm{g(a)-g(x)}_1\le C\norm{a-x}_1<C\eta$.
Since $\eta$ is arbitrary, $\norm{g(a)}_1=0$, and $g(a)=0$ by \axref{S}.

The map $g(x)=(|x|-s)^+$ is Lipschitz and vanishes on $L_s\in F$, so $g(a)=0$, that is, $a\in L_s$.

It remains to show that $F$ converges to $a$ for $\norm{\cdot}_\infty$.
Let $\varepsilon>0$ and choose a rational $q$ such that $0<q<\varepsilon$.
There is $A\in F$ such that $\norm{x-y}_\infty<q$ for all $x,y\in A$.
Fix $x\in A$.
The map $g(y)=|x-y|-\tau_q|x-y|$ is Lipschitz by \rlem{tau-lipschitz}, and it vanishes on $A$ since $|x-y|\preceq q$ for $y\in A$.
Hence $g(a)=0$, that is, $|x-a|\preceq q$, so $\norm{x-a}_\infty<\varepsilon$.
Since this holds for all $x\in A$, the filter $F$ converges to $a$ for $\norm{\cdot}_\infty$.
The limit is unique since $L$ is separated and hence $\norm{\cdot}_\infty$ is a metric.
\end{proof}

\subsection{$\Lp^p$-norm}

For the rest of this section, $(L,I)$ is a full integration space and $p \ge 1$.
For $f \in L$, define the \emph{$\Lp^p$-norm} as follows:
\[ \norm{f}_p = I(|f|^p)^{1/p}. \]
Properties of the $\Lp^p$-norm follow from the functional calculus.

Recall that $L$ is a vector space over $\mathbb{R}$ by \rthm{calc}.

\begin{lem}[I-linear]
The integral $I$ is linear over $\mathbb{R}$.
Hence, $\norm{\lambda f}_p = |\lambda| \norm{f}_p$ for all $\lambda \in \mathbb{R}$ and $f \in L$.
\end{lem}
\begin{proof}
The integral is linear over $\mathbb{Q}$ since it is additive.
If $f \ge 0$ and $\lambda \in \mathbb{R}$, then $r f \le \lambda f \le s f$ for all rational $r \le \lambda \le s$ by \rthm{calc}, so $r I(f) \le I(\lambda f) \le s I(f)$, which implies $I(\lambda f) = \lambda I(f)$.
The general case follows from $f = f^+ - f^-$.
The second claim follows from the first one and \rcor{pw}.\eqref{it:pw-pow}.
\end{proof}

\begin{lem}[minkowski][Minkowski]
$\norm{f+g}_p\le\norm f_p+\norm g_p$ for $f,g\in L$.
\end{lem}
\begin{proof}
Let $a>\norm f_p$, $b>\norm g_p$ and $\lambda=a/(a+b)$.
By \rcor{pw}.\eqref{it:pw-convex} at $(f/a,g/b)$,
\[\Bigl|\frac{f+g}{a+b}\Bigr|^p=\Bigl|\lambda\frac fa+(1-\lambda)\frac gb\Bigr|^p\le\lambda\Bigl|\frac fa\Bigr|^p+(1-\lambda)\Bigl|\frac gb\Bigr|^p.\]
Integrating and using \rlem{I-linear} gives $I|f+g|^p\le(a+b)^p$.
Therefore, $\norm{f+g}_p \leq a+b$.
Since $a$ and $b$ were arbitrary, the claim follows.
\end{proof}

\begin{lem}[cheb]
For $f,h \in L$ and $\varepsilon>0$, we have $|f|\wedge h \le \tau_\varepsilon h + \varepsilon^{1-p}|f|^p$.
\end{lem}
\begin{proof}
By \rthm{calc}, it is enough to prove this inequality for real numbers.
If $h<0$ or $|f|\le\varepsilon$, the left side is at most $h \wedge \varepsilon = \tau_\varepsilon h$; otherwise $\tau_\varepsilon h \ge 0$ and the left side is at most $|f|\le\varepsilon^{1-p}|f|^p$.
\end{proof}

\begin{lem}[p-sep]
For $f \in L$, if $\norm{f}_p=0$, then $f=0$.
\end{lem}
\begin{proof}
If $\norm f_p=0$, then $I(|f|^p)=0$.
Since $|f|^p\ge0$, \axref{S} implies $|f|^p=0$.
\Rlem{cheb} with $h = |f|$ implies that $\tau_\varepsilon|f|=|f|$ for every $\varepsilon>0$, that is, $\norm{f}_\infty=0$.
Since $L$ is separated, $f=0$ by \rprop{uni-sep}.
\end{proof}

By \rlem{I-linear}, \rlem{minkowski}, and \rlem{p-sep}, the $\Lp^p$-norm makes $L$ into a separated normed space over $\mathbb{R}$.
We now study its completion:

\begin{defn}
$\Lp^p(I)$ is the completion of $L$ under the $\Lp^p$-norm.
\end{defn}

\begin{prop}[Lp]
The $\tau$-Riesz space operations and the scalar multiplication of $L$ extend uniquely to continuous operations on $\Lp^p(I)$, which make $\Lp^p(I)$ into a $\tau$-Riesz space and a Banach space.
Moreover, the following hold:
\begin{enumerate}
\item \label{it:lp-le} $|f| \le |g|$ implies $\norm{f}_p \le \norm{g}_p$ for all $f,g \in \Lp^p(I)$.
\item \label{it:lp-holder} (H\"older) For $p,q>1$ such that $1/p + 1/q = 1$, the product $L\times L\to L$ extends to a bilinear map $\Lp^p(I)\times\Lp^q(I)\to\Lp^1(I)$ with $\norm{fg}_1\le\norm{f}_p\norm{g}_q$.
\item \label{it:lp-hilbert} $\Lp^2(I)$ is a Hilbert space with inner product $\langle f,g \rangle = I(fg)$.
\end{enumerate}
\end{prop}
\begin{proof}
First, we prove \eqref{it:lp-le} for $f,g \in L$.
For real numbers, we have $(|x| \wedge |y|)^p \le |y|^p$, so $\bigl||f| \wedge |g|\bigr|^p \le |g|^p$ by \rthm{calc}.
Integrating gives $\norm{|f| \wedge |g|}_p \le \norm{g}_p$.
If $|f| \le |g|$, then $|f| \wedge |g| = |f|$, so $\norm{f}_p = \norm{|f|}_p \le \norm{g}_p$.

Since $L$ is a normed space over $\mathbb{R}$, addition and scalar multiplication extend to its completion $\Lp^p(I)$ and make it into a Banach space.

By \rlem{lgroup}.\eqref{it:join}, \eqref{it:lp-le} for elements of $L$, and \rlem{minkowski},
\[ \norm{f \vee g - f' \vee g'}_p \le \norm{|f - f'| + |g - g'|}_p \le \norm{f - f'}_p + \norm{g - g'}_p \]
for all $f,f',g,g' \in L$.
Similarly, $\norm{\tau f - \tau g}_p \le \norm{f - g}_p$ by \rlem{tau-lipschitz}.
Thus, joins, meets $f \wedge g = -(-f \vee -g)$, and $\tau$ are uniformly continuous and extend to $\Lp^p(I)$.
The axioms of a $\tau$-Riesz space are equations between continuous operations, where $u \le v$ means $u \vee v = v$.
Since they hold on the dense subspace $L$, they also hold on $\Lp^p(I)$.
Hence, $\Lp^p(I)$ is a $\tau$-Riesz space.

\eqref{it:lp-le}
Both sides of inequality $\norm{|f| \wedge |g|}_p \le \norm{g}_p$ are continuous in $f$ and $g$, so it holds for all elements of $\Lp^p(I)$.
Similarly, $\norm{|f|}_p = \norm{f}_p$ for all $f \in \Lp^p(I)$.
If $|f| \le |g|$, then $\norm{f}_p = \norm{|f|}_p = \norm{|f| \wedge |g|}_p \le \norm{g}_p$.

\eqref{it:lp-holder}
First, we prove the inequality for $f,g \in L$.
Let $a > \norm{f}_p$ and $b > \norm{g}_q$.
By \rcor{pw}.\eqref{it:pw-young} at $(f/a,g/b)$,
\[ \frac{|fg|}{ab} \le \frac1p \Bigl|\frac fa\Bigr|^p + \frac1q \Bigl|\frac gb\Bigr|^q. \]
Integrating and using \rlem{I-linear} gives $\norm{fg}_1 \le ab \, (1/p + 1/q) = ab$.
Since $a$ and $b$ were arbitrary, $\norm{fg}_1 \le \norm{f}_p \norm{g}_q$.

The product on $L$ is bilinear, so for all $f,f',g,g' \in L$,
\[ \norm{fg - f'g'}_1 \le \norm{f(g - g')}_1 + \norm{(f - f')g'}_1 \le \norm{f}_p \norm{g - g'}_q + \norm{f - f'}_p \norm{g'}_q. \]
Thus, the product is uniformly continuous on bounded subsets with respect to the norms $\norm{\cdot}_p$, $\norm{\cdot}_q$, and $\norm{\cdot}_1$.
Since $\Lp^1(I)$ is complete, it extends uniquely to a continuous map $\Lp^p(I) \times \Lp^q(I) \to \Lp^1(I)$.
Bilinearity and the inequality $\norm{fg}_1 \le \norm{f}_p \norm{g}_q$ hold on $L$, so they hold on the completions by continuity.

\eqref{it:lp-hilbert}
By \eqref{it:lp-holder} with $p = q = 2$, the formula $\langle u,v \rangle = I(uv)$ defines a continuous bilinear form on $\Lp^2(I)$.
It is symmetric since the product on $L$ is commutative.
For $f \in L$, we have $\langle f,f \rangle = I(f^2) = I(|f|^2) = \norm{f}_2^2$ by \rcor{pw}.\eqref{it:pw-pow}.
By continuity, $\langle u,u \rangle = \norm{u}_2^2$ for all $u \in \Lp^2(I)$.
Thus, the form is positive definite and induces the norm $\norm{\cdot}_2$, for which $\Lp^2(I)$ is complete.
\end{proof}

\subsection{$\Lp^0$ space}

Different $\Lp^p(I)$ are different completions of the same $L$.
To compare them we need a common target.
Following Spitters~\cite{spitters-choice}, we define it as the completion of $L$ under a family of seminorms.
For $h\in L^+$ and $f\in L$, put
\[ \norm{f}_h = I(|f|\wedge h). \]
The triangle inequality follows from \rlem{lgroup}.\eqref{it:meet-sum-le}.

\begin{remark}
The functions $\norm{\cdot}_h$ are not seminorms in the usual sense since they are not homogeneous: in general, $\norm{\lambda f}_h \neq |\lambda| \norm{f}_h$.
We do not use homogeneity: the triangle inequality, $\norm{-f}_h = \norm{f}_h$, and $\norm{0}_h = 0$ are enough for $\norm{f - g}_h$ to be a pseudometric on $L$.
\end{remark}

\begin{defn}
The space $\Lp^0(I)$ of \emph{measurable elements} is the completion of $L$ with respect to the uniformity generated by $\{ \norm{\cdot}_h \mid h \in L^+ \}$.
\end{defn}

By the triangle inequality, $|\norm{f}_h - \norm{g}_h| \le \norm{f-g}_h$.
Thus, $\norm{\cdot}_h$ is uniformly continuous and extends to $\Lp^0(I)$.
We denote the extension by the same symbol.

\begin{prop}[L0]
The $\tau$-Riesz space operations of $L$ and multiplication by each $\lambda \in \mathbb{R}$ extend uniquely to continuous operations on $\Lp^0(I)$,
which make $\Lp^0(I)$ into a $\tau$-Riesz space and a vector space over $\mathbb{R}$.
The canonical map $L \to \Lp^0(I)$ is an injective $\tau$-Riesz homomorphism.
\end{prop}
\begin{proof}
By \rlem{lgroup}.\eqref{it:join}, \rlem{tau-lipschitz}, and monotonicity of $\norm{\cdot}_h$,
the $\tau$-Riesz operations are uniformly continuous.
So, they extend uniquely to continuous operations on $\Lp^0(I)$.
Since the axioms of a $\tau$-Riesz space hold on the dense image of $L$, they also hold on $\Lp^0(I)$.

Let $\lambda \in \mathbb{R}$ and let $n \ge |\lambda|$ be a natural number.
For $f \in L$, we have $|\lambda f| \le n|f|$, so $\norm{\lambda f}_h \le n\norm{f}_h$ by the triangle inequality.
Thus, multiplication by $\lambda$ is uniformly continuous and extends uniquely to $\Lp^0(I)$.
The vector space axioms hold on $L$, so they also hold on $\Lp^0(I)$ by continuity.

The map $L \to \Lp^0(I)$ is a $\tau$-Riesz homomorphism by construction.
If $f \in L$ is mapped to $0$, then $\norm{f}_h = 0$ for all $h \in L^+$.
Taking $h = |f|$, we get $I|f| = 0$, so $f = 0$ by \axref{S}.
\end{proof}

We now compare $\Lp^p(I)$ with $\Lp^0(I)$.
The map between them exists because convergence in the $\Lp^p$-norm implies convergence in measure.
Conversely, the two are equivalent below a fixed element of $L$, and this implies that the map is injective.

\begin{prop}[Lp-L0]
For every $p \ge 1$, the map $L \to \Lp^0(I)$ extends uniquely to a uniformly continuous map $j_p : \Lp^p(I) \to \Lp^0(I)$.
This map is an $\mathbb{R}$-linear injective $\tau$-Riesz homomorphism.
\end{prop}
\begin{proof}
First, we prove that the identity map on $L$ is uniformly continuous from $\norm{\cdot}_p$ to $\norm{\cdot}_h$ for every $h \in L^+$.
Let $\eta > 0$.
By \axref{R1}, there is a rational $\varepsilon > 0$ such that $I(\tau_\varepsilon h) < \eta/2$.
By \rlem{cheb},
\[ \norm{f}_h \le I(\tau_\varepsilon h) + \varepsilon^{1-p} \norm{f}_p^p < \eta/2 + \varepsilon^{1-p} \norm{f}_p^p \]
for all $f \in L$.
Choose $\delta > 0$ such that $\varepsilon^{1-p} \delta^p \le \eta/2$.
If $f \in L$ satisfies $\norm{f}_p < \delta$, then $\norm{f}_h < \eta$.

Therefore, the map $L \to \Lp^0(I)$ is uniformly continuous with respect to the $\Lp^p$-norm.
Since $\Lp^0(I)$ is complete, the map extends uniquely to a uniformly continuous map $j_p : \Lp^p(I) \to \Lp^0(I)$.
It commutes with the $\tau$-Riesz space operations and multiplication by real numbers since these operations are continuous on both sides and $j_p$ commutes with them on the dense subspace $L$.

It remains to prove that $j_p$ is injective.
Let $f \in L$ be bounded by $M > 0$.
For $g \in L$, the element $|g| \wedge |f|$ is also bounded by $M$, so $| |g| \wedge |f| |^p \le M^{p-1} (|g| \wedge |f|)$ by \rcor{pw}.\eqref{it:pw-pow}.
Integrating gives
\[ \norm{|g| \wedge |f|}_p^p \le M^{p-1} \norm{g}_{|f|}. \]
Both sides are continuous in $g$ with respect to the $\Lp^p$-norm, so
\[ \norm{|u| \wedge |f|}_p^p \le M^{p-1} \norm{j_p(u)}_{|f|} \]
for all $u \in \Lp^p(I)$.

Now, let $u \in \Lp^p(I)$ be such that $j_p(u) = 0$.
Since $L$ is bounded, the inequality above applies to every $f \in L$ and gives $\norm{|u| \wedge |f|}_p = 0$, that is, $|u| \wedge |f| = 0$.
By continuity, this also holds for all $f \in \Lp^p(I)$.
Taking $f = u$, we get $|u| = 0$, so $u = 0$.
Since $j_p$ is additive, it is injective.
\end{proof}

From now on we regard every $\Lp^p(I)$ as a subspace of $\Lp^0(I)$.

To decide which elements of $\Lp^0(I)$ belong to $\Lp^p(I)$, we approximate elements of $\Lp^0(I)$ by clipping them.
For $h \in \Lp^0(I)^+$ and $u \in \Lp^0(I)$, put $c_h(u) = (u \wedge h) \vee (-h)$.

\begin{lem}[clip]
Let $h \in L^+$ and $u \in \Lp^0(I)$.
If $|u| \le h$, then $u \in L$.
In particular, $c_h(u) \in L$ for every $u$.
\end{lem}
\begin{proof}
Let $h$ be bounded by $M > 0$, and let $L_h = \{ f \in L \mid |f| \le h \}$.
Since $L_h$ is a closed subset of $B_M$, it is complete for $\norm{\cdot}_1$ by \rlem{full-bound}.
If $f,g \in L_h$, then $|f - g| \le 2h$, so $\norm{f - g}_1 = \norm{f - g}_{2h}$.
Conversely, $\norm{\cdot}_k \le \norm{\cdot}_1$ for every $k \in L^+$.
Thus, $\norm{\cdot}_1$ induces on $L_h$ the same uniformity as $\Lp^0(I)$.
It follows that $L_h$ is a complete subspace of $\Lp^0(I)$, so it is closed in $\Lp^0(I)$.

The map $c_h : \Lp^0(I) \to \Lp^0(I)$ is continuous and maps the dense subspace $L$ into $L_h$.
Hence, it maps $\Lp^0(I)$ into the closure of $L_h$, which is $L_h$ itself.
If $|u| \le h$, then $u = c_h(u) \in L_h \subseteq L$.
The second claim follows from the first one since $|c_h(u)| \le h$.
\end{proof}

\begin{cor}[L0-norm]
Let $h \in L^+$ and $u \in \Lp^0(I)$.
Then $|u| \wedge h \in L$ and $\norm{u}_h = I(|u| \wedge h)$.
In particular, $|u| \le |v|$ implies $\norm{u}_h \le \norm{v}_h$.
\end{cor}
\begin{proof}
By \rlem{clip}, $|u| \wedge h \in L$.
For $u \in L$, we have $\norm{u}_h = \norm{|u| \wedge h}_h$.
Both sides are continuous in $u$, so this holds for all $u \in \Lp^0(I)$.
The right side equals $I(|u| \wedge h)$ by the definition of $\norm{\cdot}_h$ on $L$.
\end{proof}

\begin{cor}[clip-Lp]
Let $h \in \Lp^p(I)$ and $u \in \Lp^0(I)$.
If $|u| \le h$, then $u \in \Lp^p(I)$ and $\norm{u}_p \le \norm{h}_p$.
\end{cor}
\begin{proof}
First, we prove that $c_h(u)$ belongs to $\Lp^p(I)$.
By \rlem{clip}, we have a map $f \mapsto c_f(u) : L^+ \to L$.
By \rlem{lgroup}.\eqref{it:join}, $|c_f(u) - c_g(u)| \le 2|f - g|$ for all $f,g \in L^+$.
This inequality holds in $L$ since the map $L \to \Lp^0(I)$ is an injective Riesz homomorphism.
Hence, $\norm{c_f(u) - c_g(u)}_p \le 2 \norm{f - g}_p$.

Since $f \mapsto f^+$ is continuous on $\Lp^p(I)$, the set $L^+$ is dense in $\Lp^p(I)^+$.
Thus, the map $f \mapsto c_f(u)$ extends to a continuous map $C : \Lp^p(I)^+ \to \Lp^p(I)$.
By \rprop{Lp-L0} and \rprop{L0}, both $h \mapsto C(h)$ and $h \mapsto c_h(u)$ are continuous as maps $\Lp^p(I)^+ \to \Lp^0(I)$.
They agree on $L^+$, so they are equal.
Hence, $c_h(u) = C(h) \in \Lp^p(I)$.

If $|u| \le h$, then $u = c_h(u) \in \Lp^p(I)$, and $\norm{u}_p \le \norm{h}_p$ by \rprop{Lp}.\eqref{it:lp-le}.
\end{proof}

\subsection{Functional calculus on $\Lp^0$}

The functional calculus of \rthm{calc} is restricted to functions that are linearly bounded at $0$ since the result must be an element of $L$.
This restriction is not needed for $\Lp^0(I)$: we show that every cover map $\mathbb{R}^n \to \mathbb{R}$ acts on it.
In particular, constants, products of arbitrary elements, and the powers $|u|^p$ for all $p > 0$ are defined in $\Lp^0(I)$.

The idea is to multiply a cover map $\varphi$ by a cutoff function.
For a cover map $\varphi : \mathbb{R}^n \to \mathbb{R}$, define $\widetilde{\varphi} : \mathbb{R}^{1+n} \to \mathbb{R}$ by
\[ \widetilde{\varphi}(t,x) = (t^+ \wedge 1) \varphi(x). \]
Since $\varphi$ is bounded on bounded sets, $\widetilde{\varphi} \in \Cz(\mathbb{R}^{1+n})$.
For $h \in L^+$ and $f \in L^n$, put $\varphi_h(f) = \widetilde{\varphi}(h,f) \in L$.
We will define $\varphi(f)$ as the limit of $\varphi_h(f)$ in $\Lp^0(I)$ over the directed set $L^+$.
The following lemma is useful for constructing and computing such limits:

\begin{lem}[cutoff]
Let $\chi \in \Cz(\mathbb{R}^{2+n})$ be such that $\chi(t,t',x) = 0$ for all $t,t' \ge 1$ and $x \in \mathbb{R}^n$.
Then, for all $k \in L^+$, all rational $\eta > 0$, all $h,h' \in L^+$ such that $h,h' \ge k/\eta$, and all $f \in L^n$,
\[ \norm{\chi(h,h',f)}_k \le I(\tau_\eta k). \]
\end{lem}
\begin{proof}
For all real numbers $s,w,w'$ and all $x \in \mathbb{R}^n$, we have
\[ |\chi(s^+/\eta + w^+, s^+/\eta + w'^+, x)| \wedge s^+ \le s^+ \wedge \eta. \]
Indeed, if $s^+ \le \eta$, then the left side is at most $s^+ = s^+ \wedge \eta$; if $s^+ \ge \eta$, then the left side is $0$.
Both sides belong to $\Cz(\mathbb{R}^{3+n})$, so we can apply \rthm{calc} with $s = k$, $w = h - k/\eta$, $w' = h' - k/\eta$, and $x = f$ to get $|\chi(h,h',f)| \wedge k \le \tau_\eta k$.
Integrating gives the claim.
\end{proof}

By \axref{R1}, the bound $I(\tau_\eta k)$ in the lemma tends to $0$ as $\eta \to 0$.

\begin{thm}[calc0]
For every $n$ and every cover map $\varphi : \mathbb{R}^n \to \mathbb{R}$, there is a continuous map $\varphi : \Lp^0(I)^n \to \Lp^0(I)$ such that:
\begin{enumerate}
\item \label{it:calc0-ext} if $\varphi \in \Cz(\mathbb{R}^n)$ and $f \in L^n$, then $\varphi(f)$ is the element defined in \rthm{calc};
\item \label{it:calc0-comp} $x_i(u) = u_i$ and $(\varphi \circ (\psi_1, \dots, \psi_m))(u) = \varphi(\psi_1(u), \dots, \psi_m(u))$ for all $u \in \Lp^0(I)^n$ and all cover maps $\varphi : \mathbb{R}^m \to \mathbb{R}$ and $\psi_1, \dots, \psi_m : \mathbb{R}^n \to \mathbb{R}$;
\item \label{it:calc0-hom} for fixed $u \in \Lp^0(I)^n$, the map $\varphi \mapsto \varphi(u)$ from the $\tau$-Riesz space of cover maps $\mathbb{R}^n \to \mathbb{R}$, with pointwise operations and $\tau \varphi = \varphi \wedge 1$, is an $\mathbb{R}$-linear $\tau$-Riesz homomorphism; in particular, if $\varphi \le \psi$, then $\varphi(u) \le \psi(u)$.
\end{enumerate}
\end{thm}
\begin{proof}
\emph{Construction on $L^n$.}
Let $f \in L^n$ and $k \in L^+$.
\Rlem{cutoff} with $\chi(t,t',x) = \widetilde{\varphi}(t,x) - \widetilde{\varphi}(t',x)$ gives
\[ \norm{\varphi_h(f) - \varphi_{h'}(f)}_k \le I(\tau_\eta k) \]
for all rational $\eta > 0$ and all $h,h' \ge k/\eta$.
By \axref{R1}, the net $(\varphi_h(f))_{h \in L^+}$ is Cauchy in $\Lp^0(I)$.
We define $\varphi(f)$ as its limit.
Passing to the limit over $h'$, we get
\begin{equation} \label{eq:calc0-approx}
\norm{\varphi_h(f) - \varphi(f)}_k \le I(\tau_\eta k) \quad \text{for all } h \ge k/\eta.
\end{equation}
Note that this bound does not depend on $f$.

\emph{Extension to $\Lp^0(I)^n$.}
Since $L^n$ is dense in $\Lp^0(I)^n$ and $\Lp^0(I)$ is complete, it is enough to show that the map $f \mapsto \varphi(f)$ sends Cauchy filters on $L^n$ to Cauchy filters.
Here, $L^n$ is equipped with the uniformity induced from $\Lp^0(I)^n$.
For $x \in \mathbb{R}^n$, we write $|x| = \sum_i |x_i|$, and we use the same notation for elements of $L^n$.

Let $F$ be a Cauchy filter on $L^n$, let $k \in L^+$, and let $\rho > 0$.
Choose a rational $K \ge 1$ such that $k$ is bounded by $K$.
By \axref{R1}, there is a rational $\varepsilon > 0$ such that $I(\tau_\varepsilon k) < \rho$.
Since $\norm{|f - g|}_k \le \sum_i \norm{f_i - g_i}_k$, there is $A \in F$ such that $\norm{|f - g|}_k < \rho/K$ for all $f,g \in A$.
Fix some $f_0 \in A$ and choose a rational $M > 0$ such that $|f_0|$ is bounded by $M$.
Let $T(x) = (|x| - M)^+$; this function belongs to $\Cz(\mathbb{R}^n)$.
Since $\varphi$ is uniformly continuous on bounded sets, there is a natural number $N \ge 1$ such that $|\varphi(x) - \varphi(y)| \le \varepsilon$ whenever $|x|,|y| \le M+1$ and $N|x-y| \le 1$.

We claim that, for all $x,y \in \mathbb{R}^n$ and all real $t$ and $s$ such that $|s| \le K$,
\begin{align*}
|\widetilde{\varphi}(t,x) - \widetilde{\varphi}(t,y)| \wedge s^+ \le {} & s^+ \wedge \varepsilon + K \bigl( N|x-y| \wedge s^+ \bigr) \\
& + K \bigl( T(x) \wedge s^+ \bigr) + K \bigl( T(y) \wedge s^+ \bigr).
\end{align*}
If $N|x-y|$, $T(x)$, and $T(y)$ are all at most $1$, then
\[ |\widetilde{\varphi}(t,x) - \widetilde{\varphi}(t,y)| \le |\varphi(x) - \varphi(y)| \le \varepsilon, \]
so the left side is at most $s^+ \wedge \varepsilon$.
Otherwise, one of them is at least $1$, and the corresponding summand is at least $K(1 \wedge s^+) \ge s^+$ since $s^+ \le K$ and $K \ge 1$.

By \rthm{calc}, we can substitute $x = f$, $y = g$, $t = h$, and $s = k$ for $f,g \in L^n$ and $h \in L^+$.
Integrating gives
\[ \norm{\varphi_h(f) - \varphi_h(g)}_k \le I(\tau_\varepsilon k) + K \bigl( N \norm{|f-g|}_k + \norm{T(f)}_k + \norm{T(g)}_k \bigr). \]
The right side does not depend on $h$, so the same bound holds for $\norm{\varphi(f) - \varphi(g)}_k$.

Since $|f_0|$ is bounded by $M$, we have $T(f_0) = 0$.
Since $T(x) \le T(y) + |x - y|$ for all $x,y \in \mathbb{R}^n$, it follows that $T(f) \le |f - f_0|$ for all $f \in L^n$.
Thus, $\norm{T(f)}_k < \rho/K$ for all $f \in A$.
Finally, since $F$ is Cauchy, there is $B \in F$ such that $B \subseteq A$ and $N \norm{|f-g|}_k < \rho/K$ for all $f,g \in B$.
Then $\norm{\varphi(f) - \varphi(g)}_k < 4\rho$ for all $f,g \in B$.
This shows that the image of $F$ is a Cauchy filter.

\eqref{it:calc0-ext}
Let $\varphi \in \Cz(\mathbb{R}^n)$ and $f \in L^n$, and let $a \in L$ be the element $\varphi(f)$ defined in \rthm{calc}.
\Rlem{cutoff} with $\chi(t,t',x) = \widetilde{\varphi}(t,x) - \varphi(x)$ gives $\norm{\varphi_h(f) - a}_k \le I(\tau_\eta k)$ for all $h \ge k/\eta$.
Hence, $\varphi_h(f)$ converges to $a$.

\eqref{it:calc0-comp}
By \eqref{it:calc0-ext}, $x_i(f) = f_i$ for all $f \in L^n$, so $x_i(u) = u_i$ for all $u \in \Lp^0(I)^n$ by continuity.

Let $\psi = (\psi_1, \dots, \psi_m)$.
Both sides of the second equation are continuous in $u$, so it is enough to prove it for $u = f \in L^n$.
For $h \in L^+$, let
\[ g_h = ((\psi_1)_h(f), \dots, (\psi_m)_h(f)) \in L^m. \]
By the definition, $g_h$ converges to $\psi(f) = (\psi_1(f), \dots, \psi_m(f))$, so $\varphi(g_h)$ converges to $\varphi(\psi(f))$ by continuity.
The bound \eqref{eq:calc0-approx} is uniform in $f$, so $\varphi_h(g_h) - \varphi(g_h)$ converges to $0$.
Hence, $\varphi_h(g_h)$ also converges to $\varphi(\psi(f))$.

By \rthm{calc}, $\varphi_h(g_h) = \theta(h,f)$, where
\[ \theta(t,x) = \widetilde{\varphi}\bigl(t, \widetilde{\psi_1}(t,x), \dots, \widetilde{\psi_m}(t,x)\bigr) = (t^+ \wedge 1) \, \varphi\bigl((t^+ \wedge 1) \psi(x)\bigr). \]
If $t \ge 1$, then $\theta(t,x) = \varphi(\psi(x)) = \widetilde{\varphi \circ \psi}(t,x)$.
\Rlem{cutoff} with $\chi(t,t',x) = \theta(t,x) - \widetilde{\varphi \circ \psi}(t,x)$ implies that $\varphi_h(g_h) - (\varphi \circ \psi)_h(f)$ converges to $0$.
Since $(\varphi \circ \psi)_h(f)$ converges to $(\varphi \circ \psi)(f)$, we get $\varphi(\psi(f)) = (\varphi \circ \psi)(f)$.

\eqref{it:calc0-hom}
The functions $x_1 + x_2$, $x_1 \vee x_2$, $x_1 \wedge x_2$, $x \wedge 1$, and $\lambda x$ for $\lambda \in \mathbb{R}$ are linearly bounded at $0$.
By \eqref{it:calc0-ext} and \rthm{calc}, they act on $L$ as the corresponding operations of $L$.
By continuity, they act on $\Lp^0(I)$ as the operations of \rprop{L0}.
Now, the claim follows from \eqref{it:calc0-comp}.
For example, $(\varphi + \psi)(u) = ((x_1 + x_2) \circ (\varphi,\psi))(u) = \varphi(u) + \psi(u)$.
If $\varphi \le \psi$, then $\psi(u) = (\varphi \vee \psi)(u) = \varphi(u) \vee \psi(u)$, so $\varphi(u) \le \psi(u)$.
\end{proof}

A real number $r$ can be regarded as a constant function $\mathbb{R}^n \to \mathbb{R}$ for any $n$.
Its value at every $u \in \Lp^0(I)^n$ is the limit of $r \, \tau h$ over $h \in L^+$, which does not depend on $n$ or $u$.
We denote this element of $\Lp^0(I)$ also by $r$.
By linearity, it is the scalar multiple $r \cdot 1$ of the element $1 \in \Lp^0(I)$.
As before, the function $x_1 x_2$ gives a product $uv = (x_1 x_2)(u,v)$ on $\Lp^0(I)$, and $|x|^p$ gives the powers $|u|^p$, now for all real $p > 0$.

\begin{cor}[L0-alg]
\leavevmode
\begin{enumerate}
\item \label{it:L0-ring} The product makes $\Lp^0(I)$ into a commutative $\mathbb{R}$-algebra with unit $1$. It is continuous and extends the product of $L$.
\item \label{it:L0-unit} $\tau u = u \wedge 1$ for all $u \in \Lp^0(I)$.
\item \label{it:L0-box} Let $u \in \Lp^0(I)^n$ and let $M_1, \dots, M_n > 0$ be real numbers such that $|u_i| \le M_i$ for all $i$.
If cover maps $\varphi,\psi : \mathbb{R}^n \to \mathbb{R}$ satisfy $\varphi \le \psi$ on the box $\prod_i [-M_i,M_i]$, then $\varphi(u) \le \psi(u)$.
\end{enumerate}
\end{cor}
\begin{proof}
\eqref{it:L0-ring}
This follows from \rthm{calc0}: the product is continuous, it extends the product of $L$, and the axioms hold in $\Lp^0(I)$ since they are identities between cover maps.

\eqref{it:L0-unit}
The truncation on cover maps is given by $\tau \varphi = \varphi \wedge 1$.
Thus, by \rthm{calc0}, we have $\tau u = \tau(x(u)) = (\tau x)(u) = (x \wedge 1)(u) = x(u) \wedge 1(u) = u \wedge 1$.

\eqref{it:L0-box}
Let $c = (c_{M_1}, \dots, c_{M_n})$, where $c_M(t) = (t \wedge M) \vee (-M)$.
By \rthm{calc0}.\eqref{it:calc0-hom}, $c_{M_i}(u_i) = (u_i \wedge M_i) \vee (-M_i) = u_i$.
Since $\varphi \circ c \le \psi \circ c$ on $\mathbb{R}^n$, we get $\varphi(u) = (\varphi \circ c)(u) \le (\psi \circ c)(u) = \psi(u)$.
\end{proof}

Since the powers $|u|^p$ are defined for all $u \in \Lp^0(I)$, we can characterize $\Lp^p(I)$ inside $\Lp^0(I)$ as in the classical definition:

\begin{prop}[Lp-char]
Let $p \ge 1$ and $u \in \Lp^0(I)$.
Then $u \in \Lp^p(I)$ if and only if $|u|^p \in \Lp^1(I)$.
In this case, $\norm{u}_p^p = \norm{|u|^p}_1$.
\end{prop}
\begin{proof}
The proof uses two maps $P : \Lp^p(I) \to \Lp^1(I)$ and $Q : \Lp^1(I) \to \Lp^p(I)$.
They are continuous with respect to the norms, and, for all $u \in \Lp^p(I)$ and $a \in \Lp^1(I)$,
\[ P(u) = |u|^p, \qquad \norm{P(u)}_1 = \norm{u}_p^p, \qquad Q(a) = |a|^{1/p}, \]
where $|u|^p$ and $|a|^{1/p} = (|x|^{1/p})(a)$ are computed in $\Lp^0(I)$ by \rthm{calc0}.
Given these maps, the proposition follows.
If $u \in \Lp^p(I)$, then $|u|^p = P(u) \in \Lp^1(I)$ and $\norm{|u|^p}_1 = \norm{u}_p^p$.
Conversely, let $|u|^p \in \Lp^1(I)$.
By \rthm{calc0}, $Q(|u|^p) = (|x|^{1/p} \circ |x|^p)(u) = |u|$, so $|u| \in \Lp^p(I)$, and \rcor{clip-Lp} implies $u \in \Lp^p(I)$.
We construct both maps in the same way: we define the map on a dense subset, prove it is uniformly continuous on bounded subsets, and extend to the whole space using the completeness of the codomain.

\emph{The map $P$.}
Here the dense subset is $L$ itself.
Let $0 < \lambda < 1$ and $C_\lambda = (1-\lambda)^{1-p} - 1 \ge 0$.
For all real numbers $x$ and $y$, the convexity of $|-|^p$ gives
\[ |x|^p = \Bigl| (1-\lambda) \frac{y}{1-\lambda} + \lambda \frac{x-y}{\lambda} \Bigr|^p \le (1-\lambda)^{1-p} |y|^p + \lambda^{1-p} |x-y|^p. \]
By symmetry, it follows that
\[ \bigl| |x|^p - |y|^p \bigr| \le C_\lambda (|x|^p + |y|^p) + \lambda^{1-p} |x-y|^p. \]
By \rthm{calc}, we can substitute $x = f$ and $y = g$ for $f,g \in L$.
Integrating gives
\[ \norm{|f|^p - |g|^p}_1 \le C_\lambda (\norm{f}_p^p + \norm{g}_p^p) + \lambda^{1-p} \norm{f-g}_p^p. \]
Since $C_\lambda$ tends to $0$ as $\lambda \to 0$, the map $f \mapsto |f|^p$ is uniformly continuous on bounded subsets of $L$ with respect to the norms $\norm{\cdot}_p$ and $\norm{\cdot}_1$.
Thus, it extends to a continuous map $P : \Lp^p(I) \to \Lp^1(I)$.
It agrees with $u \mapsto |u|^p$ on $L$ by \rthm{calc0}.\eqref{it:calc0-ext}, so $P(u) = |u|^p$ for all $u \in \Lp^p(I)$.
Since $\norm{|f|^p}_1 = I(|f|^p) = \norm{f}_p^p$ for $f \in L$, we have $\norm{P(u)}_1 = \norm{u}_p^p$ for all $u \in \Lp^p(I)$ by continuity.

\emph{The map $Q$.}
Since $|x|^{1/p}$ is not linearly bounded at $0$, the element $|f|^{1/p}$ need not belong to $L$ for $f \in L$.
Thus, we use the subset $D = \{ f \in L \mid |f|^{1/p} \in L \}$.

First, we prove that $D$ is dense in $\Lp^1(I)$.
Since $L$ is dense in $\Lp^1(I)$, it is enough to approximate every $g \in L$ by elements of $D$.
Let $\delta > 0$ be rational, let $\varphi(y) = y - c_\delta(y)$, where $c_\delta(y) = (y \wedge \delta) \vee (-\delta)$, and let $\psi(y) = ((|y| - \delta)^+)^{1/p}$.
Since $|\varphi(y)| \le |y|$, we have $\varphi \in \Cz(\mathbb{R})$.
The function $\psi$ is a cover map that vanishes for $|y| \le \delta$, and $\psi(y) \le M^{1/p} \le (M^{1/p}/\delta) |y|$ for $\delta \le |y| \le M$, so $\psi \in \Cz(\mathbb{R})$.
Since $|\varphi(y)| = (|y| - \delta)^+$, we have $|x|^{1/p} \circ \varphi = \psi$.
By \rthm{calc0}, $|\varphi(g)|^{1/p} = \psi(g) \in L$, so $\varphi(g) \in D$.
Moreover, $|g - \varphi(g)| = |c_\delta(g)| = |g| \wedge \delta = \tau_\delta |g|$, so $\norm{g - \varphi(g)}_1 = I(\tau_\delta |g|)$, which is arbitrarily small by \axref{R1}.

Next, we prove that $f \mapsto |f|^{1/p}$ is uniformly continuous as a map from $D$ with the norm $\norm{\cdot}_1$ to $L$ with the norm $\norm{\cdot}_p$.
For real numbers $s,t \ge 0$, we have $|s - t|^p \le |s^p - t^p|$: if $s \ge t$, this follows from $(s - t)^p + t^p \le s^p$.
Hence, $\bigl||s| - |t|\bigr|^p \le \bigl||s|^p - |t|^p\bigr|$ for all real numbers $s$ and $t$.
Let $f,g \in D$, and let $s = |f|^{1/p}$ and $t = |g|^{1/p}$.
Then $s,t \in L^+$, and $s^p = |f|$ and $t^p = |g|$ by \rthm{calc0}.
By \rthm{calc}, $\bigl||s| - |t|\bigr|^p \le \bigl||s|^p - |t|^p\bigr|$.
Since $|s| = s$ and $|t| = t$, this gives $|s - t|^p \le |s^p - t^p| = \bigl| |f| - |g| \bigr| \le |f - g|$.
Integrating gives
\[ \norm{|f|^{1/p} - |g|^{1/p}}_p^p \le \norm{f - g}_1. \]
Thus, the map $f \mapsto |f|^{1/p}$ extends to a continuous map $Q : \Lp^1(I) \to \Lp^p(I)$.
It agrees with $a \mapsto |a|^{1/p}$ on $D$, so $Q(a) = |a|^{1/p}$ for all $a \in \Lp^1(I)$.
\end{proof}

In general, neither of the spaces $\Lp^p(I)$ and $\Lp^r(I)$ is contained in the other: for $p < r$, the condition $|u|^r \in \Lp^1(I)$ is more restrictive where $|u|$ is large, and the condition $|u|^p \in \Lp^1(I)$ is more restrictive where $|u|$ is small.
An element that satisfies both conditions also belongs to $\Lp^s(I)$ for every $s$ between $p$ and $r$.
The following proposition proves this and bounds the norm $\norm{u}_s$ in terms of $\norm{u}_p$ and $\norm{u}_r$.
The sharpest of these bounds, \eqref{eq:interp-log}, is the classical interpolation inequality, also known as the log-convexity of $\Lp^p$-norms.

\begin{prop}[interp]
Let $1 \le p \le s \le r$.
Then $\Lp^p(I) \cap \Lp^r(I) \subseteq \Lp^s(I)$, and, for all $u \in \Lp^p(I) \cap \Lp^r(I)$,
\begin{equation} \label{eq:interp-max}
\norm{u}_s^s \le \norm{u}_p^p \vee \norm{u}_r^r
\end{equation}
and
\begin{equation} \label{eq:interp-norm}
\norm{u}_s \le \norm{u}_p \vee \norm{u}_r.
\end{equation}
Moreover, if $p < s < r$ and $\theta = (s - p)/(r - p)$, then
\begin{equation} \label{eq:interp-log}
\norm{u}_s^s \le (\norm{u}_p^p)^{1 - \theta} (\norm{u}_r^r)^\theta.
\end{equation}
\end{prop}
\begin{proof}
For every real number $x$, we have $|x|^s \le |x|^p + |x|^r$: if $|x| \le 1$, then $|x|^s \le |x|^p$, and if $|x| \ge 1$, then $|x|^s \le |x|^r$.
By \rthm{calc0}, $|u|^s \le |u|^p + |u|^r$ for $u \in \Lp^0(I)$.
If $u \in \Lp^p(I) \cap \Lp^r(I)$, then $|u|^p$ and $|u|^r$ belong to $\Lp^1(I)$ by \rprop{Lp-char}.
Hence, $|u|^s \in \Lp^1(I)$ by \rcor{clip-Lp}, so $u \in \Lp^s(I)$ by \rprop{Lp-char}.

Now, we prove the inequalities.
Let $a = \norm{u}_p^p$ and $b = \norm{u}_r^r$.
Since an inequality between real numbers $x \le y$ is equivalent to $\neg (y < x)$, we may use case distinctions on real numbers in their proofs.

\eqref{eq:interp-log}
If $a = 0$ or $b = 0$, then $u = 0$ and the claim is trivial.
Thus, we may assume that $a > 0$ and $b > 0$.
Since $0 < \theta < 1$ and $s = (1 - \theta) p + \theta r$, the weighted inequality of arithmetic and geometric means implies that, for all real numbers $x$ and $\lambda > 0$,
\[ \lambda^s |x|^s \le (1 - \theta) \lambda^p |x|^p + \theta \lambda^r |x|^r. \]
By \rthm{calc0}, we can substitute $x = u$.
By \rprop{Lp-char}, this gives us an inequality in $\Lone(I)$.
Integrating it, we get
\[ \lambda^s \norm{u}_s^s \le (1 - \theta) \lambda^p a + \theta \lambda^r b. \]
Let $\lambda = (a/b)^{1/(r-p)}$.
Then $\lambda^p a = \lambda^r b$, so the right side equals $(\lambda^p a)^{1 - \theta} (\lambda^r b)^\theta = \lambda^s a^{1 - \theta} b^\theta$.
Dividing by $\lambda^s$, we get the required inequality.

\eqref{eq:interp-max}
We may assume that $s = p$, $s = r$, or $p < s < r$.
In the first two cases, the claim is trivial.
In the last case, it follows from \eqref{eq:interp-log} since $a^{1 - \theta} b^\theta \le a \vee b$.

\eqref{eq:interp-norm}
Let $M$ be a real number such that $M > \norm{u}_p \vee \norm{u}_r$, and let $v = u/M$.
Then $\norm{v}_p \le 1$ and $\norm{v}_r \le 1$, so $\norm{v}_s^s \le 1$ by \eqref{eq:interp-max}.
Hence, $\norm{u}_s \le M$.
Since this holds for every such $M$, the required inequality follows.
\end{proof}

\begin{remark}
Inequality \eqref{eq:interp-log} says that the function $s \mapsto \norm{u}_s^s$ is logarithmically convex.
It is often stated in terms of the norms themselves: if $\mu = \theta r / s$, then $1/s = (1 - \mu)/p + \mu/r$ and
\[ \norm{u}_s \le \norm{u}_p^{1 - \mu} \norm{u}_r^\mu, \]
that is, the function $t \mapsto \norm{u}_{1/t}$ is also logarithmically convex.
The analogous inequality for $r = \infty$ is \rprop{Linf-Lp}.\eqref{it:linf-interp}.
\end{remark}

If $1 \in L$ (classically, this means the measure is finite), then the spaces $\Lp^p(I)$ are comparable: $\Lp^r(I) \subseteq \Lp^p(I)$ for $1 \le p \le r$.
We prove this inclusion and the corresponding norm estimate in \rprop{Lp-finite}.

\subsection{Functional calculus on $\Lp^p$}

The functional calculus on $\Lp^0(I)$ does not preserve the subspaces $\Lp^p(I)$ in general.
In this subsection, we describe a class of functions $\varphi : \mathbb{R}^n \to \mathbb{R}$ that induce maps $\Lp^{p_1}(I) \times \dots \times \Lp^{p_n}(I) \to \Lp^q(I)$ which are continuous with respect to the norms.

Let $p = (p_1, \dots, p_n)$ be a tuple of real numbers $p_i \ge 1$.
For $x \in \mathbb{R}^n$, put
\[ N_p(x) = \sum_i |x_i|^{p_i}. \]
We also write $\Lp^p(I)$ for the product $\Lp^{p_1}(I) \times \dots \times \Lp^{p_n}(I)$.
If $u \in \Lp^p(I)$, then $N_p(u) \in \Lp^1(I)$ by \rprop{Lp-char}.
Since the norm $\norm{\cdot}_1$ is additive on positive elements, we also have
\begin{equation} \label{eq:Np-norm}
\norm{N_p(u)}_1 = \sum_i \norm{u_i}_{p_i}^{p_i}.
\end{equation}

\begin{defn}[pq-bound]
Let $q \ge 1$.
A function $\varphi : \mathbb{R}^n \to \mathbb{R}$ is \emph{$(p,q)$-continuous} if $\varphi(0) = 0$ and, for every $\eta > 0$, there is $C \ge 0$ such that, for all $x,y \in \mathbb{R}^n$,
\begin{equation} \label{eq:pq-cont}
|\varphi(x) - \varphi(y)|^q \le C N_p(x - y) + \eta \bigl( N_p(x) + N_p(y) \bigr).
\end{equation}
\end{defn}

A $(p,q)$-continuous function is uniformly continuous on bounded sets, so it is a cover map and acts on $\Lp^0(I)$ by \rthm{calc0}.
Moreover, taking $y = 0$ and $\eta = 1$ in \eqref{eq:pq-cont}, we see that there is $D > 0$ such that, for all $x \in \mathbb{R}^n$,
\begin{equation} \label{eq:pq-growth}
|\varphi(x)|^q \le D N_p(x).
\end{equation}

\begin{thm}[calc-Lp]
Let $\varphi : \mathbb{R}^n \to \mathbb{R}$ be a $(p,q)$-continuous function.
If $u \in \Lp^p(I)$, then $\varphi(u) \in \Lp^q(I)$.
The map $\varphi : \Lp^p(I) \to \Lp^q(I)$ is uniformly continuous on bounded subsets.
\end{thm}
\begin{proof}
By \rthm{calc0}, we can substitute $x = u$ in \eqref{eq:pq-growth}, which gives $|\varphi(u)|^q \le D N_p(u)$.
Since $N_p(u) \in \Lp^1(I)$, \rcor{clip-Lp} implies that $|\varphi(u)|^q \in \Lp^1(I)$.
By \rprop{Lp-char}, $\varphi(u) \in \Lp^q(I)$.

Let $R > 0$ and $\varepsilon > 0$.
Choose $\eta > 0$ such that $2 \eta \sum_i R^{p_i} \le \varepsilon^q / 2$, let $C$ be as in \eqref{eq:pq-cont}, and choose $\delta > 0$ such that $C \sum_i \delta^{p_i} \le \varepsilon^q / 2$.
Let $u,v \in \Lp^p(I)$ be such that $\norm{u_i}_{p_i}, \norm{v_i}_{p_i} \le R$ and $\norm{u_i - v_i}_{p_i} \le \delta$ for all $i$.
Substituting $x = u$ and $y = v$ in \eqref{eq:pq-cont}, we get
\[ |\varphi(u) - \varphi(v)|^q \le C N_p(u - v) + \eta \bigl( N_p(u) + N_p(v) \bigr). \]
By \rprop{Lp-char}, this is an inequality in $\Lone(I)$.
Integrating it and using \eqref{eq:Np-norm}, we get
\[ \norm{\varphi(u) - \varphi(v)}_q^q \le C \sum_i \norm{u_i - v_i}_{p_i}^{p_i} + \eta \sum_i \bigl( \norm{u_i}_{p_i}^{p_i} + \norm{v_i}_{p_i}^{p_i} \bigr) \le \varepsilon^q. \]
\end{proof}

Since $\varphi(u)$ is computed in $\Lp^0(I)$, all the properties listed in \rthm{calc0} hold for the maps of \rthm{calc-Lp} too.
In particular, inequalities between functions on $\mathbb{R}^n$ still induce inequalities between elements of $\Lp^q(I)$.

The following lemma gives the main examples of $(p,q)$-continuous functions:

\begin{lem}[pq-crit]
Let $q \ge 1$.
\begin{enumerate}
\item \label{it:pq-lip} If $p_i = q$ for all $i$, then every Lipschitz function $\varphi : \mathbb{R}^n \to \mathbb{R}$ such that $\varphi(0) = 0$ is $(p,q)$-continuous.
\item \label{it:pq-homog} Let $\varphi : \mathbb{R}^n \to \mathbb{R}$ be a cover map such that, for all real $\lambda > 0$ and all $x \in \mathbb{R}^n$,
\[ \varphi(\lambda^{1/p_1} x_1, \dots, \lambda^{1/p_n} x_n) = \lambda^{1/q} \varphi(x). \]
Then $\varphi$ is $(p,q)$-continuous.
\item \label{it:pq-comp} Let $r = (r_1, \dots, r_m)$ be a tuple of real numbers $r_j \ge 1$.
If $\psi_j : \mathbb{R}^n \to \mathbb{R}$ is $(p,r_j)$-continuous for every $j$ and $\varphi : \mathbb{R}^m \to \mathbb{R}$ is $(r,q)$-continuous, then $\varphi \circ (\psi_1, \dots, \psi_m)$ is $(p,q)$-continuous.
\end{enumerate}
\end{lem}
\begin{proof}
We may assume that $n,m \ge 1$ since otherwise the claims are trivial.

\eqref{it:pq-lip}
Let $K \ge 0$ be such that $|\varphi(x) - \varphi(y)| \le K \sum_i |x_i - y_i|$ for all $x,y \in \mathbb{R}^n$.
By convexity of $|-|^q$, we have $|\varphi(x) - \varphi(y)|^q \le K^q n^{q-1} N_p(x - y)$, so we can take $C = K^q n^{q-1}$ for every $\eta$.

\eqref{it:pq-homog}
Taking $x = 0$ and $\lambda = 2$, we get $\varphi(0) = 2^{1/q} \varphi(0)$, so $\varphi(0) = 0$.

Let $\eta > 0$.
Since $\varphi$ is a cover map, there is $B > 0$ such that $|\varphi| \le B$ on $[-1,1]^n$, and there is $0 < \delta \le 1$ such that $|\varphi(x) - \varphi(y)|^q \le \eta$ for all $x,y \in [-1,1]^n$ satisfying $|x_i - y_i| \le \delta$ for all $i$.
Let $\rho = \delta^{\max_i p_i}$ and $C = (2B)^q / \rho$.
We prove \eqref{eq:pq-cont} for this $C$.

Let $x,y \in \mathbb{R}^n$ and $M = N_p(x) + N_p(y)$.
Since we are proving an inequality between real numbers, we may argue by cases.
If $M = 0$, then $x = y = 0$, and \eqref{eq:pq-cont} holds.
If $M > 0$, then replacing $x_i$ and $y_i$ with $M^{-1/p_i} x_i$ and $M^{-1/p_i} y_i$ divides both sides of \eqref{eq:pq-cont} by $M$.
Thus, we may assume that $M = 1$, which implies that $x,y \in [-1,1]^n$.
If $N_p(x - y) \le \rho$, then $|x_i - y_i| \le \rho^{1/p_i} \le \delta$ for all $i$, so the left side of \eqref{eq:pq-cont} is at most $\eta = \eta M$.
If $N_p(x - y) \ge \rho$, then the left side is at most $(2B)^q = C \rho \le C N_p(x - y)$.

\eqref{it:pq-comp}
Let $\psi = (\psi_1, \dots, \psi_m)$.
Then $\varphi(\psi(0)) = \varphi(0) = 0$.
By \eqref{eq:pq-growth}, there is $D > 0$ such that $|\psi_j(x)|^{r_j} \le D N_p(x)$ for all $j$ and $x$, so $N_r(\psi(x)) \le m D N_p(x)$.

Let $\eta > 0$.
Let $C \ge 0$ be the constant from \eqref{eq:pq-cont} for $\varphi$ and $\eta / (2mD)$, and let $C' \ge 0$ be a constant that satisfies \eqref{eq:pq-cont} for all $\psi_j$ and $\eta / (2m(C+1))$.
Then
\begin{align*}
|\varphi(\psi(x)) - \varphi(\psi(y))|^q
& \le C N_r(\psi(x) - \psi(y)) + \frac{\eta}{2mD} \bigl( N_r(\psi(x)) + N_r(\psi(y)) \bigr) \\
& \le C m C' N_p(x - y) + \eta \bigl( N_p(x) + N_p(y) \bigr). \qedhere
\end{align*}
\end{proof}

For example, the functions $x_1 + x_2$, $x_1 \vee x_2$, $x_1 \wedge x_2$, $x \wedge 1$, and $\lambda x$ are Lipschitz.
By \rlem{pq-crit}.\eqref{it:pq-comp}, it follows that $(p,q)$-continuous functions form a $\tau$-Riesz space and a vector space over $\mathbb{R}$.
The second part of the lemma applies to powers and products:

\begin{cor}[Lp-pow]
Let $p,q \ge 1$ be real numbers.
The functions $|x|^{p/q}$ and $(x^+)^{p/q} - (x^-)^{p/q}$ induce maps $\Lp^p(I) \to \Lp^q(I)$ that are uniformly continuous on bounded subsets.
If $v$ is the image of $u$ under either of these maps, then $\norm{v}_q^q = \norm{u}_p^p$.
\end{cor}
\begin{proof}
Both functions are cover maps that satisfy the condition of \rlem{pq-crit}.\eqref{it:pq-homog}, so the first claim follows from \rthm{calc-Lp}.
If $\varphi$ is one of these functions, then $|\varphi(x)|^q = |x|^p$ for all $x \in \mathbb{R}$.
By \rthm{calc0}, $|v|^q = |u|^p$, so the second claim follows from \rprop{Lp-char}.
\end{proof}

\begin{cor}[Lp-prod][H\"older]
Let $p,q,r \ge 1$ be real numbers such that $1/p + 1/q = 1/r$.
If $u \in \Lp^p(I)$ and $v \in \Lp^q(I)$, then $uv \in \Lp^r(I)$ and $\norm{uv}_r \le \norm{u}_p \norm{v}_q$.
The product $\Lp^p(I) \times \Lp^q(I) \to \Lp^r(I)$ is uniformly continuous on bounded subsets.
If $r = 1$, it coincides with the product of \rprop{Lp}.\eqref{it:lp-holder}.
\end{cor}
\begin{proof}
Since $(\lambda^{1/p} x_1)(\lambda^{1/q} x_2) = \lambda^{1/r} x_1 x_2$, \rlem{pq-crit}.\eqref{it:pq-homog} implies that the function $x_1 x_2$ is $((p,q),r)$-continuous.
By \rthm{calc-Lp}, the product is a well-defined map $\Lp^p(I) \times \Lp^q(I) \to \Lp^r(I)$, and it is uniformly continuous on bounded subsets.

Let $r = 1$.
Both this map and the product of \rprop{Lp}.\eqref{it:lp-holder} are continuous, and they agree on the dense subset $L \times L$ by \rthm{calc0}.\eqref{it:calc0-ext}.
Hence, they are equal, and the inequality holds by \rprop{Lp}.\eqref{it:lp-holder}.

In general, let $p' = p/r$ and $q' = q/r$.
Then $p',q' > 1$ and $1/p' + 1/q' = 1$.
By \rcor{Lp-pow}, $|u|^r \in \Lp^{p'}(I)$ and $\norm{|u|^r}_{p'} = \norm{u}_p^{p/p'} = \norm{u}_p^r$.
Similarly, $|v|^r \in \Lp^{q'}(I)$ and $\norm{|v|^r}_{q'} = \norm{v}_q^r$.
By \rthm{calc0}, $|uv|^r = |u|^r |v|^r$.
By \rprop{Lp-char} and the case $r = 1$, we get $\norm{uv}_r^r = \norm{|u|^r |v|^r}_1 \le \norm{u}_p^r \norm{v}_q^r$.
\end{proof}

Classically, the condition $1 \in L$ means that the underlying measure is finite.
In this case, the Lebesgue spaces decrease as the exponent grows, which follows from H\"older's inequality.
The constant in the norm estimate is controlled by $I(1)$, which is the measure of the whole space.
We bound it by powers of a positive real $M \ge I(1)$ since the power $I(1)^{1/p - 1/r}$ is not defined without deciding whether $I(1) > 0$ or $p < r$.

\begin{prop}[Lp-finite]
Suppose that $1 \in L$, and let $1 \le p \le r$.
Then $\Lp^r(I) \subseteq \Lp^p(I)$, and, for all $u \in \Lp^r(I)$ and all real $M > 0$ such that $M \ge I(1)$,
\[ \norm{u}_p \le M^{1/p - 1/r} \norm{u}_r. \]
\end{prop}
\begin{proof}
Let $u \in \Lp^r(I)$.
For every real number $x$, we have $|x|^p \le 1 + |x|^r$: if $|x| \le 1$, then $|x|^p \le 1$, and if $|x| \ge 1$, then $|x|^p \le |x|^r$.
By \rthm{calc0}, $|u|^p \le 1 + |u|^r$.
Since $1 \in L \subseteq \Lone(I)$ and $|u|^r \in \Lone(I)$ by \rprop{Lp-char}, \rcor{clip-Lp} implies that $|u|^p \in \Lone(I)$.
By \rprop{Lp-char}, $u \in \Lp^p(I)$.

We may use case distinctions on real numbers to prove the inequality.
If $p = r$, it is trivial.
Suppose that $p < r$, and let $q = pr/(r - p)$.
Then $q \ge p \ge 1$ and $1/r + 1/q = 1/p$.
Since $1 \in L$ and $|1|^q = 1$ by \rthm{calc0}, we have $\norm{1}_q = I(1)^{1/q} \le M^{1/q}$.
By \rcor{Lp-prod},
\[ \norm{u}_p = \norm{u \cdot 1}_p \le \norm{u}_r \norm{1}_q \le M^{1/p - 1/r} \norm{u}_r. \qedhere \]
\end{proof}

\subsection{$\Lp^\infty$ space}

The space $\Lp^\infty(I)$ consists of bounded elements of $\Lp^0(I)$.
Its norm takes values in upper reals.

\begin{defn}[Linf]
The space $\Lp^\infty(I)$ of \emph{bounded elements} is the set $B(\Lp^0(I))$ of bounded elements of $\Lp^0(I)$ equipped with the uniform norm $\norm{\cdot}_\infty$.
\end{defn}

By \rlem{levels}.\eqref{it:lev-basic} and \rlem{tau-lipschitz}, $\Lp^\infty(I)$ is a $\tau$-Riesz subspace of $\Lp^0(I)$.
Since $\Lp^0(I)$ contains constants, boundedness can be expressed in terms of the order:

\begin{lem}[Linf-bound]
Let $u \in \Lp^0(I)$.
\begin{enumerate}
\item \label{it:linf-level} For every rational $q > 0$, the element $u$ is bounded by $q$ if and only if $|u| \le q$.
\item \label{it:linf-meas} If $|u| \le \varepsilon$ for a rational $\varepsilon > 0$, then $\norm{u}_h \le I(\tau_\varepsilon h)$ for all $h \in L^+$.
\item \label{it:linf-real} For every real $M \ge 0$, we have $|u| \le M$ if and only if $u \in \Lp^\infty(I)$ and $\norm{u}_\infty \le M$.
\end{enumerate}
\end{lem}
\begin{proof}
\eqref{it:linf-level}
By \rcor{L0-alg}.\eqref{it:L0-unit}, $\tau_q |u| = q (|u|/q \wedge 1) = |u| \wedge q$.
Hence, $\tau_q |u| = |u|$ if and only if $|u| \le q$.

\eqref{it:linf-meas}
If $|u| \le \varepsilon$, then $|u| \wedge h \le \varepsilon \wedge h = \tau_\varepsilon h$ by \rcor{L0-alg}.\eqref{it:L0-unit}, so $\norm{u}_h \le I(\tau_\varepsilon h)$ by \rcor{L0-norm}.

\eqref{it:linf-real}
Suppose that $|u| \le M$.
Then $|u| \le q$ for every rational $q > M$, so $u$ is bounded and $\norm{u}_\infty \le M$ by \eqref{it:linf-level}.

Conversely, suppose that $\norm{u}_\infty \le M$, and let $v = (|u| - M)^+$.
Let $\varepsilon > 0$ be rational.
Since $\norm{u}_\infty < M + \varepsilon$, we have $|u| \le M + \varepsilon$ by \eqref{it:linf-level}, so $0 \le v \le \varepsilon$.
By \eqref{it:linf-meas}, $\norm{v}_h \le I(\tau_\varepsilon h)$ for all $h \in L^+$.
Since $\varepsilon$ is arbitrary, \axref{R1} implies that $\norm{v}_h = 0$ for all $h \in L^+$.
Since $\Lp^0(I)$ is separated as a uniform space, $v = 0$, that is, $|u| \le M$.
\end{proof}

Thus, $\norm{u}_\infty$ is the infimum of all real $M \ge 0$ such that $|u| \le M$, as in the classical definition of the essential supremum, and this infimum is attained whenever it is a real number.

\begin{thm}[Linf-banach]
$\Lp^\infty(I)$ is a subalgebra of $\Lp^0(I)$, and it is a commutative Banach algebra.
Moreover, the following hold for all $u,v \in \Lp^\infty(I)$:
\begin{enumerate}
\item \label{it:linf-mono} $|u| \le |v|$ implies $\norm{u}_\infty \le \norm{v}_\infty$.
\item \label{it:linf-pow} $\norm{|u|^p}_\infty = \norm{u}_\infty^p$ for every real $p > 0$. In particular, $\norm{u^2}_\infty = \norm{u}_\infty^2$.
\item \label{it:linf-unit} If $1 \ne 0$ in $\Lp^0(I)$, then $\norm{1}_\infty = 1$.
\end{enumerate}
\end{thm}
\begin{proof}
\emph{Algebra and norm.}
Let $q,q' > 0$ be rational numbers such that $|u| \le q$ and $|v| \le q'$.
Then $|u + v| \le q + q'$.
Since $|x_1 x_2| \le q q'$ on $[-q,q] \times [-q',q']$, we also have $|uv| \le q q'$ by \rcor{L0-alg}.\eqref{it:L0-box}.
Finally, $|1| \le 1$.
By \rlem{Linf-bound}, $\Lp^\infty(I)$ is a unital subring of $\Lp^0(I)$, $\norm{u + v}_\infty \le \norm{u}_\infty + \norm{v}_\infty$, $\norm{uv}_\infty \le \norm{u}_\infty \norm{v}_\infty$, and $\norm{1}_\infty \le 1$.
It is commutative by \rcor{L0-alg}.\eqref{it:L0-ring}.
If $\norm{u}_\infty = 0$, then $|u| \le 0$ by \rlem{Linf-bound}.\eqref{it:linf-real}, so $u = 0$.

Let $\lambda \in \mathbb{R}$.
The absolute value of the constant $\lambda$ is the constant $|\lambda|$, so $\lambda$ belongs to $\Lp^\infty(I)$ and $\norm{\lambda}_\infty \le |\lambda|$.
Hence, $\Lp^\infty(I)$ is a subalgebra and $\norm{\lambda u}_\infty \le |\lambda| \norm{u}_\infty$.
For the converse inequality, let $\norm{\lambda u}_\infty < r$, and choose a rational $s < r$ such that $|\lambda u| \le s$.
Let $M > 0$ be a rational number such that $\norm{u}_\infty < M$.
Either $|\lambda| > 0$ or $|\lambda| < r/M$.
In the first case, $|u| = |\lambda|^{-1} |\lambda u| \le s/|\lambda|$, so $|\lambda| \norm{u}_\infty \le s < r$.
In the second case, $|\lambda| \norm{u}_\infty \le |\lambda| M < r$.

\emph{Completeness.}
Let $F$ be a Cauchy filter on $\Lp^\infty(I)$.
By \rlem{Linf-bound}.\eqref{it:linf-meas} and \axref{R1}, the inclusion $\Lp^\infty(I) \to \Lp^0(I)$ is uniformly continuous.
Since $\Lp^0(I)$ is complete, $F$ converges to some $w$ in $\Lp^0(I)$.
Let $\varepsilon > 0$ be rational.
There is $A \in F$ such that $|a - b| \le \varepsilon$ for all $a,b \in A$.
Fix $a \in A$.
The set
\[ \{ b \in \Lp^0(I) \mid |a - b| \le \varepsilon \} = \{ b \in \Lp^0(I) \mid \tau_\varepsilon |a - b| = |a - b| \} \]
is closed in $\Lp^0(I)$ since the operations are continuous.
It contains $A$, so it also contains the limit $w$ of $F$.
Thus, $|a - w| \le \varepsilon$ for all $a \in A$.
It follows that $w = a - (a - w)$ belongs to $\Lp^\infty(I)$ and that $F$ converges to $w$ in the norm $\norm{\cdot}_\infty$.

\eqref{it:linf-mono}
If $|v| \le q$, then $|u| \le q$.

\eqref{it:linf-pow}
Let $q > 0$ be a real number.
If $|u| \le q$, then $|u|^p \le q^p$ by \rcor{L0-alg}.\eqref{it:L0-box} since $|x|^p \le q^p$ on $[-q,q]$.
Conversely, if $|u|^p \le q^p$, then $|u| = (|u|^p)^{1/p} \le q$ for the same reason.
The claim follows from \rlem{Linf-bound}.\eqref{it:linf-real}.

\eqref{it:linf-unit}
We need to show that $\norm{1}_\infty < r$ implies $r > 1$ for rational $r$.
Suppose that $r \le 1$.
Then $1 \le q$ in $\Lp^0(I)$ for some rational $q < 1$, so $(1 - q) \cdot 1 \le 0$.
Since $1 \ge 0$ in $\Lp^0(I)$, it follows that $1 = 0$, which is a contradiction.
\end{proof}

The functional calculus restricts to $\Lp^\infty(I)$, where it is continuous with respect to the norm:

\begin{prop}[Linf-calc]
Let $\varphi : \mathbb{R}^n \to \mathbb{R}$ be a cover map.
If $u \in \Lp^\infty(I)^n$, then $\varphi(u) \in \Lp^\infty(I)$.
The map $\varphi : \Lp^\infty(I)^n \to \Lp^\infty(I)$ is uniformly continuous on bounded subsets with respect to $\norm{\cdot}_\infty$.
\end{prop}
\begin{proof}
Let $M > 0$ be such that $|u_i| \le M$ for all $i$.
Since $\varphi$ is bounded on bounded sets, there is $C > 0$ such that $|\varphi| \le C$ on $[-M,M]^n$.
By \rcor{L0-alg}.\eqref{it:L0-box}, $|\varphi(u)| \le C$, so $\varphi(u) \in \Lp^\infty(I)$.

Let $\varepsilon > 0$.
Since $\varphi$ is uniformly continuous on $[-M-1,M+1]^n$, there is $0 < \delta \le 1$ such that $|\varphi(x + z) - \varphi(x)| \le \varepsilon$ for all $x \in [-M,M]^n$ and $z \in [-\delta,\delta]^n$.
Let $u,v \in \Lp^\infty(I)^n$ be such that $|u_i| \le M$ and $|v_i - u_i| \le \delta$ for all $i$.
Applying \rcor{L0-alg}.\eqref{it:L0-box} to the function $(x,z) \mapsto \varphi(x + z) - \varphi(x)$ and the tuple $(u, v - u)$, we get $|\varphi(v) - \varphi(u)| \le \varepsilon$.
\end{proof}

Next, we compare $\Lp^\infty(I)$ with the other Lebesgue spaces.
The first part of the following proposition is H\"older's inequality for the exponents $\infty$ and $p$.

\begin{prop}[Linf-Lp]
Let $p \ge 1$.
\begin{enumerate}
\item \label{it:linf-holder} If $u \in \Lp^\infty(I)$ and $v \in \Lp^p(I)$, then $uv \in \Lp^p(I)$ and $\norm{uv}_p \le \norm{u}_\infty \norm{v}_p$.
Thus, $\Lp^p(I)$ is a module over $\Lp^\infty(I)$.
\item \label{it:linf-interp} If $u \in \Lp^p(I) \cap \Lp^\infty(I)$ and $r \ge p$, then $u \in \Lp^r(I)$ and $\norm{u}_r^r \le \norm{u}_\infty^{r-p} \norm{u}_p^p$.
\item \label{it:linf-full} $L = \Lone(I) \cap \Lp^\infty(I)$ as subspaces of $\Lp^0(I)$, and the uniform norm of $L$ is the restriction of the norm of $\Lp^\infty(I)$.
Moreover, $L$ is an ideal of the ring $\Lp^\infty(I)$.
\item \label{it:linf-finite} $L = \Lp^\infty(I)$ if and only if $1 \in L$.
\end{enumerate}
\end{prop}
\begin{proof}
\eqref{it:linf-holder}
Let $q > 0$ be a rational number such that $|u| \le q$.
Then $u = c_q(u)$, and $|c_q(x) y| \le q|y|$ for all $x,y \in \mathbb{R}$, so $|uv| \le q|v|$ by \rthm{calc0}.
Since $q|v| \in \Lp^p(I)$, \rcor{clip-Lp} implies that $uv \in \Lp^p(I)$ and $\norm{uv}_p \le q \norm{v}_p$.
The inequality follows since this holds for every such $q$.
The module axioms hold since they hold in the ring $\Lp^0(I)$.

\eqref{it:linf-interp}
Let $q > 0$ be a rational number such that $|u| \le q$.
If $0 < |x| \le q$, then $|x|^r = |x|^{r-p} |x|^p \le q^{r-p} |x|^p$.
By continuity, $|x|^r \le q^{r-p} |x|^p$ for all $|x| \le q$, so we have $|u|^r \le q^{r-p} |u|^p$ by \rcor{L0-alg}.\eqref{it:L0-box}.
By \rprop{Lp-char}, $|u|^p \in \Lone(I)$, so $|u|^r \in \Lone(I)$ and $\norm{|u|^r}_1 \le q^{r-p} \norm{|u|^p}_1$ by \rcor{clip-Lp}.
By \rprop{Lp-char} again, $u \in \Lp^r(I)$ and $\norm{u}_r^r \le q^{r-p} \norm{u}_p^p$.
The inequality follows since this holds for every such $q$.

\eqref{it:linf-full}
Elements of $L$ are bounded, so $L \subseteq \Lone(I) \cap \Lp^\infty(I)$.
Conversely, let $u \in \Lone(I)$ be bounded as an element of $\Lp^0(I)$.
The embedding $\Lone(I) \to \Lp^0(I)$ is an injective $\tau$-Riesz homomorphism by \rprop{Lp-L0}, so $u$ is also bounded as an element of $\Lone(I)$.
Since $\Lone(I)$ is the completion of $L$, \rlem{full-compl-bound} implies that $u \in L$.
The norms agree since the embedding $L \to \Lp^0(I)$ is an injective $\tau$-Riesz homomorphism.
Finally, if $u \in \Lp^\infty(I)$ and $f \in L$, then $uf \in \Lone(I)$ by \eqref{it:linf-holder} and $uf \in \Lp^\infty(I)$ by \rthm{Linf-banach}, so $uf \in L$.

\eqref{it:linf-finite}
If $L = \Lp^\infty(I)$, then $1 \in L$.
Conversely, if $1 \in L$, then $u = u \cdot 1 \in L$ for all $u \in \Lp^\infty(I)$ since $L$ is an ideal.
\end{proof}

Finally, we show that the norm of $\Lp^\infty(I)$ is determined by its action on $\Lone(I)$.
This shows that the inequality of \rprop{Linf-Lp}.\eqref{it:linf-holder} is optimal for $p = 1$.

\begin{lem}[mult-bound]
Let $u \in \Lp^0(I)$ and let $M \ge 0$ be a real number.
Suppose that $uf \in \Lone(I)$ and $I(uf) \le M I(f)$ for all $f \in L^+$.
Then $u \le M$.
\end{lem}
\begin{proof}
Let $v = (u - M)^+$, let $h \in L^+$, and let $w = v \wedge h$.
By \rlem{clip}, $w \in L^+$.
For all real numbers $x$ and $t$, the number $s = (x - M)^+ \wedge t^+$ satisfies $Ms + s^2 \le xs$: if $x \le M$, then $s = 0$; if $x \ge M$, then $0 \le s \le x - M$.
By \rthm{calc0}, we can substitute $x = u$ and $t = h$, which gives $Mw + w^2 \le uw$.
Since $uw \in \Lone(I)$ by the assumption, integrating gives
\[ M I(w) + I(w^2) \le I(uw) \le M I(w). \]
Hence, $\norm{w}_2^2 = I(w^2) = 0$, so $w = 0$ by \rlem{p-sep}.

By \rcor{L0-norm}, $\norm{v}_h = I(w) = 0$ for all $h \in L^+$.
It follows that $v = 0$, that is, $u \le M$.
\end{proof}

\begin{prop}[Linf-mult]
Let $u \in \Lp^0(I)$ and let $M \ge 0$ be a real number.
Then the following conditions are equivalent:
\begin{enumerate}
\item \label{it:lm-bound} $|u| \le M$;
\item \label{it:lm-norm} $uf \in \Lone(I)$ and $\norm{uf}_1 \le M \norm{f}_1$ for all $f \in \Lone(I)$;
\item \label{it:lm-int} $uf \in \Lone(I)$ and $|I(uf)| \le M \norm{f}_1$ for all $f \in \Lone(I)$;
\item \label{it:lm-pos} $uf \in \Lone(I)$ and $|I(uf)| \le M I(f)$ for all $f \in L^+$.
\end{enumerate}
\end{prop}
\begin{proof}
\eqref{it:lm-bound} implies \eqref{it:lm-norm} by \rprop{Linf-Lp}.\eqref{it:linf-holder} and \rlem{Linf-bound}.\eqref{it:linf-real}.
\eqref{it:lm-norm} implies \eqref{it:lm-int} since $|I(uf)| \le \norm{uf}_1$.
\eqref{it:lm-int} implies \eqref{it:lm-pos} since $\norm{f}_1 = I(f)$ for $f \in L^+$.
Finally, if \eqref{it:lm-pos} holds, then $I(uf) \le M I(f)$ and $I(-uf) \le M I(f)$ for all $f \in L^+$.
By \rlem{mult-bound}, $u \le M$ and $-u \le M$, so $|u| \le M$.
\end{proof}

\begin{cor}[Linf-op]
For all $u \in \Lp^\infty(I)$, the norm $\norm{u}_\infty$ is the infimum, as an upper real, of all real $M \ge 0$ such that $\norm{uf}_1 \le M \norm{f}_1$ for all $f \in \Lone(I)$.
\end{cor}
\begin{proof}
By \rlem{Linf-bound}.\eqref{it:linf-real}, it is enough to show that $|u| \le M$ if and only if $\norm{uf}_1 \le M \norm{f}_1$ for all $f \in \Lone(I)$.
Since $uf \in \Lone(I)$ for all $f \in \Lone(I)$ by \rprop{Linf-Lp}.\eqref{it:linf-holder}, this follows from \rprop{Linf-mult}.
\end{proof}

\section{Duality}
\label{sec:duality}

In this section, we describe the dual spaces of the Lebesgue spaces.
Let $p$ be a real number such that either $p = 1$ or $1 < p < \infty$, and let $q$ be the conjugate exponent: $1/p + 1/q = 1$ if $p > 1$, and $q = \infty$ if $p = 1$.
Every $g \in \Lp^q(I)$ defines a bounded functional $u \mapsto I(gu)$ on $\Lp^p(I)$.
Classically, every bounded functional on $\Lp^p(\mu)$ is of this form if $1 < p < \infty$, and also if $p = 1$ and $\mu$ is $\sigma$-finite.
Constructively, this cannot hold as stated.
The norm of a bounded functional is in general only an upper real, while the norm of the functional defined by $g$ is $\norm{g}_q$, which is a real number if $q < \infty$.
For $1 < p < \infty$, this is the only obstruction: the functionals defined by elements of $\Lp^q(I)$ are exactly the normable ones (\rthm{dual-p}).
The proof follows the classical argument via uniform convexity.
For $p = 1$, the norm $\norm{g}_\infty$ is itself only an upper real, so the functionals defined by elements of $\Lp^\infty(I)$ need not be normable.
Instead, we characterize them by a local condition: a bounded functional $\Lambda$ on $\Lone(I)$ is of this form if and only if, for every $h \in L^+$, the functional $u \mapsto \Lambda(hu)$ on $\Lp^2(I)$ is normable (\rthm{dual-1}).
As an application, we obtain a Radon--Nikodym theorem for integrals dominated by a multiple of $I$ (\rcor{rn}).

Throughout this section, $(L,I)$ is a full integration space, either $p = 1$ or $1 < p < \infty$, and $q$ is the conjugate exponent of $p$.

\subsection{Normable functionals}

We first recall the constructive notion of the norm of a functional.

\begin{defn}[dual]
Let $E$ be a normed space over $\mathbb{R}$.
A \emph{bounded functional} on $E$ is an $\mathbb{R}$-linear map $\Lambda : E \to \mathbb{R}$ such that $|\Lambda u| \le C \norm{u}$ for some real $C \ge 0$ and all $u \in E$.
The \emph{norm} of $\Lambda$ is the upper real
\[ \norm{\Lambda} = \inf \{ C \in \mathbb{R}_{\ge 0} \mid |\Lambda u| \le C \norm{u} \text{ for all } u \in E \}, \]
that is, $\norm{\Lambda} < r$ if and only if there is $C < r$ such that $|\Lambda u| \le C \norm{u}$ for all $u \in E$.
The \emph{dual space} $E^*$ is the vector space of bounded functionals on $E$.
A bounded functional $\Lambda$ is \emph{normable} if the set $\{ |\Lambda u| \mid u \in E,\ \norm{u} \le 1 \}$ has a supremum.
\end{defn}

\begin{remark}[normable]
A bounded functional $\Lambda$ is normable if and only if the set
\[ \{ \Lambda u \mid u \in E,\ \norm{u} \le 1 \} \]
has a supremum, and the two suprema are equal.
Indeed, the unit ball is closed under negation and $|\Lambda u| = \Lambda u \vee \Lambda(-u)$, so, for every real $x$, we have $|\Lambda u| > x$ for some $u$ in the unit ball if and only if $\Lambda u > x$ for some $u$ in the unit ball.
\end{remark}

The norm of $E^*$ satisfies the triangle inequality, but its values are upper reals, so $E^*$ is a normed space only in the same weak sense as $\Lp^\infty(I)$.
For normable functionals, the two possible definitions of the norm agree:

\begin{lem}[normable]
Let $\Lambda$ be a normable functional on a normed space $E$, and let $s = \sup \{ |\Lambda u| \mid u \in E,\ \norm{u} \le 1 \}$.
Then $|\Lambda u| \le s \norm{u}$ for all $u \in E$, and $\norm{\Lambda} = s$.
In particular, the norm of a normable functional is a real number.
\end{lem}
\begin{proof}
Let $u \in E$.
For every rational $r > \norm{u}$, the element $u/r$ belongs to the unit ball, so $|\Lambda u| \le s r$.
Hence, $|\Lambda u| \le s \norm{u}$, and $\norm{\Lambda} \le s$.
Conversely, if $|\Lambda u| \le C \norm{u}$ for all $u$, then $|\Lambda u| \le C$ on the unit ball, so $s \le C$.
Thus, $s \le \norm{\Lambda}$.
\end{proof}

Constructively, a bounded functional need not be normable.
Moreover, normable functionals need not form a linear subspace.
We will see that, in contrast, the normable functionals on $\Lp^p(I)$ form a linear subspace for $1 < p < \infty$ (\rcor{dual-p}).

The functionals we are interested in are defined by the following pairing.
For $g \in \Lp^q(I)$, let $T_q g : \Lp^p(I) \to \mathbb{R}$ be the map
\[ (T_q g)(u) = I(gu). \]
Here the product $gu \in \Lone(I)$ is the product of $\Lp^0(I)$, which belongs to $\Lone(I)$ by \rcor{Lp-prod} if $p > 1$ and by \rprop{Linf-Lp}.\eqref{it:linf-holder} if $p = 1$.

\begin{prop}[pairing]
For every $g \in \Lp^q(I)$, the map $T_q g$ is a bounded functional on $\Lp^p(I)$, and the map $T_q : \Lp^q(I) \to \Lp^p(I)^*$ is linear and injective.
Moreover,
\[ \norm{T_q g} = \norm{g}_q, \]
and $T_q g$ is normable if $p > 1$.
\end{prop}
\begin{proof}
Linearity of $T_q g$ and of $T_q$ follows from bilinearity of the product in the $\mathbb{R}$-algebra $\Lp^0(I)$ and linearity of $I$.
Since $\Lp^q(I)$ is separated, injectivity of $T_q$ follows from linearity and the equality $\norm{T_q g} = \norm{g}_q$.
It remains to prove that $T_q g$ is bounded, that this equality holds, and that $T_q g$ is normable for $p > 1$.

Let $p = 1$.
By \rlem{Linf-bound}.\eqref{it:linf-real}, $\norm{g}_\infty$ is the infimum of all real $M \ge 0$ such that $|g| \le M$.
By \rprop{Linf-mult}, $|g| \le M$ if and only if $|I(gu)| \le M \norm{u}_1$ for all $u \in \Lone(I)$.
Hence, $T_\infty g$ is bounded and $\norm{T_\infty g} = \norm{g}_\infty$.

Let $p > 1$.
By \rcor{Lp-prod}, $|I(gu)| \le \norm{gu}_1 \le \norm{g}_q \norm{u}_p$ for all $u \in \Lp^p(I)$, so $T_q g$ is bounded, and $|I(gu)| \le \norm{g}_q$ whenever $\norm{u}_p \le 1$.
Let $\varepsilon > 0$.
Either $\norm{g}_q < \varepsilon$ or $\norm{g}_q > 0$.
In the first case, $u = 0$ satisfies $|I(gu)| > \norm{g}_q - \varepsilon$.
In the second case, let $\psi \in \Lp^p(I)$ be the image of $g$ under the map induced by $(x^+)^{q/p} - (x^-)^{q/p}$.
By \rcor{Lp-pow}, $\norm{\psi}_p = \norm{g}_q^{q/p} = \norm{g}_q^{q-1} > 0$.
Since $q/p + 1 = q$, we have $x \bigl( (x^+)^{q/p} - (x^-)^{q/p} \bigr) = |x|^q$ for all $x \in \mathbb{R}$, so $g\psi = |g|^q$ by \rthm{calc0}, and $I(g\psi) = \norm{g}_q^q$ by \rprop{Lp-char}.
Then $u = \psi/\norm{\psi}_p$ satisfies $\norm{u}_p = 1$ and $I(gu) = \norm{g}_q$.
Hence, the supremum of $|I(gu)|$ over the unit ball exists and equals $\norm{g}_q$, so $T_q g$ is normable and $\norm{T_q g} = \norm{g}_q$ by \rlem{normable}.
\end{proof}

\subsection{Uniform convexity}

For $1 < p < \infty$, we prove that $\Lp^p(I)$ is uniformly convex and deduce that normable functionals on it attain their norm.

\begin{defn}
A normed space $E$ is \emph{uniformly convex} if, for every $\varepsilon > 0$, there is $\delta > 0$ such that $\norm{u - v} < \varepsilon$ for all $u,v \in E$ with $\norm{u} \le 1$, $\norm{v} \le 1$, and $\norm{(u + v)/2} > 1 - \delta$.
\end{defn}

Clarkson~\cite{clarkson} proved that $\Lp^p(\mu)$ is uniformly convex for $1 < p < \infty$.
For $p \ge 2$, this follows from his inequality $|(a + b)/2|^p + |(a - b)/2|^p \le (|a|^p + |b|^p)/2$.
For $p < 2$, he proved the harder inequality $\norm{(u + v)/2}_p^q + \norm{(u - v)/2}_p^q \le \bigl( \norm{u}_p^p/2 + \norm{v}_p^p/2 \bigr)^{q-1}$, where $q$ is the conjugate exponent.
Bishop and Bridges~\cite[Ch.~7, Theorem~3.20 and Corollary~3.22]{bishop-bridges} gave a constructive proof along these lines.
Their proof rests on two inequalities between real numbers~\cite[Ch.~7, Lemma~3.19]{bishop-bridges}.
They integrate them using Minkowski's inequality for $p \ge 2$ and a reverse Minkowski inequality for exponents below~$1$ for $p < 2$.
The inequalities between real numbers are choice-free, but the integration step relies on their measure theory, in particular on the reverse Minkowski inequality, whose proof uses countable choice.
We take a different route: we prove a single pointwise inequality and integrate it directly, as one does with Clarkson's inequality for $p \ge 2$.
The constants in this inequality depend continuously on $p$, so we do not need to decide whether $p \le 2$ or $p \ge 2$.
The resulting modulus is of order $\varepsilon^p$ for $p \ge 2$, the same as in Clarkson's first inequality.
For $p < 2$, it is of order $\varepsilon^2$, whereas Clarkson's second inequality gives only $\varepsilon^q$.

For real $r > 1$, we write $\sigma_r$ for the \emph{signed power}
\[ \sigma_r(x) = (x^+)^{r-1} - (x^-)^{r-1}. \]
It is continuous, increasing, and positively homogeneous of degree $r - 1$, that is, $\sigma_r(\lambda x) = \lambda^{r-1} \sigma_r(x)$ for $\lambda \ge 0$.
We have $x \sigma_r(x) = |x|^r$ and $|\sigma_r(x)|^{r'} = |x|^r$, where $r'$ is the conjugate exponent of $r$.
Moreover, for all $x,y \in \mathbb{R}$,
\begin{equation}\label{eq:sp-tangent}
|x|^r + r \sigma_r(x)(y - x) \le |y|^r.
\end{equation}
Indeed, since $x \sigma_r(x) = |x|^r$, this inequality is equivalent to $r \sigma_r(x) y \le |y|^r + (r - 1)|x|^r$.
Since $|\sigma_r(x)|^{r'} = |x|^r$ and $1/r' = (r - 1)/r$, this follows from Young's inequality $\sigma_r(x) y \le |\sigma_r(x)|^{r'}/r' + |y|^r/r$.
Intuitively, $r \sigma_r$ is the derivative of $|x|^r$, so \eqref{eq:sp-tangent} says that the graph of the convex function $|x|^r$ lies above its tangent lines.

In particular, taking $x = 1$ and $y = 1 + t$, we get \emph{Bernoulli's inequality}: for all real $t \ge -1$,
\begin{equation}\label{eq:bernoulli}
(1 + t)^s \ge 1 + s t \text{ if } s \ge 1, \qquad (1 + t)^s \le 1 + s t \text{ if } 0 < s \le 1.
\end{equation}
The case $s = 1$ is trivial, and the second inequality follows from the first one applied to $1/s$ and $s t$.

The following lemma bounds the growth of the derivative $p \sigma_p$ of $|x|^p$ from below, that is, it quantifies the strict convexity of $|x|^p$ on the cone $0 \le y \le R z$.

\begin{lem}[sp-convex]
Let $p > 1$ and $R \ge 0$, and let $m = 1 \wedge (p - 1)(R + 1)^{-(2 - p)^+}$.
Then, for all $y,z \ge 0$ such that $y \le R z$,
\[ \sigma_p(y + z) - \sigma_p(y - z) \ge m z^{p-1}. \]
\end{lem}
\begin{proof}
If $z = 0$, then $y = 0$ and the inequality is trivial.
Otherwise, by homogeneity of $\sigma_p$, we may assume that $z = 1$.
If $y \le 1$, then $\sigma_p(y + 1) \ge 1$ and $\sigma_p(y - 1) \le 0$.
Let $y \ge 1$.
Let $s = p - 1$; then $\sigma_p(y + 1) = (y + 1)^s$ and $\sigma_p(y - 1) = (y - 1)^s$.
We use Bernoulli's inequality \eqref{eq:bernoulli}.

If $p \ge 2$, then $\sigma_p(y - 1) \le \sigma_p(y)$ and $(y + 1)^s = y^s (1 + 1/y)^s \ge y^s + s y^{s-1} \ge y^s + s$, so $\sigma_p(y + 1) - \sigma_p(y - 1) \ge p - 1 \ge 1$.

If $p \le 2$, then $y - 1 = (y + 1)(1 - t)$ with $t = 2/(y + 1) \in [0,1]$, so
\begin{align*}
\sigma_p(y + 1) - \sigma_p(y - 1) & = (y + 1)^s \bigl( 1 - (1 - t)^s \bigr) \ge (y + 1)^s s t \\
& = 2 s (y + 1)^{s-1} \ge 2(p - 1)(R + 1)^{p-2},
\end{align*}
where the last inequality holds since $y + 1 \le R + 1$ and $s - 1 \le 0$.

In both cases, the difference is at least $m$.
\end{proof}

For $p > 1$ and $a,b \in \mathbb{R}$, let
\[ D_p(a,b) = \frac{|a|^p + |b|^p}{2} - \Bigl| \frac{a + b}{2} \Bigr|^p, \]
which is nonnegative by convexity of $|x|^p$.

\begin{lem}[uc-real]
Let $p > 1$.
For every $\eta > 0$, there is $K > 0$ such that, for all $a,b \in \mathbb{R}$,
\[ |a - b|^p \le \eta \bigl( |a|^p + |b|^p \bigr) + K D_p(a,b). \]
\end{lem}
\begin{proof}
Choose a rational $\theta > 0$ such that $2^{p-1} \theta^p \le \eta$, and let
\[ R = 2/\theta, \qquad m = 1 \wedge (p - 1)(R + 1)^{-(2 - p)^+}, \qquad K = \frac{2 \cdot 4^p}{p m}. \]
We prove the inequality for this $K$.
Let $c = (a + b)/2$ and $h = (a - b)/2$, so that $a = c + h$ and $b = c - h$.
Since the claim is an inequality between real numbers, we may argue by cases.

Suppose that $|h| \le \theta |c|$.
By convexity, $|c|^p \le (|a|^p + |b|^p)/2$, so
\[ |a - b|^p = 2^p |h|^p \le 2^p \theta^p |c|^p \le 2^{p-1} \theta^p \bigl( |a|^p + |b|^p \bigr) \le \eta \bigl( |a|^p + |b|^p \bigr). \]

Suppose that $\theta |c| \le |h|$.
Since the inequality does not change if we replace $a,b$ with $-a,-b$, we may assume that $c \ge 0$.
Similarly, the inequality does not change if we swap $a$ and $b$, so we may assume that $h \ge 0$; then $c \le R h/2$.
By \eqref{eq:sp-tangent}, we have
\begin{align*}
|c + h|^p & \ge |c + h/2|^p + p \sigma_p(c + h/2) \cdot h/2, & |c + h/2|^p & \ge |c|^p + p \sigma_p(c) \cdot h/2, \\
|c - h|^p & \ge |c - h/2|^p - p \sigma_p(c - h/2) \cdot h/2, & |c - h/2|^p & \ge |c|^p - p \sigma_p(c) \cdot h/2.
\end{align*}
Adding these inequalities and using \rlem{sp-convex} with $y = c$ and $z = h/2$, we get
\[ 2 D_p(a,b) = |c + h|^p + |c - h|^p - 2|c|^p \ge p \cdot \frac{h}{2} \bigl( \sigma_p(c + h/2) - \sigma_p(c - h/2) \bigr) \ge p m (h/2)^p. \]
Hence,
\[ |a - b|^p = 4^p (h/2)^p \le \frac{2 \cdot 4^p}{p m} D_p(a,b) = K D_p(a,b). \qedhere \]
\end{proof}

\begin{prop}[unif-convex]
For $1 < p < \infty$, the space $\Lp^p(I)$ is uniformly convex.
\end{prop}
\begin{proof}
Let $\varepsilon > 0$, let $\eta = \varepsilon^p/8$, and let $K > 0$ satisfy \rlem{uc-real} for $\eta$.
Let $\delta = 1 \wedge \varepsilon^p/(4pK)$.
Let $u,v \in \Lp^p(I)$ be such that $\norm{u}_p \le 1$, $\norm{v}_p \le 1$, and $\norm{(u + v)/2}_p > 1 - \delta$.
By \rthm{calc0}, we can substitute $a = u$ and $b = v$ in the inequality of \rlem{uc-real}.
By \rprop{Lp-char}, all terms belong to $\Lone(I)$.
Integrating and using \rprop{Lp-char} again, we get
\begin{align*}
\norm{u - v}_p^p & \le \eta \bigl( \norm{u}_p^p + \norm{v}_p^p \bigr) + K \Bigl( \frac{\norm{u}_p^p + \norm{v}_p^p}{2} - \Bigl\| \frac{u + v}{2} \Bigr\|_p^p \Bigr) \\
& \le 2\eta + K \bigl( 1 - (1 - \delta)^p \bigr) \le 2\eta + K p \delta < \varepsilon^p,
\end{align*}
where the third inequality follows from Bernoulli's inequality \eqref{eq:bernoulli}.
Hence, $\norm{u - v}_p < \varepsilon$.
\end{proof}

\begin{lem}[attain]
Let $E$ be a uniformly convex Banach space, and let $\Lambda$ be a normable functional on $E$ with $\norm{\Lambda} = 1$.
Then there is a unique $u_0 \in E$ such that $\norm{u_0} \le 1$ and $\Lambda u_0 = 1$.
Moreover, $\norm{u_0} = 1$.
\end{lem}
\begin{proof}
By \rlem{normable}, $|\Lambda u| \le \norm{u}$ for all $u \in E$.
For $\delta > 0$, let
\[ S_\delta = \{ u \in E \mid \norm{u} \le 1,\ \Lambda u > 1 - \delta \}. \]
Since $\Lambda$ is normable with norm $1$, the set $S_\delta$ is inhabited by \rremark{normable}.
If $u,v \in S_\delta$, then
\[ \Bigl\| \frac{u + v}{2} \Bigr\| \ge \Lambda \Bigl( \frac{u + v}{2} \Bigr) > 1 - \delta. \]
By uniform convexity, for every $\varepsilon > 0$, there is $\delta > 0$ such that $\norm{u - v} < \varepsilon$ for all $u,v \in S_\delta$.
Since $S_\delta \subseteq S_{\delta'}$ for $\delta \le \delta'$, the sets $S_\delta$ generate a Cauchy filter, which converges to some $u_0 \in E$.
The sets $\{ u \mid \norm{u} \le 1 \}$ and $\{ u \mid \Lambda u \ge 1 - \delta \}$ are closed and contain $S_\delta$, so they contain $u_0$.
Hence, $\norm{u_0} \le 1$ and $\Lambda u_0 \ge 1$.
Since $\Lambda u_0 \le \norm{u_0} \le 1$, we get $\Lambda u_0 = \norm{u_0} = 1$.

If $u_1$ is another element with $\norm{u_1} \le 1$ and $\Lambda u_1 = 1$, then $u_0$ and $u_1$ belong to every $S_\delta$, so $\norm{u_0 - u_1} < \varepsilon$ for every $\varepsilon > 0$, and $u_0 = u_1$.
\end{proof}

\subsection{The dual of $\Lp^p$ for $1 < p < \infty$}

The signed power gives the duality map from $\Lp^r(I)$ to $\Lp^{r'}(I)$:

\begin{lem}[signed-pow]
Let $r > 1$, and let $r'$ be the conjugate exponent of $r$.
The signed power $\sigma_r$ induces a map $\Lp^r(I) \to \Lp^{r'}(I)$ that is uniformly continuous on bounded subsets.
For all $u,v \in \Lp^r(I)$,
\[ \norm{u}_r^r + r I\bigl( \sigma_r(u)(v - u) \bigr) \le \norm{v}_r^r. \]
\end{lem}
\begin{proof}
Since $r/r' = r - 1$, we have $\sigma_r(x) = (x^+)^{r/r'} - (x^-)^{r/r'}$.
Thus, the first claim follows from \rcor{Lp-pow}.
By \rthm{calc0}, we can substitute $x = u$ and $y = v$ in \eqref{eq:sp-tangent}.
All terms belong to $\Lone(I)$: $|u|^r$ and $|v|^r$ by \rprop{Lp-char}, and $\sigma_r(u)(v - u)$ by \rcor{Lp-prod}.
Integrating gives the second claim.
\end{proof}

\begin{thm}[dual-p]
Let $1 < p < \infty$.
Then every normable functional on $\Lp^p(I)$ is of the form $T_q g$ for some $g \in \Lp^q(I)$.
Thus, $T_q$ is a norm-preserving bijection from $\Lp^q(I)$ onto the set of normable functionals on $\Lp^p(I)$.
\end{thm}
\begin{proof}
The second claim follows from the first one and \rprop{pairing}.
Let $\Lambda$ be a normable functional on $\Lp^p(I)$.

\emph{The case $\norm{\Lambda} = 1$.}
By \rprop{unif-convex} and \rlem{attain}, there is $u_0 \in \Lp^p(I)$ such that $\norm{u_0}_p \le 1$ and $\Lambda u_0 = 1$.
Let $g = \sigma_p(u_0) \in \Lp^q(I)$, and let $w \in \Lp^p(I)$.
Let $t > 0$ be a real number such that $t|\Lambda w| \le 1$, and let $x = u_0 + tw$.
By \rlem{normable}, $0 \le 1 + t \Lambda w = \Lambda x \le \norm{x}_p$.
By Bernoulli's inequality \eqref{eq:bernoulli} and \rlem{signed-pow} applied to $x$ and $u_0$,
\[ 1 + p t \Lambda w \le (1 + t \Lambda w)^p \le \norm{x}_p^p \le \norm{u_0}_p^p - p I\bigl( \sigma_p(x)(u_0 - x) \bigr) \le 1 + p t I\bigl( \sigma_p(u_0 + tw) w \bigr). \]
Hence, $\Lambda w \le I(\sigma_p(u_0 + tw) w)$ for all sufficiently small $t > 0$.
Since $\sigma_p : \Lp^p(I) \to \Lp^q(I)$ and $T_q$ are continuous, letting $t \to 0$ gives $\Lambda w \le I(gw)$.
Applying this to $-w$, we get $\Lambda w = I(gw)$.
Thus, $\Lambda = T_q g$.

\emph{The general case.}
We cannot decide whether $\norm{\Lambda} > 0$ or $\Lambda = 0$, so we construct $g$ as a limit.
For $a > 0$, let $P_a$ be the set of $g \in \Lp^q(I)$ such that $|I(gu) - \Lambda u| \le a \norm{u}_p$ for all $u \in \Lp^p(I)$.
Each $P_a$ is inhabited.
Indeed, either $\norm{\Lambda} < a$ or $\norm{\Lambda} > 0$.
In the first case, $0 \in P_a$.
In the second case, $\Lambda/\norm{\Lambda}$ is normable with norm $1$, so $\Lambda/\norm{\Lambda} = T_q g'$ for some $g'$, and $\norm{\Lambda} g' \in P_a$.
If $g,g' \in P_a$, then $\norm{T_q(g - g')} \le 2a$, so $\norm{g - g'}_q \le 2a$ by \rprop{pairing}.
Thus, the sets $P_a$ become arbitrarily small as $a \to 0$.
Since they are also inhabited and $P_a \subseteq P_b$ for $a \le b$, they generate a Cauchy filter on $\Lp^q(I)$, which converges to some $g$.
Each $P_a$ is closed since $g \mapsto I(gu)$ is continuous, so $g \in P_a$ for all $a > 0$.
Hence, $T_q g = \Lambda$.
\end{proof}

\begin{cor}[dual-p]
Let $1 < p < \infty$.
\begin{enumerate}
\item \label{it:dual-p-sub} The normable functionals on $\Lp^p(I)$ form a linear subspace $N^p(I)$ of $\Lp^p(I)^*$, and $T_q$ is a linear isometric isomorphism from $\Lp^q(I)$ onto $N^p(I)$.
In particular, $N^p(I)$ is a Banach space.
\item \label{it:dual-p-refl} (Reflexivity) For every normable functional $\Phi$ on $N^p(I)$, there is a unique $u \in \Lp^p(I)$ such that $\Phi(\Lambda) = \Lambda u$ for all $\Lambda \in N^p(I)$.
\end{enumerate}
\end{cor}
\begin{proof}
\eqref{it:dual-p-sub}
This follows from \rthm{dual-p} since $T_q$ is linear and isometric.

\eqref{it:dual-p-refl}
By \eqref{it:dual-p-sub}, $\Phi \circ T_q$ is a normable functional on $\Lp^q(I)$.
By \rthm{dual-p} with $p$ and $q$ exchanged, there is a unique $u \in \Lp^p(I)$ such that $\Phi(T_q g) = I(ug) = (T_q g)(u)$ for all $g \in \Lp^q(I)$.
Since $T_q$ is onto $N^p(I)$, this means that $\Phi(\Lambda) = \Lambda u$ for all $\Lambda \in N^p(I)$.
\end{proof}

For $p = 2$, \rthm{dual-p} is the representation theorem for normable functionals on the Hilbert space $\Lp^2(I)$ of \rprop{Lp}.\eqref{it:lp-hilbert}, that is, every such functional is of the form $\langle g, - \rangle$ for a unique $g \in \Lp^2(I)$.

\subsection{The dual of $\Lone$}

For $p = 1$, we have $q = \infty$, and the functionals $T_\infty g$ need not be normable since $\norm{T_\infty g} = \norm{g}_\infty$ is in general only an upper real.
We say that a functional $\Lambda$ on $\Lone(I)$ is \emph{positive} if $\Lambda u \ge 0$ for all $u \ge 0$.

\begin{lem}[dual-1-pos]
Let $g \in \Lp^\infty(I)$.
Then $T_\infty g$ is positive if and only if $g \ge 0$.
\end{lem}
\begin{proof}
If $g \ge 0$ and $u \ge 0$, then $gu \ge 0$ by \rthm{calc0} since $x^+ y^+ \ge 0$ for all real $x,y$, so $I(gu) \ge 0$.
Conversely, if $T_\infty g$ is positive, then $I(-gf) \le 0 = 0 \cdot I(f)$ for all $f \in L^+$, so $-g \le 0$ by \rlem{mult-bound}.
\end{proof}

Although $\norm{T_\infty g}$ need not be located, we obtain normable functionals if we multiply by an element $h \in L$ and replace the $\Lone$-norm with the $\Lp^2$-norm.
Indeed, the functional $u \mapsto I(ghu)$ has norm $\norm{gh}_\infty$ on $\Lone(I)$, which is still only an upper real in general, but its norm on $\Lp^2(I)$ is $\norm{gh}_2$, which is a real number since $gh \in \Lp^2(I)$.
We now define such functionals in general.
Let $\Lambda$ be a bounded functional on $\Lone(I)$, and let $h \in L$.
Since $h \in \Lp^2(I)$, \rprop{Lp}.\eqref{it:lp-holder} implies that $hu \in \Lone(I)$ and $\norm{hu}_1 \le \norm{h}_2 \norm{u}_2$ for all $u \in \Lp^2(I)$.
Thus, the map
\[ \Lambda_h : \Lp^2(I) \to \mathbb{R}, \qquad \Lambda_h(u) = \Lambda(hu), \]
is a bounded functional on $\Lp^2(I)$.

\begin{defn}[loc-normable]
A bounded functional $\Lambda$ on $\Lone(I)$ is \emph{locally normable} if $\Lambda_h$ is normable for every $h \in L^+$.
\end{defn}

\begin{remark}
The choice of $\Lp^2(I)$ in the definition of $\Lambda_h$ is only a matter of convenience.
For every $1 < p < \infty$, we get an equivalent condition if we replace $\Lp^2(I)$ with $\Lp^p(I)$.
This follows from \rthm{dual-1}, whose proof works for every such $p$.
The condition $p > 1$ is essential: for $p = 1$ and $\Lambda = T_\infty g$, the norm of $\Lambda_h$ is $\norm{gh}_\infty$, which is in general only an upper real.
\end{remark}

\begin{lem}[loc-normable]
Let $\Lambda$ be a bounded functional on $\Lone(I)$.
\begin{enumerate}
\item \label{it:ln-intr} For $h \in L^+$, the functional $\Lambda_h$ is normable if and only if the set
\[ \{ \Lambda(hf) \mid f \in L,\ \norm{f}_2 \le 1 \} \] has a supremum.
\item \label{it:ln-rep} For every $g \in \Lp^\infty(I)$ and $h \in L$, we have $gh \in L$ and $(T_\infty g)_h = T_2(gh)$.
In particular, $T_\infty g$ is locally normable.
\item \label{it:ln-finite} If $1 \in L$, then $\Lambda$ is locally normable if and only if its restriction to $\Lp^2(I) \subseteq \Lone(I)$ is normable.
\end{enumerate}
\end{lem}
\begin{proof}
\eqref{it:ln-intr}
By \rremark{normable}, $\Lambda_h$ is normable if and only if $\{ \Lambda_h(u) \mid \norm{u}_2 \le 1 \}$ has a supremum.
Every $u \in \Lp^2(I)$ with $\norm{u}_2 \le 1$ is a limit of elements $f \in L$ with $\norm{f}_2 \le 1$: if $f \in L$ and $\norm{u - f}_2 < \varepsilon$, then $f/(1 + \varepsilon)$ is such an element at distance less than $2\varepsilon$ from $u$.
Since $\Lambda_h$ is continuous, for every real $x$, we have $\Lambda_h(u) > x$ for some $u \in \Lp^2(I)$ with $\norm{u}_2 \le 1$ if and only if $\Lambda(hf) > x$ for some $f \in L$ with $\norm{f}_2 \le 1$.
Hence, if one of the two sets has a supremum, then so does the other.

\eqref{it:ln-rep}
We have $gh \in L \subseteq \Lp^2(I)$ by \rprop{Linf-Lp}.\eqref{it:linf-full}.
For $u \in \Lp^2(I)$, we have $(T_\infty g)(hu) = I(g(hu)) = I((gh)u)$.
The second claim follows from \rprop{pairing}.

\eqref{it:ln-finite}
By \rprop{Lp-finite}, $\Lp^2(I) \subseteq \Lone(I)$, and $\Lambda_1$ is the restriction of $\Lambda$ to $\Lp^2(I)$.
Since $1 \in L^+$, this proves one direction.
Conversely, suppose that $\Lambda_1$ is normable.
By \rthm{dual-p}, $\Lambda_1 = T_2 v$ for some $v \in \Lp^2(I)$.
Let $h \in L^+$.
For $u \in \Lp^2(I)$, the elements $hu$ and $hv$ belong to $\Lp^2(I)$ by \rprop{Linf-Lp}.\eqref{it:linf-holder}, and $\Lambda_h(u) = \Lambda_1(hu) = I(v(hu)) = I((hv)u)$, so $\Lambda_h = T_2(hv)$ is normable.
\end{proof}

To describe the image of $T_\infty$, we need an auxiliary fact about $\Lp^0(I)$.

\begin{lem}[L0-k]
Let $C > 0$ and $\varepsilon > 0$ be real numbers, and let $f \in L$.
Then there is $K \ge 0$ such that, for all $u,v \in \Lp^0(I)$ with $|u| \le C$ and $|v| \le C$,
\[ |I(uf) - I(vf)| \le \varepsilon \norm{f}_1 + K \norm{u - v}_{|f|}. \]
In particular, the map $u \mapsto I(uf)$ is continuous on $\{ u \in \Lp^0(I) \mid |u| \le C \}$ with respect to the uniformity of $\Lp^0(I)$.
\end{lem}
\begin{proof}
Let $f$ be bounded by a rational $M > 0$, so that $|f| \le M$ in $\Lp^0(I)$ by \rlem{Linf-bound}.\eqref{it:linf-level}.
Let $K = 2C(M/\varepsilon \vee 1)$.
For all real $x,y$ with $|x| \le 2C$ and $|y| \le M$, we have
\[ |x||y| \le \varepsilon |y| + K (|x| \wedge |y|). \]
Indeed, if $|x| \le \varepsilon$, then this follows from the first term.
If $|x| \ge \varepsilon$ and $|y| \ge \varepsilon$, then $K(|x| \wedge |y|) \ge K\varepsilon \ge 2CM$.
If $|x| \ge \varepsilon \ge |y|$, then $K(|x| \wedge |y|) = K|y| \ge 2C|y|$.
By \rcor{L0-alg}.\eqref{it:L0-box}, we can substitute $x = u - v$ and $y = f$.
The elements $uf$ and $vf$ belong to $\Lone(I)$ by \rprop{Linf-Lp}.\eqref{it:linf-holder}.
Integrating and using \rcor{L0-norm}, we get the claim.
\end{proof}

\begin{thm}[dual-1]
The map $T_\infty$ is a bijection from $\Lp^\infty(I)$ onto the set of locally normable functionals on $\Lone(I)$, and $\norm{T_\infty g} = \norm{g}_\infty$.
In particular, locally normable functionals form a linear subspace of $\Lone(I)^*$.
\end{thm}
\begin{proof}
By \rprop{pairing} and \rlem{loc-normable}.\eqref{it:ln-rep}, $T_\infty$ is a linear norm-preserving injection into the set of locally normable functionals.
Let $\Lambda$ be a locally normable functional, and let $C \ge 1$ be a natural number such that $|\Lambda u| \le C \norm{u}_1$ for all $u$.
We construct $g \in \Lp^\infty(I)$ such that $\Lambda = T_\infty g$.

\emph{Local densities.}
Let $d \in L^+$.
Since $\Lambda_d$ is normable, \rthm{dual-p} gives a unique $v_d \in \Lp^2(I)$ such that $\Lambda_d = T_2 v_d$, that is, $\Lambda(du) = I(v_d u)$ for all $u \in \Lp^2(I)$.
For $d \in L$, let $v_d = v_{d^+} - v_{d^-}$; then $\Lambda(du) = I(v_d u)$ also holds.
Since $T_2$ is injective, $v_d$ is the unique element with this property, so the map $d \mapsto v_d$ is additive.

Let $d \in L^+$.
For every $f \in L^+$, we have $df \ge 0$, so
\[ I(v_d f) = \Lambda(df) \le C \norm{df}_1 = C I(df), \]
and similarly $I(-v_d f) \le C I(df)$.
By \rlem{mult-bound} with $M = 0$, applied to $v_d - Cd$ and to $-v_d - Cd$, we get $|v_d| \le Cd$.
For $d \in L$, it follows that $|v_d| \le |v_{d^+}| + |v_{d^-}| \le C(d^+ + d^-) = C|d|$.

\emph{Gluing.}
For $h \in L^+$, let $W(h) = v_{\tau h}$.
We claim that the net $(W(h))_{h \in L^+}$ is Cauchy in $\Lp^0(I)$.
Let $k \in L^+$, let $\eta > 0$, and let $h,h' \ge k/\eta$.
\Rlem{cutoff} with $\chi(t,t') = (t^+ \wedge 1) - (t'^+ \wedge 1)$ gives $\norm{\tau h - \tau h'}_k \le I(\tau_\eta k)$.
Since $W(h) - W(h') = v_{\tau h - \tau h'}$, we have $|W(h) - W(h')| \le C |\tau h - \tau h'|$.
By \rcor{L0-norm} and the triangle inequality,
\[ \norm{W(h) - W(h')}_k \le C \norm{\tau h - \tau h'}_k \le C I(\tau_\eta k). \]
By \axref{R1}, this proves the claim.
Let $g \in \Lp^0(I)$ be the limit of the net.
By \rcor{L0-alg}.\eqref{it:L0-unit}, $|W(h)| \le C \tau h \le C$ for all $h$.
Since the set $\{ u \in \Lp^0(I) \mid |u| \le C \}$ is closed, $|g| \le C$, so $g \in \Lp^\infty(I)$.

\emph{Identification.}
Let $f \in L$.
For $h \in L^+$, we have $f \in \Lp^2(I)$ and
\[ \Lambda(\tau h \cdot f) = I(v_{\tau h} f) = I(W(h) f). \]
By \rlem{L0-k}, $I(W(h) f)$ converges to $I(gf)$.
We show that $\Lambda(\tau h \cdot f)$ converges to $\Lambda f$, which implies that $\Lambda f = I(gf)$ for all $f \in L$, and $\Lambda = T_\infty g$ since both functionals are continuous and $L$ is dense in $\Lone(I)$.

Let $\eta > 0$ and $h \ge |f|/\eta$.
\Rlem{cutoff} with $\chi(t,t',x) = x - (t^+ \wedge 1)x$ gives $\norm{f - \tau h \cdot f}_{|f|} \le I(\tau_\eta |f|)$.
Since $|f - \tau h \cdot f| \le |f|$ by \rthm{calc}, the left side equals $\norm{f - \tau h \cdot f}_1$.
By \axref{R1}, $\tau h \cdot f$ converges to $f$ in $\Lone(I)$, so $\Lambda(\tau h \cdot f)$ converges to $\Lambda f$.
\end{proof}

\begin{remark}
Classically, the identification of the dual of $\Lone(\mu)$ with $\Lp^\infty(\mu)$ requires a hypothesis on $\mu$, such as $\sigma$-finiteness or, more generally, localizability.
No such hypothesis appears in \rthm{dual-1}.
The reason is that our definitions of $\Lp^0(I)$ and $\Lp^\infty(I)$ differ from the classical ones.
If $I$ is the integral of a measure $\mu$, they agree if and only if $\mu$ is localizable, in which case \rthm{dual-1} recovers the classical result~\cite[Theorem~243G]{fremlin}.
\end{remark}

\begin{remark}
Suppose that $1 \in L$.
Then $\Lp^\infty(I) = L$ by \rprop{Linf-Lp}.\eqref{it:linf-finite}, and \rlem{loc-normable}.\eqref{it:ln-finite} shows that $\Lambda$ is locally normable if and only if its restriction to $\Lp^2(I)$ is normable.
In this case, \rthm{dual-1} says that a bounded functional on $\Lone(I)$ comes from $\Lp^\infty(I)$ if and only if its restriction to $\Lp^2(I)$ comes from $\Lp^2(I)$.
\end{remark}

As an application, we obtain a Radon--Nikodym theorem for integrals dominated by a multiple of $I$.

\begin{cor}[rn][Radon--Nikodym]
Let $J : L \to \mathbb{R}$ be an additive map, and let $C \ge 0$ be a real number such that $0 \le J(f) \le C I(f)$ for all $f \in L^+$.
Then the following conditions are equivalent:
\begin{enumerate}
\item \label{it:rn-loc} for every $h \in L^+$, the set $\{ J(hf) \mid f \in L,\ \norm{f}_2 \le 1 \}$ has a supremum;
\item \label{it:rn-dens} there is $g \in \Lp^\infty(I)$ such that $J(f) = I(gf)$ for all $f \in L$.
\end{enumerate}
In this case, $g$ is unique and $0 \le g \le C$.
\end{cor}
\begin{proof}
Since $J$ is positive, $|J(f)| \le J|f| \le C \norm{f}_1$ for $f \in L$.
Thus, $J$ extends to a bounded functional $\Lambda$ on $\Lone(I)$, which is positive since $L^+$ is dense in $\Lone(I)^+$.
For $h \in L^+$ and $f \in L$, we have $hf \in L$, so $\Lambda(hf) = J(hf)$.
By \rlem{loc-normable}.\eqref{it:ln-intr}, condition \eqref{it:rn-loc} says that $\Lambda$ is locally normable.
Since bounded functionals are continuous and $L$ is dense in $\Lone(I)$, condition \eqref{it:rn-dens} says that $\Lambda = T_\infty g$ for some $g \in \Lp^\infty(I)$.
Hence, the conditions are equivalent and $g$ is unique by \rthm{dual-1}.
Moreover, $g \ge 0$ by \rlem{dual-1-pos}, and $g \le C$ by \rlem{mult-bound}, since $I(gf) = J(f) \le C I(f)$ for $f \in L^+$.
\end{proof}

\bibliographystyle{amsplain}
\bibliography{ref}

\end{document}